\documentclass[preprint,3p,10pt,a4paper]{elsarticle}
\usepackage{lmodern}

\makeatletter
\let\ps@pprintTitle\ps@plain
\patchcmd{\MaketitleBox}{\vskip36pt}{\vskip18pt}{}{}
\makeatother
\biboptions{sort&compress}

\usepackage{amsmath,amssymb,amsthm,bm}
\theoremstyle{remark}
\newtheorem{remark}{Remark}
\usepackage{array}
\usepackage{booktabs}
\usepackage{graphicx}
\usepackage{capt-of}
\usepackage[font=small]{subcaption}
\usepackage[section,above]{placeins}
\usepackage{float}
\usepackage{needspace}

\usepackage{microtype}
\usepackage{pgfplots}
\pgfplotsset{compat=1.18}
\usepgfplotslibrary{groupplots}
\usepackage{lineno}
\usepackage{hyperref}
\hypersetup{
  pdftitle={Variationally consistent coupling for non-matching isogeometric multi-patch discretizations},
  pdfauthor={Jingya Li, Ye Ji, Hugo M. Verhelst, E. Harald van Brummelen, Matthias Möller},
  colorlinks=true,
  linkcolor=blue,
  citecolor=blue,
  urlcolor=blue,
  hypertexnames=false
}
\modulolinenumbers[5]

\definecolor{vccBlue}{RGB}{0,114,178}
\definecolor{vccBlueLight}{RGB}{222,235,247}
\definecolor{vccOrange}{RGB}{213,94,0}
\definecolor{vccOrangeLight}{RGB}{253,236,217}
\definecolor{vccGreen}{RGB}{44,160,44}
\definecolor{vccRed}{RGB}{214,39,40}
\definecolor{vccPurple}{RGB}{148,103,189}
\definecolor{vccBrown}{RGB}{140,86,75}
\definecolor{fig9Blue}{RGB}{0,114,189}
\definecolor{fig9Orange}{RGB}{217,83,25}
\definecolor{fig9Green}{RGB}{119,172,48}
\definecolor{fig9Red}{RGB}{162,20,47}
\pgfplotsset{
  fig9 axis/.style={
    grid=none,
    tick align=inside,
    xtick pos=both,
    ytick pos=both,
    scaled ticks=false,
    axis line style={line width=0.75pt,black},
    tick style={line width=0.6pt,black},
    major tick length=3pt,
    minor tick length=1.6pt,
    tick label style={font=\footnotesize},
    xlabel style={font=\small,yshift=-1pt},
    ylabel style={font=\small,yshift=2pt},
    legend style={
      draw=none,
      fill=none,
      font=\footnotesize,inner sep=2pt,row sep=2pt,
      column sep=8pt
    },
    legend cell align={left},
    legend image post style={line width=1.3pt,mark size=2.0pt},
    enlarge x limits=0.04,
    enlarge y limits=0.06,
  },
  fig9 blue/.style={color=fig9Blue,line width=1.35pt,solid,mark=o,mark size=2.1pt,mark options={solid,line width=1.0pt,fill=none}},
  fig9 orange/.style={color=fig9Orange,line width=1.35pt,solid,mark=o,mark size=2.1pt,mark options={solid,line width=1.0pt,fill=none}},
  fig9 green/.style={color=fig9Green,line width=1.35pt,solid,mark=o,mark size=2.1pt,mark options={solid,line width=1.0pt,fill=none}},
  fig9 red/.style={color=fig9Red,line width=1.35pt,solid,mark=o,mark size=2.1pt,mark options={solid,line width=1.0pt,fill=none}},
  vcc axis/.style={
    grid=none,
    minor tick num=1,
    tick align=outside,
    scaled ticks=false,
    axis line style={line width=0.55pt,black!70},
    tick style={line width=0.55pt,black!70},
    major tick length=3pt,
    minor tick length=1.5pt,
    tick label style={font=\footnotesize},
    xlabel style={font=\small,yshift=-2pt},
    ylabel style={font=\small,yshift=4pt},
    title style={font=\small,at={(0.5,-0.30)},anchor=north},
    legend style={
      draw=none,
      fill=none,
      font=\footnotesize,inner sep=2pt,row sep=2pt,
      column sep=5pt
    },
    legend cell align={left},
    legend image post style={line width=1.0pt,mark size=2.1pt},
    enlarge x limits=0.025,
    enlarge y limits=0.05,
  },
  vcc wide convergence/.style={
    vcc axis,
    width=0.82\linewidth,
    height=5.25cm,
  },
  vcc orange square/.style={
    color=vccOrange,line width=0.9pt,solid,
    mark=square,mark size=2.1pt,
    mark options={solid,fill=white,draw=vccOrange,line width=0.55pt}
  },
  vcc blue circle/.style={
    color=vccBlue,line width=0.9pt,
    mark=*,mark size=2.1pt,
    mark options={fill=vccBlue,draw=vccBlue,line width=0.45pt}
  },
  vcc green circle/.style={
    color=vccGreen,line width=0.9pt,solid,
    mark=triangle*,mark size=2.1pt,
    mark options={fill=vccGreen,draw=vccGreen,line width=0.45pt}
  },
}

\newcommand{\vccSlope}[5]{%
  \draw[black!60,line width=0.45pt]
    (axis cs:#1,#4) -- (axis cs:#1,#3) -- (axis cs:#2,#3) -- cycle;
  \node[anchor=east,font=\scriptsize,inner sep=2pt,text=black!75]
    at (axis cs:#1,{sqrt(#3*#4)}) {$#5$};
  \node[anchor=north,font=\scriptsize,inner sep=2pt,text=black!75]
    at (axis cs:{sqrt(#1*#2)},#3) {$1$};
}

\newcommand{\dd}{\,\mathrm{d}}
\newcommand{\Rbb}{\mathbb{R}}
\newcommand{\jump}[1]{[\![#1]\!]}

\begin{document}

\clubpenalty=10000
\widowpenalty=10000
\displaywidowpenalty=10000

\setlength{\abovedisplayskip}{6pt plus 2pt minus 2pt}
\setlength{\belowdisplayskip}{6pt plus 2pt minus 2pt}
\setlength{\abovedisplayshortskip}{3pt plus 1pt}
\setlength{\belowdisplayshortskip}{4pt plus 2pt minus 2pt}
\setlength{\textfloatsep}{12pt plus 2pt minus 2pt}
\setlength{\floatsep}{10pt plus 2pt minus 2pt}
\setlength{\intextsep}{10pt plus 2pt minus 2pt}
\setlength{\bibsep}{2pt plus 1pt}

\begin{frontmatter}

\title{Variationally consistent coupling for non-matching\\isogeometric multi-patch discretizations}

\author[delft]{Jingya Li\fnref{submitting}}
\ead{J.Li-9@tudelft.nl}
\author[delft]{Ye Ji}
\author[nlda]{Hugo M. Verhelst}
\author[eindhoven]{E. Harald van Brummelen}
\author[delft]{Matthias M\"oller}

\fntext[submitting]{Submitting author.}
\address[delft]{Delft Institute of Applied Mathematics, Delft University of Technology, Delft, The Netherlands}
\address[nlda]{Faculty of Military Sciences, Netherlands Defence Academy, The Netherlands}
\address[eindhoven]{Department of Mechanical Engineering, Eindhoven University of Technology, Eindhoven, The Netherlands}

\begin{abstract}
\begingroup
For a given trace projection, conservation of discrete virtual work determines how interface reactions are transferred. How they are evaluated remains an independent choice. We couple isogeometric patches with non-matching traces by an $L^2$ projection and evaluate reactions by testing the subdomain weak residual on lifts of the trace variations in the projected constraint. At a direct-flux fixed point, the signed transpose of the projection maps the difference between directly integrated and residual-based reactions to the discrete equilibrium defect. With consistent discretizations and transfers, a fixed point of the residual-based iteration satisfies the global constrained equations for both linear and nonlinear problems. In smooth Poisson tests on full and partial interfaces, we hold both transfers fixed. For spline degrees $p=2,3$, we observe $L^2$ orders of $p+1$ for the coupled field with residual-based reactions and $p$ with directly integrated normal derivatives. For a singular problem on an L-shaped domain with non-nested traces, we compare weighted fluxes on the same discrete solution obtained with an endpoint-preserving projection. Replacing the local lifts by a compatible lift recovers the single-domain rate of approximately $4/3$.
\par\endgroup
\end{abstract}


\end{frontmatter}

\section{Introduction}
\label{sec:intro}
\label{sec:intro-logic}

\begingroup
Isogeometric analysis (IGA) uses CAD spline functions to describe the geometry and approximate the solution~\cite{Hughes2005}. Within each patch, these functions provide high-order approximation and control over inter-element continuity~\cite{Cottrell2009}. Many engineering geometries cannot be represented by a single tensor-product patch~\cite{Sangalli2016,Wang2024MSGIFT}. Even when such a representation is possible, a distorted parameterization can compromise accuracy and efficiency~\cite{Cohen2010,Xu2011,JiWang2022Penalty}. Multi-patch discretizations avoid this restriction. Compatibility between patches can be built into analysis-suitable layouts~\cite{ZhangJi2024,Ji2024Boundary} or into smooth spline spaces on unstructured patch networks~\cite{Collin2016,Sangalli2016,Verhelst2024}. We instead consider patches discretized independently, whose interface trace spaces need not match. Our focus here is single-physics boundary value problems (Poisson, elasticity, and Kirchhoff--Love shells) where individual patches may reside in separate solvers. Partitioned multi-physics problems such as fluid--structure interaction rely on a similar interface exchange, but distinct governing equations and time-stepping schemes across the interface introduce complications we leave aside.
\par\endgroup

\begin{figure}[!htbp]
 \centering
\begingroup
 \begin{subfigure}[t]{.48\linewidth}
  \centering
  \includegraphics[width=\linewidth]{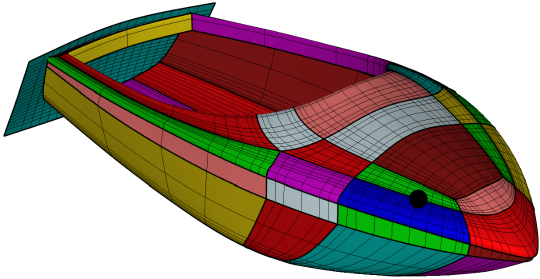}
  \caption{Conforming model, 42 patches}
 \end{subfigure}\hfill
 \begin{subfigure}[t]{.48\linewidth}
  \centering
  \includegraphics[width=\linewidth]{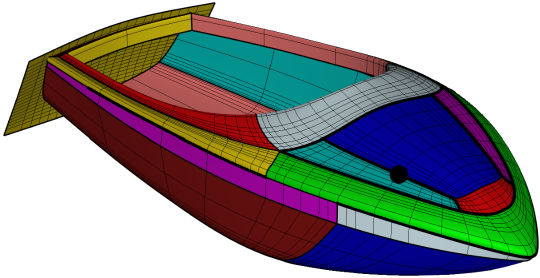}
  \caption{Non-conforming model, 20 patches }
 \end{subfigure}

 \vspace{4pt}
 \begin{subfigure}[t]{.48\linewidth}
  \centering
  \includegraphics[width=\linewidth]{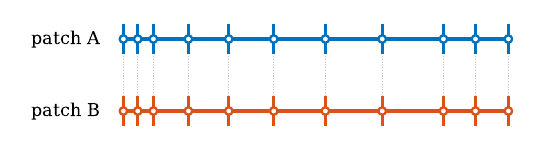}
  \caption{Matching trace knots}
 \end{subfigure}\hfill
 \begin{subfigure}[t]{.48\linewidth}
  \centering
  \includegraphics[width=\linewidth]{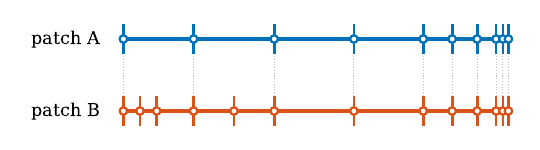}
  \caption{Non-matching trace knots}
 \end{subfigure}
 \caption{Conforming and non-conforming multi-patch models of the same boat hull. Thick black lines mark patch boundaries; thin lines mark knot lines. In (b), 13 of the 35 patch-to-patch interfaces (thick black curves) are non-matching. Four span a full shared edge with different knot vectors, while nine occupy only part of a patch edge. Panels (c) and (d) plot the two trace knot sets against arclength along the interfaces marked by black dots in (a) and (b). The two sides have 11 and 11 knots in (c), and 10 and 13 in (d). Interfaces in (b) are classified from the patch geometry.}
 \label{fig:intro-mykonos}
\endgroup
\end{figure}

\begingroup
Adjacent patches often differ in their knot vectors, degrees, refinement levels, or parameterizations. Continuity can then no longer be imposed simply by identifying corresponding coefficients~\cite{Coox2017}. Figure~\ref{fig:intro-mykonos} illustrates this situation with two multi-patch representations of the same boat hull. The conforming model has 42 patches with identical trace knot vectors on either side of every interface, so its layout and refinement must remain globally compatible. The non-conforming model uses 20 patches without this restriction. Trace knot vectors may differ across an interface, and an interface may occupy only part of a patch edge. Such non-matching interfaces require a dedicated coupling formulation, commonly based on penalty, Nitsche, or mortar methods~\cite{Apostolatos2014,Coox2017}.
\par\endgroup

\begingroup
Two design choices are central to coupling independently solved patches: how to transfer fields across mismatched interfaces, and how to define the returned \emph{reaction}. Restricting each patch's spline basis to an interface produces a \emph{trace space} that differs on the two sides whenever the patches do not match. A standard way to bridge them is an $L^2$ \emph{trace projection}. On the dual side, each solver returns a reaction, such as a normal flux in scalar problems or a traction in elasticity. Taking normal derivatives or constitutive tractions directly from the computed field does not in general match the reactions implied by the discrete subdomain equations~\cite{Brummelen2012}. Returning the reaction through the transpose of the field map preserves discrete interface virtual work~\cite{Farhat1998}. The accuracy of the coupled solution also depends on how each solver evaluates the reaction before transfer~\cite{deBoer2008}.
\par\endgroup

\begingroup
When patches are solved independently, the interface data must suffice to reproduce the coupled equations. A coupling library can exchange these data and accelerate a fixed-point iteration~\cite{Bungartz2016,Chourdakis2022,Degroote2009}, but the local solver still has to supply a reaction. For example, a Poisson solver can integrate the normal derivative of its computed field or return the residual on the prescribed interface rows. These choices generally give different vectors on the same mesh.

\par\endgroup

\begingroup
Penalty and Nitsche formulations illustrate how a global weak form encodes the interaction between patches. A penalty on the jump trades tighter continuity against conditioning~\cite{Herrema2019,Coradello2021}. Nitsche formulations also include consistency terms involving the flux on the interface~\cite{Apostolatos2014,Ruess2014,Nguyen2014}. Assembling these terms requires access to traces from the adjacent patches.

\par\endgroup

\begingroup

\par\endgroup

\begingroup
Mortar coupling provides a useful reference for independent solves. A multiplier tests the field jump against an interface space~\cite{Bernardi1994,Wohlmuth2000,Hesch2012}. With the target trace basis as tests, these moment equations define a projection, and their transpose determines how the multiplier enters the two subdomain equations. The choice of tests matters at cross-points~\cite{Brivadis2015}, and quadrature on a single trace mesh can miss knot breaks on the other side~\cite{BrivadisQuadrature2015}. Both issues arise when only part of a patch edge is coupled.
\par\endgroup

\begingroup
In Kirchhoff--Love bending the interface work also contains a moment paired with a rotation. Dual mortar and $C^1$ mortar methods treat this additional continuity requirement explicitly~\cite{Miao2021KL,Benvenuti2025C1}. We return to this case in the global formulation, where the rotation is evaluated from displacement derivatives.

\par\endgroup

\begingroup
For partitioned problems, Farhat et al.~\cite{Farhat1998} showed that the transpose of a displacement map preserves virtual work in the return transfer. This principle also applies to isogeometric mortar mapping~\cite{Apostolatos2019,Camarotti2026Vibroacoustic}. Our earlier spline communication scheme~\cite{LiSplineComm} used nested refinements. On non-nested traces we instead integrate the two bases over their physical overlap. In both cases the virtual-work identity holds for any supplied load vector, irrespective of how the solver computes it.

\par\endgroup

\begingroup
To recover boundary forces consistent with the discrete subdomain equations, we use variational postprocessing~\cite{Melbo2003}. Following van Brummelen et al.~\cite{Brummelen2012}, we evaluate the weak residual on extensions of boundary test functions. Deparis and Gervasio~\cite{DeparisGervasio2022} distinguish the resulting forces from directly evaluated fluxes. In a partitioned solve, the neighboring patch receives these forces as boundary data at each iteration.

\par\endgroup

\begingroup

Two solvers can thus return different loads for the same discrete field while preserving virtual work under the same transfer. We call the exchange \emph{variationally consistent} when the subdomain weak residual is tested on lifts of the trace variations in the projected constraint. This choice permits a direct comparison of the partitioned and global equilibrium equations. For an invertible, unfiltered target mass matrix and the same admissible trace tests, the global equations take the primal mortar form.

We consider three aspects of the coupling.
\begin{enumerate}
  \item \textbf{Interface equilibrium.} We express the equilibrium defect at a direct-flux fixed point as the signed transpose of the projection applied to the difference between directly integrated and residual-based reactions. With both transfers fixed, we isolate the effect of reaction evaluation on the $L^2$ error of the coupled field for full and partial interfaces (Section~\ref{sec:controlled-poisson}).
  \item \textbf{Boundary outputs.} We identify the interface work omitted when the output weight is lifted independently on each patch. For a singular problem with non-nested traces, we separate the effect of the lift from that of preserving the interface endpoints (Section~\ref{sec:results-partitioned}).
  \item \textbf{Global and partitioned realizations.} We establish when the partitioned Dirichlet--Neumann iteration recovers the global constrained equations (Sections~\ref{sec:monolithic}--\ref{sec:relation}), and apply the same projection-based constraint construction to three-dimensional Poisson demonstrations, linear and finite-strain elasticity, a manufactured Kirchhoff plate, and a 307-patch car side panel.
\end{enumerate}

The remainder of this paper is organized as follows. Section~\ref{sec:model} states the abstract subdomain weak form, transmission conditions, and residual-based interface reaction. Section~\ref{sec:method} constructs the discrete spline trace projection, reaction extraction, and adjoint transfer. It also establishes when the partitioned Dirichlet--Neumann iteration recovers the global constrained equations. Section~\ref{sec:results} verifies the framework on planar and three-dimensional non-matching Poisson benchmarks, isolating the effects of reaction definition, trace-mass truncation, and output-lift compatibility. Section~\ref{sec:extensions} extends the partitioned formulation to linear and finite-strain elasticity. Section~\ref{sec:shell-extension} applies the global displacement--rotation constraints to a manufactured Kirchhoff plate and a 307-patch automotive side panel. Finally, Section~\ref{sec:conclusions} summarizes the findings and outlines remaining limitations.

\par\endgroup

\section{Variational setting and interface objects}
\label{sec:model}

Let $\Omega \subset \Rbb^d$ be a physical domain decomposed into $N_{\mathrm{sub}}$ non-overlapping Lipschitz subdomains $\Omega_i$, $i=1,\ldots,N_{\mathrm{sub}}$, each represented by a single spline patch. We either assemble the subdomain equations into a global system or solve them separately, referring to each subdomain solver as a \emph{participant}. Two subdomains interact across the interface
\begin{equation}
  \Gamma_{ij} \;=\; \partial\Omega_i \cap \partial\Omega_j .
\end{equation}
In general, $\Gamma_{ij}$ is only a \emph{window} of the boundary faces of the two spline patches, and need not coincide with a full parametric face of either side. For a single window we write $\Gamma:=\Gamma_{ij}$.

\begingroup
The coupling relies only on the weak form of each subdomain problem and the pairing between the interface field and its reaction. We therefore state the formulation for a general subdomain residual. The specific governing equations treated in this paper are summarized in Section~\ref{sec:model-examples} and enter solely through this residual.

\subsection{Subdomain problems and transmission conditions}
\label{sec:model-abstract}

On $\Omega_i$, let $z_i$ denote the state, a scalar field or a displacement field with $m$ components. Let $\bm n_i$ be the outward unit normal and $\Gamma_i:=\bigcup_{j\ne i}\Gamma_{ij}$ the union of the coupling interfaces. The exterior boundary $\partial\Omega_i\setminus\Gamma_i$ is partitioned into a Dirichlet part $\Gamma_{D,i}$, where $z_i=g_{D,i}$ is prescribed, and a Neumann part $\Gamma_{N,i}$, where a flux or traction is prescribed. For the second-order problems considered here, the test space and the trial space are
\begingroup \begin{equation}
  V_i:=\{v\in H^1(\Omega_i)^m:v=0\text{ on }\Gamma_{D,i}\},
  \qquad
  V_i^{g}:=\{w\in H^1(\Omega_i)^m:w=g_{D,i}\text{ on }\Gamma_{D,i}\},
  \label{eq:subdomain-spaces}
\end{equation}
with the boundary conditions \endgroup understood in the trace sense. \begingroup The subdomain problem is described by a weak residual $R_i(z;v)$, defined for $z\in V_i^g$ and $v\in V_i$, which is linear in the test function $v$ and contains the volume loads and the prescribed Neumann data. It may depend nonlinearly on the state $z$. Without interface loads, the subdomain problem reads: find $z_i\in V_i^g$ such that
\begin{equation}
  R_i(z_i;v)=0\qquad\forall\,v\in V_i .
  \label{eq:continuous-residual}
\end{equation}
On a coupled subdomain, the zero right-hand side is replaced by the virtual work of the unknown interface reaction, as in Eq.~\eqref{eq:weak} below.
\endgroup

For clarity, first consider a subdomain with one coupling interface $\Gamma_{ij}$. Let $\gamma_i:V_i\rightarrow T_i$ denote the trace operator onto the interface field, with $T_i:=\gamma_i(V_i)\subset H^{1/2}(\Gamma_{ij})^m$ equipped with the quotient norm induced by $V_i$. Thus $\gamma_i(V_i)$ is the space of test traces, whereas $\gamma_i z_i$ is the trace of a trial function $z_i\in V_i^g$. The local state $z_i\in V_i^g$ and its interface reaction $\zeta_i$$\in T_i'$ satisfy
\begingroup \begin{equation}
  R_i(z_i;v)=\bigl\langle\zeta_i,\gamma_i v\bigr\rangle_{\Gamma_{ij}}
  \qquad \forall\,v\in V_i .
  \label{eq:weak}
\end{equation}\endgroup
For smooth Poisson solutions, integration by parts gives this relation after subtracting the volume load and the prescribed Neumann work from the stiffness form. Only the interface flux paired with the test trace remains. The pairing $\langle\cdot,\cdot\rangle_{\Gamma_{ij}}$ gives the virtual work of an interface reaction on a trace variation, so $\zeta_i$ denotes the reaction exerted on $\Omega_i$ through $\Gamma_{ij}$. It is not known in advance and is determined, together with the state, by the transmission conditions
\begingroup \begin{align}
  \jump{z}:=\gamma_i z_i - \gamma_j z_j &= 0
  && \text{on } \Gamma_{ij},
  \label{eq:kinematic}\\
  \zeta_i + \zeta_j &= 0
  && \text{on } \Gamma_{ij}.
  \label{eq:dynamic}
\end{align}
The first condition enforces continuity of the interface field. The second, understood in the dual of the common trace space, enforces balance of the interface reactions. For a smooth solution, it reduces to the balance of normal fluxes or tractions with respect to the outward normals $\bm n_i$ and $\bm n_j$.
\endgroup

\begingroup A linear problem is the special case
\begin{equation}
  R_i(z;v)=a_i(z,v)-b_i(v)
  \label{eq:linear-residual}
\end{equation}\endgroup
\begingroup with a bilinear form $a_i$ and a linear form $b_i$. The definition of the reaction, the trace projection, the adjoint transfer, and the equivalence of the global and partitioned realizations are stated for the general residual. Only the output-error estimate of Section~\ref{sec:stability-consistency} and the convergence analysis of the iteration in Section~\ref{sec:relation} use the linear special case.

\subsection{Residual-based interface reaction}
\label{sec:model-reaction}

If $z_i$ satisfies Eq.~\eqref{eq:weak}, then
\begin{equation}
  R_i(z_i;v)=0\qquad\forall\,v\in\ker\gamma_i ,
  \label{eq:local-equilibrium}
\end{equation}
that is, for every admissible test function with zero interface trace. \endgroup  The residual can therefore be interpreted as a functional of the interface trace alone. To evaluate its action on $\lambda\in T_i$, choose a bounded linear lifting
\begin{equation}
  \mathcal L_i:T_i\rightarrow V_i,
  \qquad \gamma_i\mathcal L_i\lambda=\lambda,
  \label{eq:continuous-lift}
\end{equation}
which extends the trace variation into the subdomain while satisfying the homogeneous exterior Dirichlet conditions. Following van~Brummelen et~al.~\cite{Brummelen2012}, the interface reaction is defined by
\begingroup \begin{equation}
  \bigl\langle\zeta_i,\lambda\bigr\rangle_{\Gamma_{ij}}
  :=R_i\bigl(z_i;\mathcal L_i\lambda\bigr),
  \qquad \lambda\in T_i.
  \label{eq:continuous-flux-extraction}
\end{equation}\endgroup
The definition does not depend on the lifting, because two liftings of the same $\lambda$ differ by a function in $\ker\gamma_i$, on which the residual vanishes by Eq.~\eqref{eq:local-equilibrium}. The reaction is thus specified through its action on trace variations, without evaluating a pointwise normal derivative or traction. For a discrete solution, the weak definition and the directly evaluated flux or traction generally differ. This difference is analyzed in Section~\ref{sec:extraction}.

\begin{remark}[Nonlinear subdomain solves]Nothing in Eq.~\eqref{eq:continuous-flux-extraction} requires $R_i$ to be linear. It only requires that the local state satisfies Eq.~\eqref{eq:local-equilibrium}. In a nonlinear problem solved by Newton's method, intermediate iterates violate Eq.~\eqref{eq:local-equilibrium}, so Eq.~\eqref{eq:continuous-flux-extraction} would depend on the choice of lift. We therefore extract the reaction only once the local Newton loop has converged, reusing the residual assembled at the final step. The tangent of $R_i$ never leaves the local solver.\end{remark}

Because $\zeta_i$ is obtained from the residual of $\Omega_i$, it represents the reaction acting \emph{on} $\Omega_i$, so the reactions of two neighbors have opposite signs, as stated in Eq.~\eqref{eq:dynamic}. The same convention is used for the discrete reaction vectors $\bm r_i$ in Section~\ref{sec:method}, which fixes the sign of the return reaction in Section~\ref{sec:adjoint}.

\begin{remark}[Multiple coupling interfaces]When a subdomain shares interfaces with several neighbors, Eq.~\eqref{eq:continuous-flux-extraction} applies to the combined interface $\Gamma_i$. Away from shared corners and edges, one interface can be isolated by choosing trace variations that vanish on the remaining interfaces. At shared corners and edges, however, traces on adjacent interfaces are coupled and cannot be prescribed independently.\end{remark}

In discrete spline spaces (Section~\ref{sec:extraction}), each entry of the reaction vector measures the virtual work of the reaction on one trace basis function. Because this vector acts as a dual load rather than a field value, transferring it back across a non-matching interface requires the transpose of the field map. This primal--adjoint pairing is used in both the global and partitioned realizations in Section~\ref{sec:method}.

\subsection{Problems considered}
\label{sec:model-examples}

Table~\ref{tab:model-problems} lists the subdomain problems used in this paper, together with the interface field, the reaction, and the residual that enters Eq.~\eqref{eq:continuous-flux-extraction}. We write the state and test function in $R_i(z;v)$ as $(u,v)$ for Poisson's equation and $(\bm u,\bm v)$ for elasticity and shells. For a sufficiently smooth solution, the reaction coincides with the normal flux or traction given in the table, but its definition by Eq.~\eqref{eq:continuous-flux-extraction} does not require this regularity.

\begingroup \begin{table}[H]
 \centering
 \caption{Subdomain problems, interface fields, reactions, and residuals. The data $f$, $\bm b$, $g_N$, and $\bar{\bm t}$ denote the volume source, body force, prescribed flux, and prescribed traction on $\Gamma_{N,i}$.}
 \label{tab:model-problems}
 \small
 \begingroup
 \begin{tabular}{@{}>{\raggedright\arraybackslash}p{2.3cm}>{\raggedright\arraybackslash}p{1.8cm}>{\raggedright\arraybackslash}p{2.0cm}l@{}}
  \toprule
  Problem & Interface field & Reaction (smooth) & Residual $R_i(z;v)$\\
  \midrule
  Poisson (Sec.~\ref{sec:results}) & $u$ & $k\nabla u\cdot\bm n$ &
   $\int_{\Omega_i}k\nabla u\cdot\nabla v\dd\Omega-\int_{\Omega_i}fv\dd\Omega-\int_{\Gamma_{N,i}}g_Nv\dd\Gamma$\\
  Linear elasticity (Sec.~\ref{sec:elasticity}) & $\bm u$ & $\bm\sigma(\bm u)\bm n$ &
   $\int_{\Omega_i}\bm\sigma(\bm u):\bm\varepsilon(\bm v)\dd\Omega-\int_{\Omega_i}\bm b\cdot\bm v\dd\Omega-\int_{\Gamma_{N,i}}\bar{\bm t}\cdot\bm v\dd\Gamma$\\
  Finite-strain elasticity (Sec.~\ref{sec:nonlinear-elasticity}) & $\bm u$ & $\bm P(\bm F)\bm N$ &
   $\int_{\Omega_i}\bm P(\bm F):\nabla\bm v\dd\Omega-\int_{\Omega_i}\bm b\cdot\bm v\dd\Omega-\int_{\Gamma_{N,i}}\bar{\bm t}\cdot\bm v\dd\Gamma$\\
  Kirchhoff--Love shell (Sec.~\ref{sec:shell-extension}) & $\bm u$, normal rotation & line force, bending moment & $\int_{\Omega_i}\bigl(\bm n^{\mathrm m}(\bm u):\delta\bm\varepsilon(\bm u)[\bm v]+\bm m^{\mathrm b}(\bm u):\delta\bm\kappa(\bm u)[\bm v]\bigr)\dd\Omega-\int_{\Omega_i}\bm p\cdot\bm v\dd\Omega$\,$^{a}$\\
  \bottomrule
 \end{tabular}
 \endgroup
 \par\smallskip
 \begin{minipage}{\linewidth}\footnotesize
 $^{a}$\,Membrane force $\bm n^{\mathrm m}$ and bending moment $\bm m^{\mathrm b}$ are work-conjugate to the variations $\delta\bm\varepsilon$ and $\delta\bm\kappa$ of the membrane strain and curvature, and $\bm p$ is the distributed surface load. The shell examples are linear: the residual is linearized at $\bm u=\bm 0$, giving the stiffness matrix $K$. For free vibration, substituting harmonic motion $\bm U(t)=\bm\phi\,e^{\mathrm i\omega t}$ into $M\ddot{\bm U}+K\bm U=\bm 0$ yields the generalized eigenvalue problem $K\bm\phi=\omega^2M\bm\phi$ for the natural frequencies and mode shapes. This problem is solved together with the interface constraints in Eq.~\eqref{eq:car-modal-kkt}.
 \end{minipage}
\end{table}
\endgroup

Both the Poisson problem and linear elasticity belong to the linear class~\eqref{eq:linear-residual}. For finite-strain elasticity, the residual is nonlinear in the displacement, and the conjugate reaction on the reference interface is the first Piola--Kirchhoff traction $\bm P(\bm F)\bm N$. This problem is used in Section~\ref{sec:nonlinear-elasticity} to verify the formulation in the nonlinear regime.

Kirchhoff--Love shells require $H^2$-conforming spaces and involve two work-conjugate interface pairs: displacement with line force, and normal rotation with bending moment. Although Eq.~\eqref{eq:continuous-flux-extraction} extends in principle to both pairs, the shell study in Section~\ref{sec:shell-extension} relies solely on the global constrained formulation of Section~\ref{sec:monolithic} and does not extract shell reactions. Problem-specific parameters and boundary data are given in the corresponding numerical sections.
\endgroup

\section{Discrete interface transfer and coupled solution strategies}
\label{sec:method}

In discrete spline spaces, the interface field is transferred by trace projection and the reaction by the transpose of the same map, with the sign determined by the reaction convention. These interface relations can be enforced through either a global constrained system or partitioned subdomain solves. Sections~\ref{sec:spaces} and~\ref{sec:trace} introduce the trace spaces and projection. Sections~\ref{sec:extraction} and~\ref{sec:adjoint} then define the residual-based reaction and its adjoint transfer, followed by the accuracy considerations in Section~\ref{sec:stability-consistency}. The global and partitioned realizations, and their relationship, are developed in Sections~\ref{sec:monolithic} and~\ref{sec:iteration}.

\FloatBarrier
\subsection{Isogeometric discretization and interface trace spaces}
\label{sec:spaces}

Each subdomain $\Omega_i$ is parameterized by a single B-spline or NURBS patch, and the solution is discretized in the isoparametric spline space $S^h_i = \operatorname{span}\{N_A^i\}$. \begingroup \begingroup With $z_i^h=\sum_A U_{i,A}N_A^i$, testing Eq.~\eqref{eq:weak} with the basis functions gives the discrete residual vector
\begin{equation}
  \bigl(\bm R_i(\bm U_i)\bigr)_A=R_i\bigl(z_i^h;N_A^i\bigr),
  \qquad
  \bm R_i(\bm U_i)=K_i\bm U_i-\bm f_i\ \text{in the linear special case},
  \label{eq:discrete-residual}
\end{equation}
assembled before any essential condition is eliminated, where $K_i$ and $\bm f_i$ are the stiffness matrix and the load vector, respectively. For a vector-valued state, the basis functions are $N_A^i\bm e_\ell$, where $\bm e_\ell$ is the $\ell$th Cartesian unit vector. Only the free equations, including any applied interface load, are equilibrated by Newton's method with the tangent $\partial\bm R_i/\partial\bm U_i$. In the linear special case, this reduces to one solve with $K_i$.\endgroup \endgroup

On the window $\Gamma$ the two subdomains carry \emph{independent} trace spaces (the spaces denoted $T^h$ in~\cite{Brummelen2012}). In the partitioned notation, $D$ denotes the projection target (Dirichlet side) and $N$ its source (Neumann side). The global realization of Section~\ref{sec:monolithic} uses $t$ and $s$ for general target--source pairs. Here $t=D$ and $s=N$, with trace spaces
\begin{equation}
  T^h_D = \operatorname{span}\{\phi_a\}_{a=1}^{n_D},
  \qquad
  T^h_N = \operatorname{span}\{\psi_b\}_{b=1}^{n_N},
\end{equation}
where $\{\phi_a\}$ and $\{\psi_b\}$ are the restrictions to $\Gamma$ of those volume basis functions with positive $L^2(\Gamma)$ norm (the \emph{active} boundary functions). The knot vectors, polynomial degrees, and refinement levels of the two sides are unrelated. The meshes are non-matching and, in general, non-nested.

The transfer between the two sides is mediated by two interface matrices, assembled by quadrature  over the physical window,
\begin{equation}
  \bigl(M_D\bigr)_{ab} = \int_{\Gamma} \phi_a\,\phi_b \dd\Gamma ,
  \qquad
  C_{ab} = \int_{\Gamma} \phi_a\,\psi_b \dd\Gamma ,
  \label{eq:matrices}
\end{equation}
namely the target trace mass matrix and the mixed mass matrix. The transfer requires neither matching nodes nor pointwise interpolation of the fields. We map quadrature points between the parameterizations to assemble $M_D$ and $C$ on a common integration partition (Section~\ref{sec:window-alignment}). Each cell lies within a knot span of each trace space. For polynomial traces of degrees $p_D$ and $p_N$ in common coordinates and a constant integration measure, we choose the Gauss--Legendre order according to $\max(p_D,p_N)$. These matrices define the projection in Section~\ref{sec:trace}.

\FloatBarrier
\subsubsection{Interface windows and integration partitions}
\label{sec:window-alignment}

In two dimensions an edge window is an interval $[\xi_0,\xi_1]$. In three dimensions, for a rectangular parameter window on a face with local domain $\widehat F$, write $\widehat\Gamma=[\xi_0,\xi_1]\times[\eta_0,\eta_1]\subset\widehat F$. The interface matrices must be integrated over this physical overlap while resolving the trace discretizations of both participants. We construct the interface data as follows:
\begin{enumerate}
  \item identify the physical coupling window and its pre-image on each adjacent patch face,
  \item construct an interface integration partition that resolves the window boundary and the element boundaries of both trace spaces, mapped  to the same physical interface, and
  \item obtain each trace space by restricting its subdomain basis to the window, retaining functions with non-negligible $L^2$ mass there while preserving their correspondence with the volume coefficients.
\end{enumerate}
The common partition resolves both knot vectors without requiring the participants to share an approximation space. Quadrature exactness depends on the integrands in the integration coordinates. On curved three-dimensional interfaces, one-sided quadrature on the finer trace partition is often more practical (Section~\ref{sec:cube-poisson}).

For tensor-product splines, one way to align local element boundaries with the window is to insert the window endpoints as knots. Updating the geometry control points accordingly preserves the physical surface, but enlarges the approximation space. The interface matrices must then be assembled on this refined trace basis and applied to the updated field coefficients. Alternatively, the integration cells can simply be subdivided at the window boundary without touching the basis.

Restricting a basis to a small window can leave functions with very small $L^2$ mass or nearly dependent traces, and resolving the integration partition does nothing to remove this. Active-function selection and the rank treatment of the interface mass matrix deal with it separately, as discussed in Section~\ref{sec:trace}.

\FloatBarrier
\subsection{Transfer of spline trace coefficients}
\label{sec:trace}

\begin{figure}[!htbp]
 \centering
 \begin{subfigure}[t]{.96\linewidth}
  \centering
  \includegraphics[width=\linewidth]{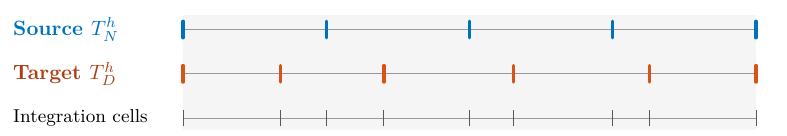}
  \caption{Knot positions of the two trace partitions on a common physical interface and the integration cells formed from their union, on which $M_D$ and $C$ are assembled.}
 \end{subfigure}
 \par\smallskip
 \begin{subfigure}[t]{.96\linewidth}
  \centering
  \includegraphics[width=\linewidth]{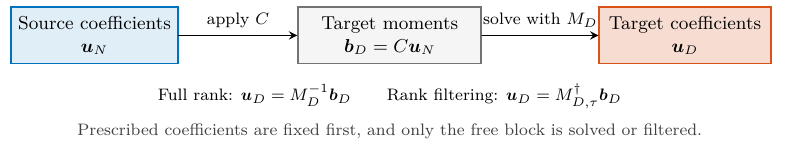}
  \caption{The cross-coupling matrix $C$ forms the target moments from the source coefficients. Solving the target mass system gives the projected coefficients, and spectral truncation restricts the solve to retained directions.}
 \end{subfigure}
 \caption{Trace projection between non-matching spline spaces. Prescribed coefficients are treated separately as in Eq.~\eqref{eq:endpoint-preserving-projection}.}
 \label{fig:trace-projection}
\end{figure}

For clarity, consider a scalar trace without prescribed coefficients. Write $u_N^h=\sum_b(\bm u_N)_b\psi_b$ for the source field and $u_D^h=\sum_a(\bm u_D)_a\phi_a$ for its target approximation. The functions live on the same physical window $\Gamma$, whereas the coefficient vectors $\bm u_N$ and $\bm u_D$ refer to different bases. The unfiltered projection solves
\begin{equation}
 u_D^h=\underset{v_h\in T_D^h}{\operatorname{arg\,min}}
       \frac12\|v_h-u_N^h\|_{L^2(\Gamma)}^2.
 \label{eq:projection-minimization}
\end{equation}
Taking the first variation in each target basis direction gives

\begin{equation}
  \int_{\Gamma}\bigl(u^h_D-u^h_N\bigr)\,\phi_a \dd\Gamma = 0
  \qquad a = 1,\dots,n_D ,
\end{equation}
Testing all target directions gives the moment system on the left. We use the map on the right to compute the transfer,
\begin{equation}
  M_D\,\bm{u}_D = C\,\bm{u}_N
  \qquad\qquad
  \bm{u}_D = P\,\bm{u}_N,
  \quad
  P = {M_{D,\tau}^{\dagger}} C .
  \label{eq:projection}
\end{equation}
\noindent For nonsingular $M_D$ the two expressions agree in the absence of truncation. The filtered pseudoinverse $M_{D,\tau}^{\dagger}$ inverts only positive singular values $\sigma_k$ satisfying $\sigma_k/\sigma_{\max}\geq\tau$, where $\sigma_{\max}$ is the largest singular value of $M_D$. The resulting moment residual is $-(I-M_DM_{D,\tau}^{\dagger})C\bm u_N$. It need not vanish.
Figure~\ref{fig:trace-projection} illustrates the two steps: the matrix $C$ of Eq.~\eqref{eq:matrices} maps the source coefficients to target moments, and the target mass system returns the target coefficients.

For a well-conditioned, full-rank mass matrix the moment system is solved directly, and ${M_{D,\tau}^{\dagger}}$ is simply $M_D^{-1}$. Both transfer directions must use the same pseudoinverse $M_{D,\tau}^{\dagger}$, retaining exactly the same singular modes. Different truncations would in general destroy the transpose relation required for the virtual-work identity in Section~\ref{sec:adjoint}. On a partial interface, however, basis functions near the window boundary may overlap $\Gamma$ only marginally, and $M_D$ becomes severely ill-conditioned. To suppress the associated near-null modes we take the singular value decomposition $M_D = U\Sigma V^{\mathsf T}$ and apply the relative threshold $\tau$ as follows:
\begin{equation}
  {M_{D,\tau}^{\dagger}} = V\,{\Sigma_{\tau}^{\dagger}}\,U^{\mathsf T},
  \qquad
  \bigl({\Sigma_{\tau}^{\dagger}}\bigr)_{kk} =
  \begin{cases}
    \sigma_k^{-1}, & \sigma_k>0\ \text{and}\ \sigma_k \ge \tau\,\sigma_{\max},\\
    0, & \text{otherwise,}
  \end{cases}
  \label{eq:svd}
\end{equation}
so that the projection acts only on the well-resolved trace subspace. Filtering improves conditioning by removing trace directions with little support on the window. Since $\operatorname{range}(P)\subseteq\operatorname{range}(V_\tau)$, the constraint $\bm u_D=P\bm u_N$ sets the discarded target components to zero. The retained modes span the reduced multiplier space in which we test weak continuity. The filtered solution may no longer minimize Eq.~\eqref{eq:projection-minimization} over the full trace space, so we check constant reproduction and accuracy after filtering.

\paragraph{Direction of the map and its kernel} The map $P:\Rbb^{n_N}\to\Rbb^{n_D}$ has a nontrivial kernel whenever $n_N>n_D$. This kernel contains source-trace components that are $L^2$-orthogonal to $T_D^h$, together with any additional components removed by SVD truncation. The target does not see these components, and the return relation $\bm r_N=-P^{\mathsf T}\bm r_D$ assigns them no load. Virtual work therefore vanishes on the kernel, but the exchange is asymmetric. When the target is coarser, its space limits the accuracy of the transfer. Stability also requires a suitable target multiplier space for the pair, according to the discrete inf--sup conditions in~\cite{Brivadis2015}. In the planar tests of Section~\ref{sec:controlled-poisson}, the target is at least as fine as the source: the span-count ratio is $\kappa$ with $\kappa\ge1$. We place the multiplier on the target side. The dimensions in these tests satisfy $n_D\ge n_N$. Injectivity requires $\operatorname{rank}(P)=n_N$, and stability depends on the discrete inf--sup constant. For $\kappa<1$, the components in $\ker P$ receive no load, which acts as a homogeneous Neumann condition on them, and the coupled field is at most as accurate as the coarser target trace. We therefore always take the finer trace as the target and do not consider $\kappa<1$.  The three-dimensional assemblies of Section~\ref{sec:cube-poisson} also use the finer trace as the multiplier (target) space, the same direction as in the planar tests.

\paragraph{Prescribed boundary coefficients} When an interface meets an exterior Dirichlet boundary, the projection must retain the prescribed coefficients. Let $b$ and $f$ index the fixed and free trace coefficients on the target side, and let $b'$ and $f'$ denote the corresponding sets on the source side (whose fixed values $\bm g_{N,b'}$ need not coincide with $\bm g_b$). Throughout, the first index of $C$ refers to the target and the second to the source. Minimization over the free coefficients gives
\begin{equation}
 \bm u_{D,b}=\bm g_b,\qquad
 (M_D)_{ff}\bm u_{D,f}=C_f\bm u_N-(M_D)_{fb}\bm g_b.
 \label{eq:endpoint-preserving-projection}
\end{equation}
Here $C_f$ contains the free target rows of $C$, and $ff$ and $fb$ denote blocks of $M_D$. Any rank filtering is applied to the free block. Once the source trace is likewise split into free and fixed coefficients, the field relation becomes affine,
\begin{equation}
 \bm u_{D,f}=P_{\rm free}\bm u_{N,f'}+\bm c_g,\qquad
 P_{\rm free}={[(M_D)_{ff}]_{\tau}^{\dagger}}C_{ff'},\qquad
 \bm c_g={[(M_D)_{ff}]_{\tau}^{\dagger}}
       (C_{fb'}\bm g_{N,b'}-(M_D)_{fb}\bm g_b),
 \label{eq:affine-trace-map}
\end{equation}
where $[\cdot]_\tau^{\dagger}$ denotes the rank-truncated Moore--Penrose pseudoinverse of Eq.~\eqref{eq:svd}, applied to the free block (reducing to the ordinary inverse when that block is well conditioned).  The second index of $C$ now refers to the free and fixed source coefficients. For fixed boundary data, the admissible variations satisfy $\delta\bm u_{D,f}=P_{\rm free}\delta\bm u_{N,f'}$. The outward reactions therefore balance on the free trace variations through $\bm r_{N,f'}=-P_{\rm free}^{\mathsf T}\bm r_{D,f}$, while the reactions at prescribed coefficients belong to the exterior supports. The adjoint pairs only the linear variation map, and the constant term $\bm c_g$ enters the field constraint alone. Below, $P$ denotes the map on admissible trace variations after the essential coefficients have been removed.

If the prescribed target endpoints coincide with source endpoints, an endpoint-selection matrix $E_b$ can instead express $\bm u_{D,b}=E_b\bm u_N$. Substituting this into Eq.~\eqref{eq:endpoint-preserving-projection} defines the full linear map $P_{\rm bc}$ used in Section~\ref{sec:results-partitioned}. Its restriction to free variations gives the same reaction balance. For output extraction, the endpoint rows also preserve the prescribed exterior output weight, which need not equal the primal boundary data.

\FloatBarrier
\subsection{Residual-based reaction extraction}
\label{sec:extraction}

The same residual gives both the reaction on an interface and the correction to an exterior flux computed with independent patchwise lifts. Let $V_D^h=S_D^h\cap V_D$ and let $T_{D,0}^h=\gamma_D V_D^h$ denote the admissible trace variations. Prescribed exterior coefficients are held fixed. Choose a discrete right inverse $\mathcal L_D^h:T_{D,0}^h\to V_D^h$ of the trace and write $\ell_\lambda^h=\mathcal L_D^h\lambda$. For $\lambda\in T_{D,0}^h$ we define the discrete reaction by
\begingroup \begin{equation}
  \bigl\langle\zeta_D^h,\lambda\bigr\rangle_\Gamma
  \;:=\;
  R_D\bigl(z^h_D;\,\ell^h_\lambda\bigr),
  \label{eq:extraction}
\end{equation}\endgroup
following van~Brummelen et al.~\cite{Brummelen2012}. Here the subscript $D$ denotes the patch on which the projected field is prescribed.

Index the free trace basis by $a=1,\ldots,n_D^{\rm free}$. For a vector field we use $\phi_a\bm e_\ell$ for each Cartesian unit vector $\bm e_\ell$. In scalar notation the reaction moments are
\begingroup \begin{equation}
  (\bm r_D)_a
  =R_D\bigl(z_D^h;\mathcal L_D^h\phi_a\bigr),
  \qquad a=1,\ldots,n_D^{\rm free} .
  \label{eq:weakflux}
\end{equation}\endgroup
A volume basis function is a valid lift of $\phi_a$ if its trace equals $\phi_a$ and its exterior Dirichlet trace vanishes. For example, an interior edge basis function on an open tensor-product patch can be lifted by setting its boundary coefficient to one and all other coefficients to zero. A corner coefficient shared with a prescribed edge cannot be varied independently. At a junction we lift the full admissible trace, including its values on adjacent interfaces.

The entries of $\bm r_D$ are moments, so a variation with coefficients $\bm\lambda$ does work $\bm\lambda^{\mathsf T}\bm r_D$. Let column $a$ of $L_D$ contain the volume coefficients of $\mathcal L_D^h\phi_a$. Linearity in the test function gives
\begingroup \begin{equation}
 \bm r_D=L_D^{\mathsf T}\bm R_D(\bm U_D),
 \label{eq:reaction-algebraic}
\end{equation}\endgroup
where $\bm R_D$ is assembled \emph{before} eliminating prescribed rows. For linear problems it contains the stiffness contribution $K_D\bm U_D$ minus the volume and prescribed Neumann loads $\bm f_D$. Thus a coordinate lift simply selects a row of $K_D\bm U_D-\bm f_D$. Two admissible lifts of the same trace differ by a free test with zero interface trace. Their reactions agree at equilibrium, and their difference measures the unresolved residual on that test for an inexact solve.

\paragraph{An output spanning two patches} Consider a weighted flux on an exterior Dirichlet boundary. The weight $w$ specifies the output and may differ from the prescribed state. On each patch choose a test function with coefficients $\bm\ell_i$ that extends $w$ from the output boundary and vanishes on the remaining exterior Dirichlet boundary. Its interface coefficients are $\bm\eta_i$. We call the lifts \emph{local} when selected independently. Their residual sum is
\[
 J_h^{\rm loc}=\sum_{i=N,D}\bm\ell_i^{\mathsf T}\bm R_i(\bm U_i).
\]
The residuals exclude the exchanged interface loads. The free interface rows contribute $\bm\eta_N^{\mathsf T}\bm r_N+\bm\eta_D^{\mathsf T}\bm r_D$, where equilibrium on free variations gives $\bm r_N=-P_{\rm free}^{\mathsf T}\bm r_D$. For the output lift, we retain the prescribed endpoint weights in the projection. For the endpoint-preserving projection with coincident endpoints, the mismatch is $\bm\delta=P_{\rm bc}\bm\eta_N-\bm\eta_D$, where $P_{\rm bc}$ denotes the full map defined in Section~\ref{sec:trace}. Without prescribed endpoints, $\bm\delta=P\bm\eta_N-\bm\eta_D$. If $\bm\delta$ vanishes at the prescribed exterior coefficients, replacing $\bm\ell_D$ by $\bm\ell_D+L_D\bm\delta_{\rm free}$ changes the residual sum by $\bm\delta_{\rm free}^{\mathsf T}L_D^{\mathsf T}\bm R_D$. Hence
\begin{equation}
 J_h^{\rm cmp}=J_h^{\rm loc}
       +\bm r_D^{\mathsf T}\bm\delta_{\rm free}.
\label{eq:compatible-output-lift}
\end{equation}
For a fixed discrete solution, the correction changes only the evaluation of the output. It is inadmissible if the projection changes a prescribed endpoint weight. In the singular L-shaped problem of Section~\ref{sec:results-partitioned}, we therefore solve the coupled problem again with an endpoint-preserving projection and compare both lifts on that solution. At equilibrium, compatible lifts of the same exterior data give the same output because their difference is an admissible test function.

\FloatBarrier
\subsection{Adjoint reaction transfer and interface virtual-work balance}
\label{sec:adjoint}

The reaction $\bm r_D$ of Section~\ref{sec:extraction} is computed on the Dirichlet side and must be transferred to the Neumann participant, whose trace space $T^h_N$ differs from $T^h_D$.  We require the transfer to preserve interface virtual work. With the sign convention of Section~\ref{sec:model-reaction} ($\bm r_i$ is the reaction acting on subdomain $i$), the total virtual work of the two interface reactions must vanish for every discrete trace variation $\delta\bm{u}_N$ of the Neumann side, transported to the Dirichlet side by the trace projection defined in Eq.~\eqref{eq:projection},
\begingroup
\begin{equation}
  \delta\bm{u}_D^{\mathsf T}\,\bm{r}_D
  \;+\;
  \delta\bm{u}_N^{\mathsf T}\,\bm{r}_N \;=\;0 ,
  \qquad
  \delta\bm{u}_D = P\,\delta\bm{u}_N .
  \label{eq:virtualwork}
\end{equation}
\endgroup
Substituting $\delta\bm u_D=P\delta\bm u_N$ gives $\delta\bm{u}_N^{\mathsf T}(P^{\mathsf T}\bm{r}_D+\bm{r}_N)=0$ for arbitrary $\delta\bm{u}_N$, so the reaction has to be transferred by the \emph{adjoint} of the trace projection, with a change of sign,
\begingroup
\begin{equation}
  \bm{r}_N \;=\; -P^{\mathsf T}\,\bm{r}_D
  \;=\; -C^{\mathsf T}\bigl({M_{D,\tau}^{\dagger}}\bigr)^{\mathsf T}\bm{r}_D .
  \label{eq:adjoint}
\end{equation}
\endgroup
With the return map $-P^{\mathsf T}$, Eq.~\eqref{eq:virtualwork} follows algebraically. Its consequence for the coupled problem is established in Section~\ref{sec:relation}: the exchange fixed point satisfies the same constrained equations as the global realization, for linear and nonlinear subdomain residuals alike. For linear subdomains with symmetric positive definite interface Schur complements, it is moreover the stationary point of the constrained energy, and the interface operator is symmetric positive definite. This is the classical conservative pairing of Farhat et al.~\cite{Farhat1998}, applied here to the residual-based reaction of Eq.~\eqref{eq:weakflux}. With the symmetric mass operator and the same spectral filter in both directions, Eq.~\eqref{eq:adjoint} is realized as the filtered mass solve $\bm\chi_D = {M_{D,\tau}^{\dagger}}\bm{r}_D$ followed by $\bm{r}_N = -C^{\mathsf T}\bm\chi_D$. The Neumann participant applies $\bm{r}_N$ directly as a natural boundary load. Since $\bm r_D$ is already a load vector, no further mass weighting, re-projection, or interpolation is involved.

The sign of the return load is fixed by the convention that $\bm r_i$ acts on subdomain~$i$. A solver that stores the negated residual $-\bm R(\bm U)$ transmits $+P^{\mathsf T}$ of that stored vector, which is equivalent. The convention must be specified at the participant boundary independently of the face-parameter orientation. Discrete virtual-work preservation also requires the return transfer to use the transpose of the primal map, including any spectral filtering or damping. An independently constructed return projection generally does not satisfy Eq.~\eqref{eq:virtualwork}.

\begin{figure}[!htbp]
  \centering
  \includegraphics[width=.82\linewidth]{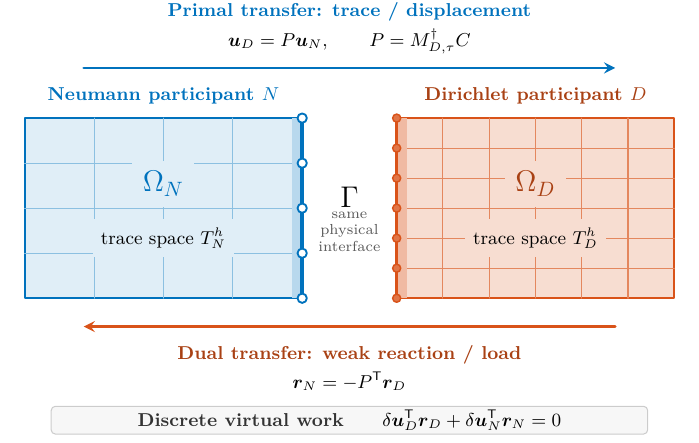}
  \caption{Variationally consistent interface transfer. Traces are mapped by $P=M_{D,\tau}^{\dagger}C$ and residual-based reactions by its transpose, with the sign set by the reaction convention. The separated edges depict one physical interface with independent trace discretizations.}
  \label{fig:transfer-schematic}
\end{figure}

\FloatBarrier
\subsection{Work consistency and conditional accuracy}
\label{sec:stability-consistency}\label{sec:theoretical-convergence}

Discrete virtual-work balance in Eq.~\eqref{eq:virtualwork} holds algebraically for any assembled map paired with its transpose, including rank-filtered maps. Accuracy, however, additionally requires stable trace pairings, appropriate approximation and cross-point conditions~\cite{Brivadis2015}, and quadrature that resolves both trace partitions~\cite{BrivadisQuadrature2015}.

We first derive a bound for the weighted flux error in a conforming Poisson discretization with exact integration and exactly represented Dirichlet data. Let $e_h=u_D-u_D^h$ and choose an admissible discrete lift $\ell$ of an exactly representable output weight $\lambda$. The exact reaction minus its residual approximation is $J_\lambda(e_h)=a_D(e_h,\ell)$ because the applied loads cancel. Let $\mathcal H\lambda$ have the same Dirichlet trace as $\ell$ and satisfy $a_D(v,\mathcal H\lambda)=0$ for every homogeneous test $v$. Then $z=\ell-\mathcal H\lambda$ is homogeneous and $a_D(e_h,\mathcal H\lambda)=0$. Galerkin orthogonality gives, for any homogeneous discrete $z_h$,
\begin{equation}
  J_\lambda(e_h)
  =a_D(e_h,z)
  =a_D(e_h,z-z_h),
  \label{eq:flux-goal-error}
\end{equation}
and hence
\begin{equation}
  \bigl|J_\lambda(e_h)\bigr|
  \;\le\;
  c_J\,\lVert u_D-u_D^h\rVert_E
     \lVert z-z_h\rVert_E.
  \label{eq:flux-goal-bound}
\end{equation}
Energy errors of orders $h^{s_u}$ and $h^{s_z}$ give an upper bound of order $h^{s_u+s_z}$ for this output error. A projected weight introduces an additional approximation error.

For non-matching patches, the projected constraint permits a jump in the discrete trace. Testing the exact equations with a discrete function then leaves the interface reaction paired with this jump. The preceding orthogonality argument does not control this consistency term. The conforming rates therefore serve only as references for the coupled tests.

\FloatBarrier
\subsection{Global realization}
\label{sec:monolithic}

Assuming homogeneous exterior Dirichlet data (or a compatible boundary lift), the global realization collects the independent subdomain residuals into a single constrained system. This system serves as the algebraic reference for the partitioned scheme. With the stacked volume state and residual vectors
\begingroup \begin{equation}
  \bm U=(\bm U_1^{\mathsf T},\ldots,\bm U_{N_{\mathrm{sub}}}^{\mathsf T})^{\mathsf T},
  \qquad
  \bm R(\bm U)=\bigl(\bm R_1(\bm U_1)^{\mathsf T},\ldots,\bm R_{N_{\mathrm{sub}}}(\bm U_{N_{\mathrm{sub}}})^{\mathsf T}\bigr)^{\mathsf T},
  \label{eq:global-blocks}
\end{equation}\endgroup
the source and target trace coefficients of every oriented interface satisfy
\begin{equation}
  \bm u_t=P_{ts}\bm u_s,
  \qquad P_{ts}={M_{t,\tau}^{\dagger}}C_{ts}.
  \label{eq:global-primal}
\end{equation}
Once trace-extraction matrices embed these relations in the global vector, all homogeneous interface and essential constraints take the form $B\bm U=\bm0$. Let the full-column-rank transformation $Z$ parameterize the admissible space,
\begin{equation}
  \bm U=Z\bm q,\qquad \operatorname{range}(Z)=\ker(B) .
  \label{eq:global-transformation}
\end{equation}
The same transformation acts on trial coefficients and on test variations, $\delta\bm U=Z\delta\bm q$, so restricting the trial and test spaces of the global problem gives the condensed \begingroup system
\begin{equation}
  Z^{\mathsf T}\bm R(Z\bm q)=\bm 0,
  \label{eq:global-reduced}
\end{equation}\endgroup
which is solved by Newton's method with the tangent $Z^{\mathsf T}(\partial\bm R/\partial\bm U)Z$. In the linear special case, with $K=\operatorname{diag}(K_1,\ldots,K_{N_{\mathrm{sub}}})$ and $\bm f$ stacked accordingly, it reduces to the linear system $Z^{\mathsf T}KZ\bm q=Z^{\mathsf T}\bm f$. Alternatively, introducing Lagrange multipliers $\bm\zeta$ for $B\bm U=\bm 0$ gives the saddle-point equations
\begingroup \begin{equation}
  \bm R(\bm U)+B^{\mathsf T}\bm\zeta=\bm 0,
  \qquad
  B\bm U=\bm 0 .
  \label{eq:global-kkt}
\end{equation}\endgroup
We construct $Z$ from the nullspace of the constraints or by acyclic source--target elimination. For graphs with cycles or cross-points, we use Eq.~\eqref{eq:global-kkt} to avoid choosing an elimination order at shared vertices. Under the same constraints, both forms admit the same primal fields. Neither requires a $C^0/C^1$ penalty or an interface iteration.
Equivalently, Eq.~\eqref{eq:global-primal} can be assembled in moment form $M_t\bm u_t=C_{ts}\bm u_s$ with eigenvalue filtering and rank-revealing QR, as done in Section~\ref{sec:cube-poisson}. Fixed-point equivalence with the partitioned scheme holds whenever both sides share the same rank selection.

Although only $P_{ts}$ appears explicitly in
the constraints of Eq.~\eqref{eq:global-primal}, its adjoint is already contained in the
stationarity of the reduced problem. Let $\bm r_s$ and $\bm r_t$ be the
interface reactions of one source--target pair. Every admissible
variation supported on the traces of this pair (away from edges and cross-points)
satisfies $\delta\bm u_t=P_{ts}\delta\bm u_s$, and hence
\begin{equation}
  0=\delta\bm u_t^{\mathsf T}\bm r_t
    +\delta\bm u_s^{\mathsf T}\bm r_s
   =\delta\bm u_s^{\mathsf T}
      \bigl(P_{ts}^{\mathsf T}\bm r_t+\bm r_s\bigr)
  \quad\Longrightarrow\quad
  \bm r_s=-P_{ts}^{\mathsf T}\bm r_t .
  \label{eq:global-adjoint-reaction}
\end{equation}
The monolithic branch therefore uses the same primal--adjoint pair as the
partitioned one. The only difference is that $P^{\mathsf T}$ arises implicitly
as the reaction of the constrained trial space instead of being
transmitted as interface data. For Kirchhoff--Love shells, displacement
and fold-aware scalar normal-rotation constraints are stacked in $B$, and
their line-force and bending-moment reactions follow from the
corresponding adjoint blocks by the same argument (Section~\ref{sec:shell-extension}).

\FloatBarrier
\subsection{Partitioned realization and relation to the global solve}
\label{sec:iteration}\label{sec:relation}
In the partitioned realization each subdomain residual $\bm R_i$ and its tangent stay with their participant. In each iteration, the Neumann trace is projected to the Dirichlet participant, which solves $\bm R_D=\bm 0$ under this essential condition and returns its residual-based reaction via the signed adjoint map. The Neumann participant then applies this reaction as a natural load, solves $\bm R_N=\bm 0$, and produces the updated trace. Each subdomain solve is a Newton iteration, reducing to a single linear solve when $\bm R_i(\bm U_i)=K_i\bm U_i-\bm f_i$. The reaction is evaluated only after the Newton iteration has converged (Section~\ref{sec:model-reaction}). For the concatenated interface data this is the fixed-point iteration
\begin{equation}
 \bm x^{k+1}=H(\bm x^k),\qquad \bm\varrho^k=H(\bm x^k)-\bm x^k.
 \label{eq:fixedpoint}
\end{equation}

\begingroup
\paragraph{Fixed point} At a fixed point of the two-subdomain iteration, the Dirichlet participant satisfies $\bm R_D=\bm 0$ on its free degrees of freedom with $\bm u_D=P\bm u_N$. The Neumann participant satisfies $\bm R_N=\bm 0$ on its interior degrees of freedom and $L_N^{\mathsf T}\bm R_N+P^{\mathsf T}L_D^{\mathsf T}\bm R_D=\bm 0$ on its trace. These are the rows of $Z^{\mathsf T}\bm R(Z\bm q)=\bm 0$ in Eq.~\eqref{eq:global-reduced}. If the two realizations use identical local discretizations, boundary data, quadrature, trace maps, retained subspaces, and sign conventions, these equilibrium conditions imply that the fixed point satisfies the global constrained equations~\eqref{eq:global-kkt} for both linear and nonlinear residuals. Changing the return operator generally alters the projected equilibrium equations. We check geometry coincidence, normal orientation, retained mass ranks, and work defects independently of the iteration residual.\endgroup

\paragraph{Convergence of the iteration}
We use the interface quasi-Newton method with an inverse Jacobian approximated by a least-squares model (IQN--ILS)~\cite{Degroote2009} or Anderson acceleration~\cite{Anderson1965}. The convergence factor depends on the relative interface responses of the subdomains~\cite{QuarteroniValli1999}. The unrelaxed iteration may diverge even with exact work balance.

In the linear special case, this dependence can be expressed through the symmetric positive definite interface Schur complements $S_D$ and $S_N$ and condensed loads $\bm\beta_D$ and $\bm\beta_N$. The Dirichlet reaction is $\bm r_D=S_D\bm u_D-\bm\beta_D$, and the Neumann solve is $S_N\bm u_N^{k+1}=\bm\beta_N-P^{\mathsf T}(S_DP\bm u_N^k-\bm\beta_D)$.
\emph{(i) Fixed point.} The fixed-point condition above becomes $(S_N+P^{\mathsf T}S_DP)\bm u_N=\bm\beta_N+P^{\mathsf T}\bm\beta_D$, which is the interface condensation of $Z^{\mathsf T}KZ\bm q=Z^{\mathsf T}\bm f$. Its operator is symmetric positive definite, and the solution is the stationary point of the energy restricted to $\bm u_D=P\bm u_N$.
\emph{(ii) Contraction.} The iteration matrix is $-\Theta$, where $\Theta=S_N^{-1}P^{\mathsf T}S_DP$ has real, nonnegative eigenvalues $\mu$. With exact subdomain solves and symmetric positive definite $S_D$ and $S_N$, the unrelaxed iteration converges if and only if $\mu_{\max}<1$. Relaxation by $\omega_{\mathrm r}$ gives a convergence factor of $\max|1-\omega_{\mathrm r}(1+\mu)|$, so $0<\omega_{\mathrm r}<2/(1+\mu_{\max})$ is necessary and sufficient for convergence. A large $\mu_{\max}$ restricts the admissible relaxation factors, whereas the convergence factor depends on the full range of eigenvalues. Quasi-Newton acceleration avoids the choice of a fixed $\omega_{\mathrm r}$.
\begingroup With nonlinear residuals, $S_D$ and $S_N$ become state-dependent condensed tangents that change at every step and need not remain symmetric positive definite. Any bound on $\omega_{\mathrm r}$ is then at best local, and the unrelaxed iteration may diverge.\endgroup\par
A normalized stopping criterion based on the fixed-point defect is $\|\bm\varrho^k\|/\max(1,\|\bm x^k\|)\le\varepsilon_{\mathrm{it}}$. Under acceleration, the accepted increment $\bm x^{k+1}-\bm x^k$ generally differs from the fixed-point defect $H(\bm x^k)-\bm x^k$ of Eq.~\eqref{eq:fixedpoint}.
The same exchange could be applied to multiple channels, such as displacement
and rotation, provided that the solver can extract the corresponding forces
and moments.

\paragraph{Data exchange}
During initialization, the participants exchange interface knot vectors, spline degrees, and physical control points, together with weights for rational NURBS traces. Each side can then evaluate the neighboring trace basis and identify the physical interface window. The matrices $M_D$ and $C$ are assembled once. After separating prescribed and free trace coefficients, we store $P$, $\bm c_g$, and the adjoint $P^{\mathsf T}$. Subsequent iterations exchange only trace coefficients and residual reaction vectors, while the transfer itself is carried out by $P$ and its transpose.

\section{Numerical verification on Poisson problems}
\label{sec:results}

\begingroup \begingroup
In this section each subdomain solves the Poisson problem of Table~\ref{tab:model-problems},
\begin{equation}
  -\nabla\cdot\bigl(k_i\,\nabla u_i\bigr) = f_i \ \text{in } \Omega_i ,
  \qquad
  u_i = g_{D,i} \ \text{on } \Gamma_{D,i},
  \qquad
  k_i\nabla u_i\cdot\bm n_i = g_{N,i} \ \text{on } \Gamma_{N,i},
  \label{eq:strong}
\end{equation}
with a scalar coefficient $k_i(\bm x)$. The residual has the linear form of Eq.~\eqref{eq:linear-residual} with
\begin{equation}
  a_i(u,v):=\int_{\Omega_i}k_i\nabla u\cdot\nabla v\dd\Omega,
  \qquad
  b_i(v):=\int_{\Omega_i}f_i v\dd\Omega
           +\int_{\Gamma_{N,i}}g_{N,i}v\dd\Gamma ,
  \label{eq:subdomain-forms}
\end{equation}
and the reaction is the normal flux $k_i\nabla u_i\cdot\bm n_i$.
\endgroup

\paragraph{Implementation} The partitioned benchmarks use subdomain solvers implemented in G+Smo~\cite{Mantzaflaris2020GSmo}. Partitioned runs exchange trace coefficients and residual-based reaction vectors through preCICE~\cite{Bungartz2016,Chourdakis2022}, with all participants running serially.

\endgroup The planar benchmarks examine three aspects in sequence. Section~\ref{sec:results-brummelen} compares residual-based and direct flux extraction on a fixed single-domain solution. Section~\ref{sec:controlled-poisson} tests how the exchanged reaction affects coupled-field accuracy on full and partial non-nested interfaces. Section~\ref{sec:results-partitioned} examines how incompatible output lifts affect flux convergence on the singular L-shaped problem with non-nested traces. Section~\ref{sec:cube-poisson} examines two three-dimensional assemblies. Section~\ref{sec:window-refinement} isolates the effect of interface quadrature under refinement.

\FloatBarrier
\subsection{Flux extraction on a fixed primal solution}
\label{sec:results-brummelen}

On each mesh, we evaluate the same boundary flux functional by direct
differentiation and by the weak-residual extraction of
Section~\ref{sec:extraction}, keeping the single-domain solution fixed.
The smooth and corner-singular problems provide reference output
convergence rates before interface coupling is introduced.

\paragraph{Problem setup}

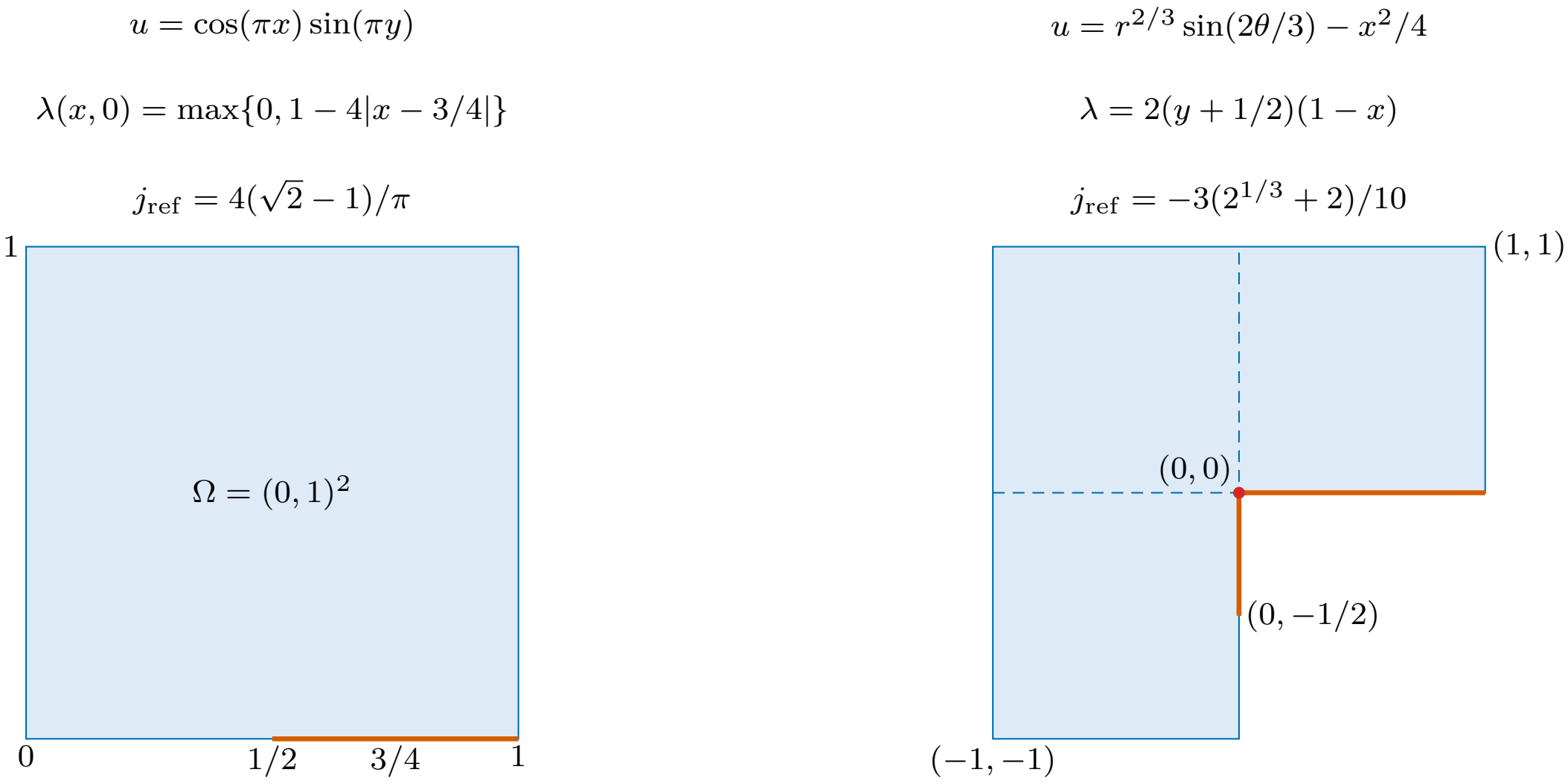
\begin{figure}[!htbp]
  \centering
 \begin{subfigure}[t]{.49\linewidth}
  \centering
  \begin{tikzpicture}[x=.265\linewidth,y=.265\linewidth,font=\footnotesize,inner sep=1.5pt]
    \path[use as bounding box] (-1.84,-1.34) rectangle (1.84,2.08);
    \node at (0,1.90) {$u=\cos(\pi x)\sin(\pi y)$};
    \node at (0,1.55) {$\lambda(x,0)=\max\{0,1-4|x-3/4|\}$};
    \node at (0,1.20) {$j_{\mathrm{ref}}=4(\sqrt{2}-1)/\pi$};
    \draw[draw=vccBlue,fill=vccBlueLight] (-1,-1) rectangle (1,1);
    \node at (0,0) {$\Omega=(0,1)^2$};
    \draw[vccOrange,line width=1.25pt] (0,-1)--(1,-1);
    \node[left] at (-1,1) {$1$};
    \node[below] at (-1,-1) {$0$};
    \node[below] at (0,-1) {$1/2$};
    \node[below] at (.5,-1) {$3/4$};
    \node[below] at (1,-1) {$1$};
  \end{tikzpicture}
  \caption{Smooth problem with the hat function of \cite[Eq.~(5)]{Brummelen2012}}
 \end{subfigure}\hfill
 \begin{subfigure}[t]{.49\linewidth}
  \centering
  \begin{tikzpicture}[x=.265\linewidth,y=.265\linewidth,font=\footnotesize,inner sep=1.5pt]
    \path[use as bounding box] (-1.84,-1.34) rectangle (1.84,2.08);
    \node at (0,1.90) {$u=r^{2/3}\sin(2\theta/3)-x^2/4$};
    \node at (0,1.55) {$\lambda=2(y+1/2)(1-x)$};
    \node at (0,1.20) {$j_{\mathrm{ref}}=-3(2^{1/3}+2)/10$};
    \draw[draw=vccBlue,fill=vccBlueLight] (-1,-1)--(0,-1)--(0,0)--(1,0)--(1,1)--(-1,1)--cycle;
    \draw[vccBlue,densely dashed] (-1,0)--(0,0)--(0,1);
    \draw[vccOrange,line width=1.25pt] (0,-.5)--(0,0)--(1,0);
    \fill[vccRed] (0,0) circle (1.5pt);
    \node[above left] at (0,0) {$(0,0)$};
    \node[right] at (0,-.5) {$(0,-1/2)$};
    \node[right] at (1,1) {$(1,1)$};
    \node[below] at (-1,-1) {$(-1,-1)$};
  \end{tikzpicture}
  \caption{Singular problem}
 \end{subfigure}
  \caption{Poisson flux-recovery tests, showing domains, exact solutions, output
  weights, and reference values. Thick orange lines mark the weighted boundary. In (b), dashed lines separate the three unit squares and
  the red point marks the re-entrant corner. The weight is zero on the
  remaining boundary.}
  \label{fig:poisson-model-setup}
\end{figure}

Figure~\ref{fig:poisson-model-setup} summarizes the two model problems
of~\cite[Sec.~3]{Brummelen2012}, both with Dirichlet data on the entire
boundary. We use open uniform B-spline spaces of degree $p=1,2,3$ and project the Dirichlet data in $L^2$ over the full boundary, sharing the corner coefficients. On the square, the hat function on $y=0$ has support $[1/2,1]$ and peaks at $x=3/4$. We give the interior knots $x=1/2$ and $x=3/4$ multiplicity $p$ so that all three degrees represent the weight exactly. The L-shaped domain consists of three unit squares with matching traces and $C^{p-1}$ splines within each patch. We project the output weight separately on each weighted edge with its endpoint values fixed. For the cubic tests we use four Gauss points per boundary knot span and nine per direction for the square's volume load.

The two evaluations are
\[
\underbrace{j_{\mathrm d}(u^h)=\int_{\Gamma_{\mathrm D}}
\lambda\,\partial_n u^h\,\mathrm ds}_{\text{direct evaluation}},
\qquad
\underbrace{j_{\mathrm e}(u^h)=a(u^h,\ell^h_\lambda)
-b(\ell^h_\lambda)}_{\text{residual extraction}}.
\]

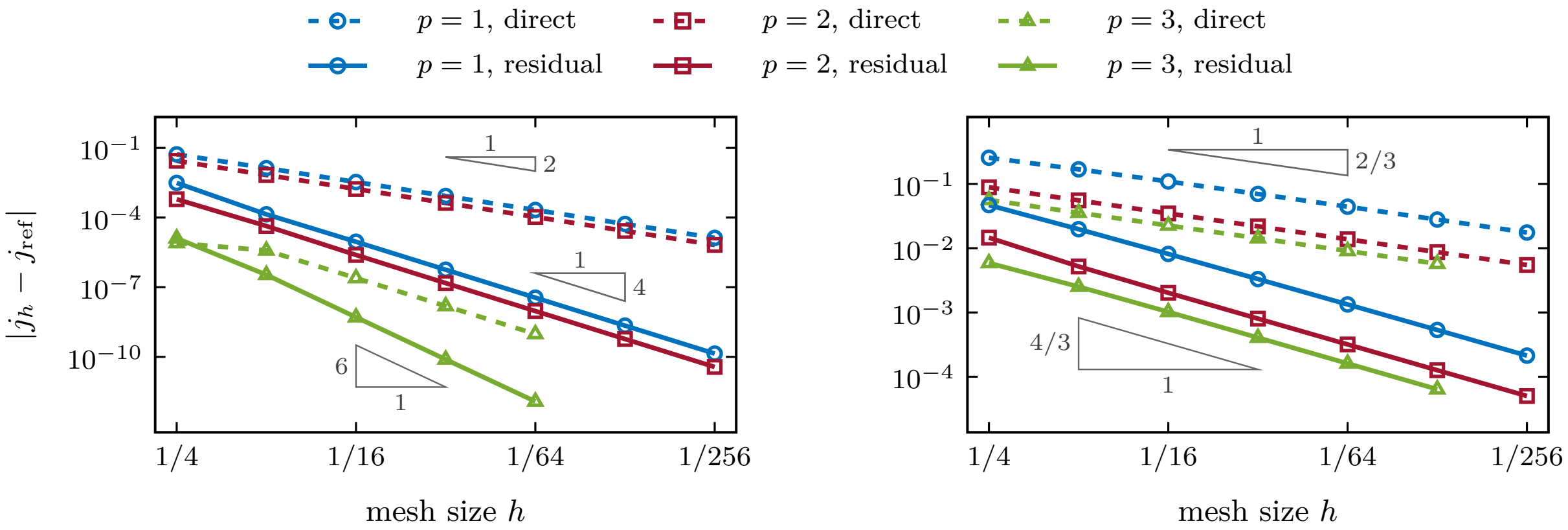
\begin{figure}[!htbp]
 \centering
 {\hypersetup{linkcolor=black}\ref{leg:fluxall}}\par\medskip
 \begin{subfigure}[b]{.485\linewidth}
  \centering
  \begin{tikzpicture}
   \begin{axis}[
     fig9 axis,
     width=0.92\linewidth,
     height=4.8cm,
     xmode=log,ymode=log,x dir=reverse,
     xtick={0.25,0.0625,0.015625,0.00390625},
     xticklabels={$1/4$,$1/16$,$1/64$,$1/256$},
     ytick={1e-1,1e-4,1e-7,1e-10},
     ymin=3e-13,ymax=4e-1,
     xminorticks=false,
     xlabel={mesh size $h$},
     ylabel={$|j_h-j_{\mathrm{ref}}|$},
     legend to name=leg:fluxall,
     legend columns=3,
     legend style={draw=none,fill=none,font=\footnotesize,column sep=12pt,row sep=2pt},
   ]
    \addplot[fig9 blue,dashed,mark=o,mark size=1.9pt]
      table[x=h,y=p1_direct]{figures/verification/flux_degrees_square.dat};
    \addlegendentry{$p=1$, direct}
    \addplot[fig9 red,dashed,mark=square,mark size=1.8pt]
      table[x=h,y=p2_direct]{figures/verification/flux_degrees_square.dat};
    \addlegendentry{$p=2$, direct}
    \addplot[fig9 green,dashed,mark=triangle,mark size=2.1pt]
      table[x index=0,y index=1,restrict expr to domain={\thisrowno{0}}{0.015:0.3}]{figures/verification/cubic_square.dat};
    \addlegendentry{$p=3$, direct}
    \addplot[fig9 blue,mark=o,mark size=1.9pt]
      table[x=h,y=p1_extraction]{figures/verification/flux_degrees_square.dat};
    \addlegendentry{$p=1$, residual}
    \addplot[fig9 red,mark=square,mark size=1.8pt]
      table[x=h,y=p2_extraction]{figures/verification/flux_degrees_square.dat};
    \addlegendentry{$p=2$, residual}
    \addplot[fig9 green,mark=triangle,mark size=2.1pt]
      table[x index=0,y index=2,restrict expr to domain={\thisrowno{0}}{0.015:0.3}]{figures/verification/cubic_square.dat};
    \addlegendentry{$p=3$, residual}

    \draw[black!60,line width=0.5pt]
      (axis cs:0.03125,0.04) -- (axis cs:0.015625,0.04) -- (axis cs:0.015625,0.01) -- cycle;
    \node[anchor=south,font=\scriptsize,inner sep=1.5pt,text=black!75] at (axis cs:0.0221,0.04) {$1$};
    \node[anchor=west,font=\scriptsize,inner sep=2pt,text=black!75] at (axis cs:0.015625,0.02) {$2$};

    \draw[black!60,line width=0.5pt]
      (axis cs:0.015625,4.0e-7) -- (axis cs:0.0078125,4.0e-7) -- (axis cs:0.0078125,2.5e-8) -- cycle;
    \node[anchor=south,font=\scriptsize,inner sep=1.5pt,text=black!75] at (axis cs:0.01105,4.0e-7) {$1$};
    \node[anchor=west,font=\scriptsize,inner sep=2pt,text=black!75] at (axis cs:0.0078125,1.0e-7) {$4$};

    \vccSlope{0.0625}{0.03125}{5e-12}{3.2e-10}{6}
   \end{axis}
  \end{tikzpicture}
  \caption{Square}
 \end{subfigure}\hfill
 \begin{subfigure}[b]{.485\linewidth}
  \centering
  \begin{tikzpicture}
   \begin{axis}[
     fig9 axis,
     width=0.92\linewidth,
     height=4.8cm,
     xmode=log,ymode=log,x dir=reverse,
     xtick={0.25,0.0625,0.015625,0.00390625},
     xticklabels={$1/4$,$1/16$,$1/64$,$1/256$},
     ytick={1e-1,1e-2,1e-3,1e-4},
     ymin=2.5e-5,ymax=6e-1,
     xminorticks=false,
     xlabel={mesh size $h$},
   ]
    \addplot[fig9 blue,dashed,mark=o,mark size=1.9pt]
      table[x=h,y=p1_direct]{figures/verification/flux_degrees_lshape.dat};
    \addplot[fig9 red,dashed,mark=square,mark size=1.8pt]
      table[x=h,y=p2_direct]{figures/verification/flux_degrees_lshape.dat};
    \addplot[fig9 green,dashed,mark=triangle,mark size=2.1pt]
      table[x index=0,y index=1]{figures/verification/cubic_lshape.dat};
    \addplot[fig9 blue,mark=o,mark size=1.9pt]
      table[x=h,y=p1_extraction]{figures/verification/flux_degrees_lshape.dat};
    \addplot[fig9 red,mark=square,mark size=1.8pt]
      table[x=h,y=p2_extraction]{figures/verification/flux_degrees_lshape.dat};
    \addplot[fig9 green,mark=triangle,mark size=2.1pt]
      table[x index=0,y index=2]{figures/verification/cubic_lshape.dat};

    \draw[black!60,line width=0.5pt]
      (axis cs:0.0625,0.34) -- (axis cs:0.015625,0.34) -- (axis cs:0.015625,0.1349) -- cycle;
    \node[anchor=south,font=\scriptsize,inner sep=1.5pt,text=black!75] at (axis cs:0.03125,0.34) {$1$};
    \node[anchor=west,font=\scriptsize,inner sep=2pt,text=black!75] at (axis cs:0.015625,0.214) {$2/3$};

    \vccSlope{0.125}{0.03125}{1.3e-4}{8.25e-4}{4/3}
   \end{axis}
  \end{tikzpicture}
  \caption{L-shaped domain}
 \end{subfigure}
 \caption{Absolute errors in the weighted normal flux for the problems in Figure~\ref{fig:poisson-model-setup}. Each pair of curves uses the same discrete solution. Triangles mark the reference orders $2$, $4$, and $6$ on the square and $2/3$ and $4/3$ on the L-shaped domain. The cubic series ends at $h=1/64$ on the square and $1/128$ on the L-shaped domain.}

  \label{fig:brummelen-repro}
\end{figure}

\paragraph{Results}

On the square, direct evaluation converges at order two for $p=1,2$ and order four for $p=3$ (Figure~\ref{fig:brummelen-repro}a). Residual extraction gives orders four, four, and six, respectively. For cubics the errors at $h=1/64$ are $9.66\times10^{-10}$ and $1.20\times10^{-12}$, giving last-step rates of $4.00$ and $6.01$. We exclude $h=1/128$ from the square plot and rate estimates because the residual error reaches $1.3\times10^{-14}$. The unusually high order for linear splines remains specific to this test.

To check the effect of the hat weight, we repeat the cubic test with simple interior knots and the smooth weight $\lambda=x(1-x)^2$ along the entire bottom edge. The exact output is $1/\pi-12/\pi^3$. Between $h=1/32$ and $1/64$ the rates are $4.02$ and $5.94$. The separation therefore persists without repeated interior knots. For a re-entrant corner of angle $3\pi/2$, the leading singular exponent $2/3$ suggests an output rate of $4/3$ if both primal and dual solutions contain that singularity. On the L-shaped domain the singularity limits the rates for all three degrees (Figure~\ref{fig:brummelen-repro}b). For $p=3$ the final rates are $0.66$ and $1.33$, with errors $5.73\times10^{-3}$ and $6.38\times10^{-5}$ at $h=1/128$.

These tests change only the evaluation of a fixed solution. We next use the computed reaction as data for a neighboring patch.

\FloatBarrier
\subsection{Non-matching Poisson coupling on full and partial interfaces}
\label{sec:controlled-poisson}

\begin{figure}[!htbp]
 \centering
 \begin{subfigure}[t]{.49\linewidth}
  \centering
  \includegraphics[width=.8\linewidth]{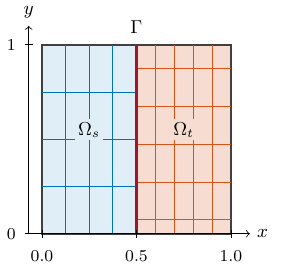}
  \caption{Full interface}
 \end{subfigure}\hfill
 \begin{subfigure}[t]{.49\linewidth}
  \centering
  \includegraphics[width=.8\linewidth]{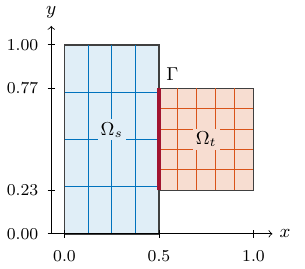}
  \caption{Partial window}
 \end{subfigure}
 \caption{Non-matching Poisson setups. The partial interface lies on $x=1/2$, $0.23<y<0.77$, and joins a full-height
 source patch to a shorter target patch. Thin lines illustrate the independent knot partitions;
 the highlighted segment is the coupled window. Exact Dirichlet data are
 imposed on the vertical edges $x=0$ and $x=1$. All other exterior
 segments receive the exact Neumann data.}
 \label{fig:controlled-poisson-setup}
\end{figure}

A smooth two-patch problem isolates how trace mismatch, the exchanged
reaction, and the extent of the coupled interface affect field
convergence.
Figure~\ref{fig:controlled-poisson-setup}(a) shows the unit square split at $x=1/2$. We prescribe
\begin{equation}
 u_{\mathrm{ex}}=\exp(x+0.3y),\qquad
 -\Delta u_{\mathrm{ex}}=-1.09\exp(x+0.3y).
 \label{eq:controlled-poisson}
\end{equation}
We prescribe the exact solution on the edges $x=0$ and $x=1$ and the exact normal derivative on
the horizontal exterior edges. Quadratic and cubic splines are tested
on four meshes with $n=4,8,16,32$ source knot spans in each parameter direction
and $h=1/n$. The matching case uses identical knot vectors on both
sides. In the non-matching cases, the target has $\kappa n$ spans,
$\kappa=1,2,4$, with internal tangential knots at $(k+0.37)/(\kappa n)$. Dirichlet
coefficients are obtained by spline interpolation of the boundary data.
Interface integrals are evaluated on the common partition induced by
both knot vectors, with eight Gauss points per interval. The interface
mass pseudoinverse uses a relative singular-value cutoff of $10^{-12}$.

\paragraph{Solver verification}
With residual-based reactions, static condensation, a multiplier formulation of the projected constraint, and the Anderson-accelerated Dirichlet--Neumann iteration agree to within $3\times10^{-13}$ in the full- and partial-interface tests. The iteration uses a normalized fixed-point tolerance of $10^{-12}$. In a separate test (not plotted), the coupling reproduces the linear solution $u_{\rm ex}=x+0.3y$ with zero source to within $5\times10^{-13}$.

\begin{figure}[!htbp]
 \centering
 \begin{subfigure}[t]{.485\linewidth}
  \centering
  \begin{tikzpicture}
   \begin{axis}[
     fig9 axis,
     width=0.92\linewidth,
     height=4.7cm,
     xmode=log,ymode=log,x dir=reverse,
     xtick={0.25,0.125,0.0625,0.03125},
     xticklabels={$1/4$,$1/8$,$1/16$,$1/32$},
     ytick={1e-4,1e-6,1e-8,1e-10},
     ymin=5e-11,ymax=1e-3,
     xminorticks=false,
     xlabel={mesh size $h$},
     ylabel={$\|u-u_h\|_{L^2}$},
     legend columns=2,
     legend style={at={(0.5,1.03)},anchor=south,draw=none,fill=none,font=\footnotesize,column sep=6pt,row sep=1pt},
   ]
    \addplot[fig9 blue,dashed] table[x=h,y=p2_match]{figures/verification/poisson_controlled.dat};
    \addlegendentry{$p=2$, matching}
    \addplot[fig9 green,dashed] table[x=h,y=p3_match]{figures/verification/poisson_controlled.dat};
    \addlegendentry{$p=3$, matching}
    \addplot[fig9 blue] table[x=h,y=p2_shift]{figures/verification/poisson_controlled.dat};
    \addlegendentry{$p=2$, shifted}
    \addplot[fig9 green] table[x=h,y=p3_shift]{figures/verification/poisson_controlled.dat};
    \addlegendentry{$p=3$, shifted}

    \draw[black!60,line width=0.5pt]
      (axis cs:0.125,6e-5) -- (axis cs:0.0625,6e-5) -- (axis cs:0.0625,7.5e-6) -- cycle;
    \node[anchor=south,font=\scriptsize,inner sep=1.5pt,text=black!75] at (axis cs:0.0884,6e-5) {$1$};
    \node[anchor=west,font=\scriptsize,inner sep=2pt,text=black!75] at (axis cs:0.0625,2.12e-5) {$3$};

    \vccSlope{0.125}{0.0625}{3.5e-10}{5.6e-9}{4}
   \end{axis}
  \end{tikzpicture}
  \caption{$L^2$ errors for matching and shifted traces with equal span counts}
 \end{subfigure}\hfill
 \begin{subfigure}[t]{.485\linewidth}
  \centering
  \begin{tikzpicture}
   \begin{axis}[
     fig9 axis,
     width=0.92\linewidth,
     height=4.7cm,
     xmode=log,ymode=log,x dir=reverse,
     xtick={0.25,0.125,0.0625,0.03125},
     xticklabels={$1/4$,$1/8$,$1/16$,$1/32$},
     ytick={1e-4,1e-6,1e-8,1e-10},
     ymin=5e-11,ymax=1e-3,
     xminorticks=false,
     xlabel={mesh size $h$},
     ylabel={$\|u-u_h\|_{L^2}$},
     legend columns=2,
     legend style={at={(0.5,1.03)},anchor=south,draw=none,fill=none,font=\footnotesize,column sep=6pt,row sep=1pt},
   ]
    \addplot[fig9 blue] table[x=h,y=p2_shift]{figures/verification/poisson_controlled.dat};
    \addlegendentry{Residual, $p=2$}
    \addplot[fig9 orange] table[x=h,y=p2_direct]{figures/verification/poisson_controlled.dat};
    \addlegendentry{Direct flux, $p=2$}
    \addplot[fig9 green] table[x=h,y=p3_shift]{figures/verification/poisson_controlled.dat};
    \addlegendentry{Residual, $p=3$}
    \addplot[fig9 red] table[x=h,y=p3_direct]{figures/verification/poisson_controlled.dat};
    \addlegendentry{Direct flux, $p=3$}

    \draw[black!60,line width=0.5pt]
      (axis cs:0.125,4.2e-4) -- (axis cs:0.0625,4.2e-4) -- (axis cs:0.0625,1.05e-4) -- cycle;
    \node[anchor=south,font=\scriptsize,inner sep=1.5pt,text=black!75] at (axis cs:0.0884,4.2e-4) {$1$};
    \node[anchor=west,font=\scriptsize,inner sep=2pt,text=black!75] at (axis cs:0.0625,2.1e-4) {$2$};

    \vccSlope{0.125}{0.0625}{3.5e-10}{5.6e-9}{4}
   \end{axis}
  \end{tikzpicture}
  \caption{$L^2$ errors for residual-based and direct-flux exchange on the shifted traces}
 \end{subfigure}
 \caption{Effect of interface mismatch and reaction exchange on coupled-field accuracy.
 For each degree, the two exchange schemes use the same primal
 map, transpose transfer, quadrature, and iteration tolerance; only the
 returned reaction differs. Markers denote computed mesh levels.}
 \label{fig:controlled-poisson}
\end{figure}

\paragraph{Trace mismatch and reaction exchange}
In Figure~\ref{fig:controlled-poisson}(a), the matching and shifted curves nearly coincide for each degree. The observed $L^2$ orders are three for $p=2$ and four for $p=3$. Refining the target ($\kappa=2,4$, not plotted) gives the same orders. Panel~(b) compares the two reaction evaluations on the shifted meshes with $\kappa=1$. With the projection, its transpose, quadrature, and iteration tolerance fixed, the observed orders for direct flux exchange are $2.01$ and $3.00$, respectively.

For the target outward normal $\bm n_t=(-1,0)^{\mathsf T}$ and a fixed discrete field $\bm U_t$, define the two reaction vectors and their difference,
\begingroup \begin{equation}
 \begin{aligned}
 \bm r_t^{\rm weak}(\bm U_t)&=L_t^{\mathsf T}\bm R_t(\bm U_t),\\
 (\bm r_t^{\rm dir}(\bm U_t))_a
   &=\int_\Gamma\phi_a\,\nabla u_t^h\cdot\bm n_t\,\mathrm ds,\\
 \bm d_t(\bm U_t)&=\bm r_t^{\rm dir}(\bm U_t)-\bm r_t^{\rm weak}(\bm U_t),
 \end{aligned}
 \label{eq:reaction-exchange-defect}
\end{equation}\endgroup
where $L_t$ lifts target trace variations. Both vectors give moments against the same basis $\{\phi_a\}$. Their difference need not vanish because the lifts are outside the zero-trace space on which the Dirichlet solve enforces equilibrium. At a direct-flux fixed point, $\bm r_s^{\rm weak}=-P^{\mathsf T}\bm r_t^{\rm dir}$. Substituting Eq.~\eqref{eq:reaction-exchange-defect} gives, on the free source rows,
\[
 \bm r_s^{\rm weak}+P^{\mathsf T}\bm r_t^{\rm weak}=-P^{\mathsf T}\bm d_t .
\]
Thus a direct-flux fixed point satisfies weak interface equilibrium if and only if $P^{\mathsf T}\bm d_t=\bm 0$. Tightening the iteration tolerance cannot remove a nonzero projected defect. For $p=2$, the discrepancy between the source trace coefficients and those of the global mortar solution decreases from $3.3\times10^{-4}$ to $5.1\times10^{-6}$ over the four meshes.

\begin{figure}[!htbp]
 \centering
 \begin{subfigure}[b]{.49\linewidth}
  \centering
  \includegraphics[width=\linewidth]{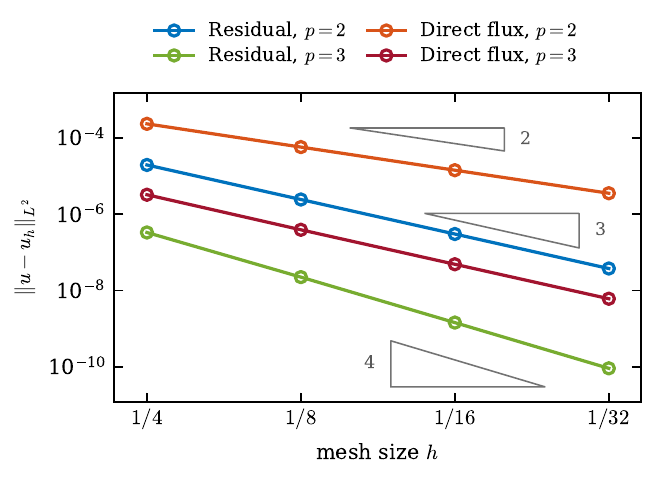}
  \caption{Coupled field on a partial interface}\label{fig:partial-poisson}
 \end{subfigure}\hfill
 \begin{subfigure}[b]{.49\linewidth}
  \centering
  \begin{tikzpicture}
   \begin{axis}[
     fig9 axis,
     ybar=2pt,
     bar width=7.5pt,
     log origin=infty,
     width=0.92\linewidth,
     height=4.7cm,
     ymode=log,
     xmin=0.45,xmax=4.55,
     ymin=1e-15,ymax=3e1,
     xtick={1,2,3,4},
     xticklabels={$10^{-12}$,$10^{-8}$,$10^{-5}$,$10^{-2}$},
     ytick={1e0,1e-3,1e-6,1e-9,1e-12,1e-15},
     xminorticks=false,yminorticks=false,
     xlabel={Relative cutoff $\tau$},
     ylabel={Relative $L^2$ error},
     ylabel style={font=\small,yshift=-2pt},
     legend columns=2,
     legend style={at={(0.5,1.04)},anchor=south,draw=none,fill=none,font=\footnotesize,column sep=12pt},
     legend image code/.code={\draw[#1] (0cm,-0.08cm) rectangle (0.28cm,0.12cm);},
   ]
    \addplot[draw=fig9Blue,fill=fig9Blue!65,line width=0.6pt] coordinates {
      (1,1.7378e-12) (2,8.9125e-15) (3,6.2661e-4) (4,6.2661e-4)
    };
    \addlegendentry{Constant}
    \addplot[draw=fig9Orange,fill=fig9Orange!65,line width=0.6pt] coordinates {
      (1,1.9498e-13) (2,2.1878e-4) (3,6.4121e-4) (4,2.7733e-1)
    };
    \addlegendentry{Affine}
    \node[font=\scriptsize,text=black!80] at (axis cs:1,5e0) {rank 4};
    \node[font=\scriptsize,text=black!80] at (axis cs:2,5e0) {rank 3};
    \node[font=\scriptsize,text=black!80] at (axis cs:3,5e0) {rank 2};
    \node[font=\scriptsize,text=black!80] at (axis cs:4,5e0) {rank 1};
   \end{axis}
  \end{tikzpicture}
  \caption{Trace projection on a short window}\label{fig:rank-test}
 \end{subfigure}
 \caption{Two tests of partial-interface transfer. (a) Absolute $L^2$ field error for residual and direct flux exchange on $0.23<y<0.77$ in Figure~\ref{fig:controlled-poisson-setup}(b). Triangles indicate orders 2, 3, and 4. (b) Relative $L^2$ projection error on $[0.495,0.505]$. Each pair uses the same filtered target mass matrix, with the retained rank shown above it.}
 \label{fig:partial-transfer}
\end{figure}
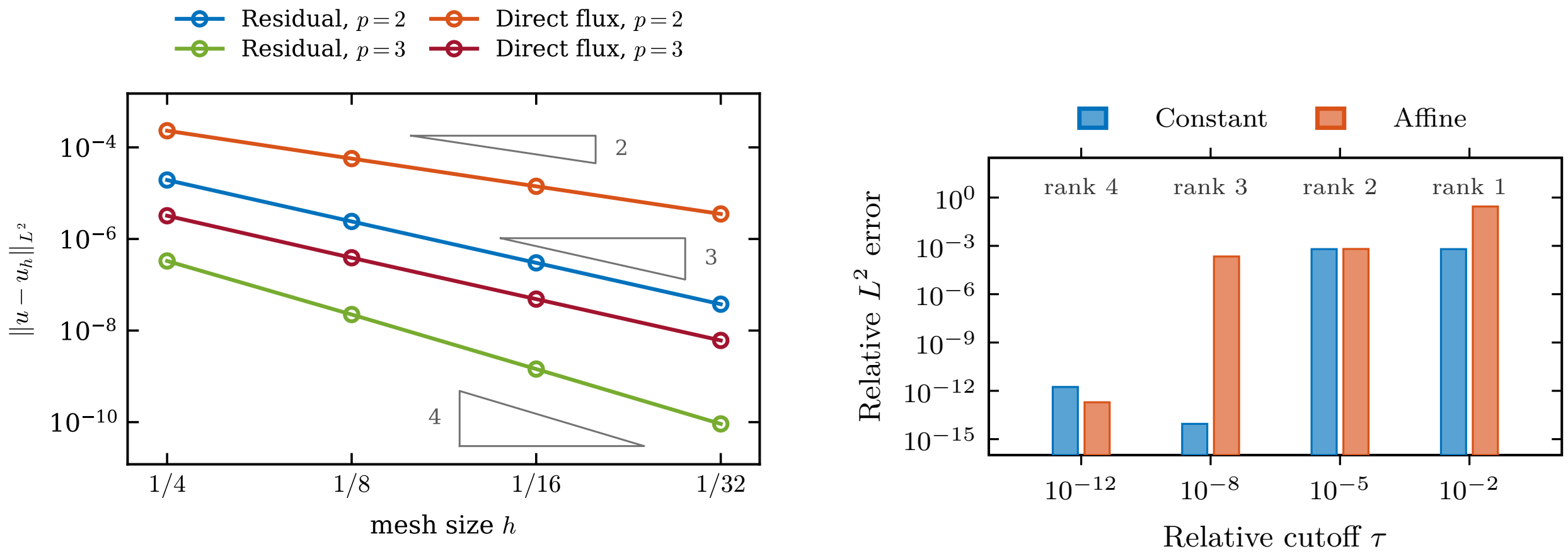

\Needspace{7\baselineskip}
\paragraph{Partial interfaces}
The truncated target patch $\Omega_t=(1/2,1)\times(0.23,0.77)$ of Figure~\ref{fig:controlled-poisson-setup}(b) is coupled to the full source patch along $0.23<y<0.77$, with exact Neumann data on the uncoupled part of the source's east boundary. The integration partition maps the target trace knots into source coordinates and resolves both trace discretizations. Affine traces are reproduced to $5\times10^{-14}$. With residual-based reaction exchange, the field converges at optimal order $p+1$ (finest-mesh rates $3.001$ for $p=2$ and $3.979$ for $p=3$), just as on the full interface (Figure~\ref{fig:partial-transfer}(a)). Replacing the returned reaction with directly integrated normal derivatives again costs one full order, dropping the finest-mesh rates to $2.005$ for $p=2$ and $2.998$ for $p=3$, with errors $66$ to $93$ times larger at $h=1/32$.

\paragraph{Sensitivity to rank truncation}
We isolate the projection on a short window $\Gamma=[0.495,0.505]$ of the unit interval. The source and target are open uniform cubic splines with nine and thirteen spans, respectively. Neither has a knot inside the window. Four basis functions on each side restrict to a basis of the cubics there. We integrate with eight Gauss points and transfer two exactly representable fields, $f_0=1$ and $f_1=1+100(x-0.5)$. The latter varies from $0.5$ to $1.5$. Figure~\ref{fig:partial-transfer}(b) reports $\|u_D^h-f_j\|_{L^2(\Gamma)}/\|f_j\|_{L^2(\Gamma)}$ for source data $u_N^h=f_j$.

The normalized singular values $\sigma_k/\sigma_{\max}$ of $M_D$ are approximately $1$, $2.48\times10^{-3}$, $4.70\times10^{-7}$, and $5.15\times10^{-10}$. At $\tau=10^{-8}$ the projection reproduces the constant to within $10^{-13}$. The affine test also probes the slope, and its relative error increases from $2.21\times10^{-4}$ at this threshold to $0.277$ at rank one. All four maps satisfy Eq.~\eqref{eq:virtualwork} when paired with their own transpose.

\FloatBarrier
\subsection{Output-lift compatibility on a singular problem}
\label{sec:results-partitioned}

Section~\ref{sec:controlled-poisson} examined field errors. When we instead extract a boundary output across multiple subdomains, accuracy also depends on the output lifts, namely the test functions that extend the output weight into each patch (Section~\ref{sec:extraction}). Only lifts that obey the projected interface constraint yield a lift-independent output. A singular solution with non-nested traces highlights this requirement.

The singular L-shaped problem of Figure~\ref{fig:poisson-model-setup}(b)
tests whether the assembled exterior-boundary output retains the
single-domain $4/3$ convergence rate on non-nested traces. All solves use
residual-based reaction exchange. Independent local extraction is
compared with the compatible output of
Eq.~\eqref{eq:compatible-output-lift}.

The two unit squares on the left in Figure~\ref{fig:poisson-model-setup}(b) now form a single $1\times 2$ patch. Its interface with the unit square on the right runs along $x=0$, $0<y<1$, from the re-entrant corner. Data and output weight are those of the single-domain test, and both subdomains use quadratic $C^1$ B-splines. Matching traces have $2^r$ spans on each side. In the non-nested sequence, the target trace has $1.5$ times as many spans as the source, and the mixed-mass quadrature resolves both partitions.

The independent lifts agree at the re-entrant corner, but their traces need not satisfy the projected constraint. Increasing the span count by a factor of $3/2$ does not retain every source knot, so neither trace space contains the other. With the original projection, the coefficient norm of $P\bm\eta_N-\bm\eta_D$ approaches $0.30$. The omitted work in Eq.~\eqref{eq:compatible-output-lift} decays at a rate close to $2/3$ and dominates the output error. For matching traces, it remains below $10^{-13}$.

The unconstrained $L^2$ projection would change the prescribed exterior weights. We therefore use the endpoint-preserving projection of Eq.~\eqref{eq:endpoint-preserving-projection}. The two pairs of coincident endpoints and the interior projection together define the full linear map $P_{\rm bc}$. The signed transpose of its restriction to free variations transfers the reaction. We apply $P_{\rm bc}$ to the output trace to preserve the exterior weight while enforcing the projected constraint.

\begin{figure}[!htbp]
 \centering
 \begin{subfigure}[t]{.49\linewidth}
  \centering
  \makebox[.7\linewidth]{\makebox[.35\linewidth]{$N$}\makebox[.35\linewidth]{$D$}}\par\smallskip
  \includegraphics[width=.7\linewidth]{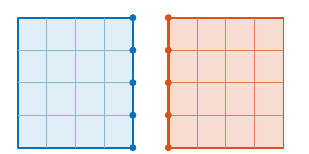}
  \caption{Matching trace partitions, shown with separated traces for clarity}
 \end{subfigure}\hfill
 \begin{subfigure}[t]{.49\linewidth}
  \centering
  \makebox[.7\linewidth]{\makebox[.35\linewidth]{$N$}\makebox[.35\linewidth]{$D$}}\par\smallskip
  \includegraphics[width=.7\linewidth]{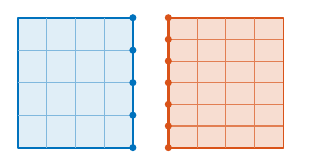}
  \caption{Non-nested trace partitions, shown with separated traces for clarity}
 \end{subfigure}
 \par\medskip
 \begin{subfigure}[t]{.49\linewidth}
  \centering
  \includegraphics{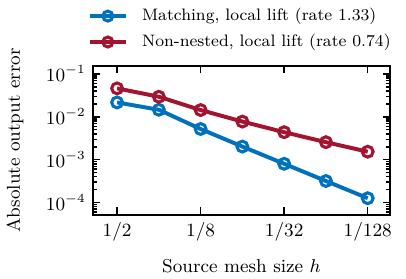}
  \caption{Independent local extraction with the original projection}
 \end{subfigure}\hfill
 \begin{subfigure}[t]{.49\linewidth}
  \centering
  \includegraphics{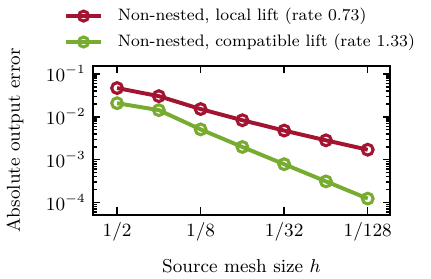}
  \caption{Non-nested traces with endpoint-preserving projection, comparing local and compatible extraction on the same solution}
 \end{subfigure}
 \caption{Output-lift compatibility in the partitioned L-shaped
 problem with quadratic B-splines. Here $h$ is the
 source span size. The annotated rates use the last two levels. The non-nested target span size is $2h/3$. }
 \label{fig:brummelen-partitioned}
\end{figure}

\paragraph{Discretization and solution verification}
We use Anderson acceleration with a normalized interface tolerance of $10^{-12}$ on seven refinement levels with up to $71\,306$ degrees of freedom (Figure~\ref{fig:brummelen-partitioned}). For all three configurations on every level, the output errors and correction terms agree to within $1.5\times10^{-13}$ with those obtained by global constraint elimination on the same spline spaces (Section~\ref{sec:relation}).

\Needspace{9\baselineskip}
\paragraph{Output convergence}
Figure~\ref{fig:brummelen-partitioned}(d) isolates the effect of the lift by evaluating the weighted flux twice on the same discrete solution. At $h=1/128$, replacing the local lift by the compatible lift reduces the error from $1.71\times10^{-3}$ to $1.24\times10^{-4}$, close to the matching result of $1.26\times10^{-4}$ in panel~(c). The compatible lift recovers the observed single-domain rate of approximately $4/3$. The local-lift results in panels~(c) and~(d) correspond to different discrete solutions. At the same refinement level, the original and endpoint-preserving projections give errors of $1.54\times10^{-3}$ and $1.71\times10^{-3}$, respectively, with last-step rates of $0.74$ and $0.73$.

\FloatBarrier
\subsection{Three-dimensional multi-patch Poisson assemblies}
\label{sec:cube-poisson}\label{sec:gear2-poisson-connectivity}
\label{sec:results-gear2}\label{sec:results-chair}

Three-dimensional Poisson coupling is evaluated on a spoked wheel  with closed interface
loops and a chair with small partial interface windows.
The wheel has nine subdomains (four rim segments, one central hub, and four radial spokes) connected through twelve interfaces that form closed loops. Its control-point bounding box measures $2.01\times 2.01\times 0.40$ (centered at the origin, with hub diameter $0.64$, hub thickness $0.24$, and spoke cross-section $0.16\times 0.16$).
The chair has six subdomains (seat, backrest, and four legs) and five partial-face interfaces joining the backrest and legs to the seat. Its bounding box measures $0.99\times 2.00\times 1.04$ (centered at the origin, with seat thickness $0.11$, backrest height $1.20$, and leg cross-section $0.10\times 0.10$, so each leg--seat interface covers only about $1\%$ of the seat face).
In both assemblies, coupling is applied locally at each interface while every component retains its own trivariate spline parameterization. Table~\ref{tab:3d-poisson-setup} summarizes the geometry and discretization of both models.

\begin{table}[!htbp]
 \centering
 \caption{Geometry and discretization summary for the three-dimensional multi-patch Poisson assemblies (all dimensions in dimensionless model units, with diffusivity $k_i=1$).}
 \label{tab:3d-poisson-setup}
 \small
 \begin{tabular}{@{}lll@{}}
  \toprule
  Property & Spoked wheel & Chair \\
  \midrule
  Bounding box ($L_x\times L_y\times L_z$) & $2.01\times 2.01\times 0.40$ & $0.99\times 2.00\times 1.04$ \\
  Subdomains / interfaces & 9 / 12 (closed loops) & 6 / 5 (partial windows) \\
  Component breakdown & 4 rim, 1 hub, 4 spokes & 1 seat, 1 backrest, 4 legs \\
  Spline degree / scalar DoFs & $p=3$ / $17\,886$ & $p=3$ / $8\,987$ \\
  \bottomrule
 \end{tabular}
\end{table}%

We solve $-\Delta u=f$ (unit diffusivity $k_i=1$) with the manufactured solution
$u_{\mathrm{exact}}(\boldsymbol{x})=
\exp[\boldsymbol{a}\cdot(\boldsymbol{x}-\boldsymbol{c})]$,
where $\boldsymbol{c}$ is the center of each model's control-point bounding
box and $a_i=b_i/L_i$, with $\boldsymbol{b}=(0.7,0.4,-0.3)^{\mathsf T}$
and $L_i$ the corresponding box lengths in Table~\ref{tab:3d-poisson-setup}. The source is
$f=-\|\boldsymbol{a}\|^2u_{\mathrm{exact}}$.
On patch faces without an interface, Dirichlet data are obtained by
tensor-product Greville interpolation of $u_{\mathrm{exact}}$.
On interface-bearing faces, coupling applies over the physical overlap. The remaining exterior portions receive the exact outward normal derivative
$\partial_n u_{\mathrm{exact}}=(\boldsymbol{a}\cdot\boldsymbol{n})u_{\mathrm{exact}}$.

\paragraph{Discretization and interface treatment}
Both assemblies are discretized with cubic splines and solved as global
constrained systems. The multiplier space on each interface is taken
from the side with more active trace coefficients on the coupled window. Many of the
interfaces are partial: a small component (a spoke or a leg) meets a
larger face of its neighbor and covers only part of it. In these cases,
we integrate the interface matrices over the entire face of the smaller
component, which also carries the finer trace, and map the quadrature points onto the neighboring face,
avoiding the need to compute the overlap region explicitly in the
neighbor's parameter space. For a point $\xi$ on the smaller face with geometry map $F_s$, we evaluate the neighboring basis at $F_b^{-1}(F_s(\xi))$, where $F_b^{-1}$ is the local inverse of the larger face map on the overlap.

Because knot lines from the coarser neighbor that cross a quadrature cell are not resolved, this one-sided integration can affect asymptotic convergence~\cite{BrivadisQuadrature2015} and limits the 3D accuracy reported here, even though the formulation itself admits two-sided common-partition quadrature. In the wheel, the four spokes meet the rim and the hub along curved faces whose geometry matches exactly. Sampling the entire end face of each spoke on a $41\times41$ parameter grid and projecting each sample onto the neighboring face yields distances below $10^{-15}$ relative to the face size. Every projected point lies inside the coupling window, so only the discretizations of the two sides differ. Trace mass matrices are truncated at a
relative cutoff of $10^{-10}$, and linearly dependent constraint rows
are removed by rank-revealing QR with a relative threshold of
$10^{-8}$.

For the chair we additionally use a boundary-modified multiplier space.
Where an interface meets an exterior Dirichlet boundary, each test
function associated with a prescribed target boundary coefficient is
redistributed to the eight nearest free target control points, with
minimum-norm weights that reproduce unity and the physical coordinates
of the prescribed control point. Writing this redistribution as $W$, the
constraints become $W(M\bm u_t-C\bm u_s)=\bm 0$ with mass normalization based on
$WMW^{\mathsf T}$. The primal spline spaces and prescribed boundary
values remain untouched, and 91 constraints are retained instead of 126.

\begin{figure}[!htbp]
 \centering
 {\small\textbf{DoFs:} $17\,886$\qquad\textbf{Relative $L^2$ error:} $0.000997\%$\par}
 \smallskip
 \begin{subfigure}[t]{.3\linewidth}
  \centering
  \includegraphics[width=\linewidth]{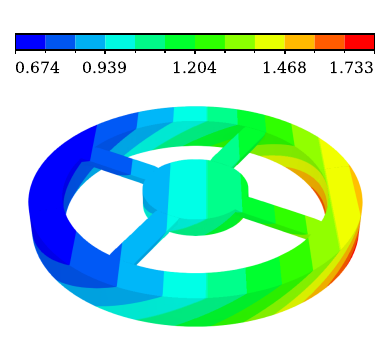}
  \caption{Current-mesh coupled solution}
 \end{subfigure}\hfill
 \begin{subfigure}[t]{.3\linewidth}
  \centering
  \includegraphics[width=\linewidth]{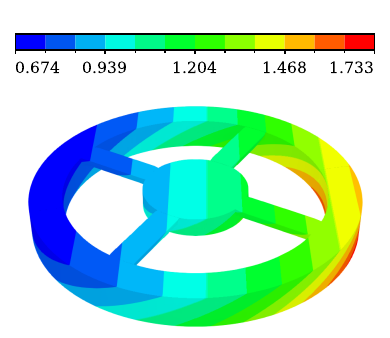}
  \caption{Manufactured exact solution}
 \end{subfigure}\hfill
 \begin{subfigure}[t]{.3\linewidth}
  \centering
  \includegraphics[width=\linewidth]{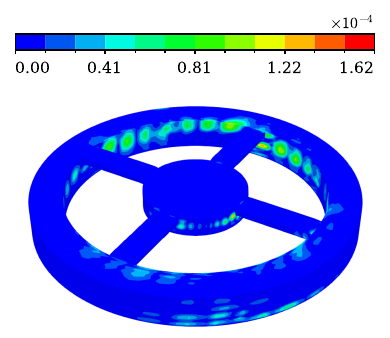}
  \caption{Absolute error $|u_h-u_{\mathrm{exact}}|$ (maximum $1.62\times10^{-4}$)}
 \end{subfigure}
 \caption{Spoked-wheel  Poisson solution in an oblique cutaway view. Colors show
 the physical section $z=0$ and the sidewalls below it, which carry the
 field values of the surface. The first two
 panels share a color scale; the error uses its own scale.
 DoFs count scalar volume coefficients before boundary and interface
 constraints.}
 \label{fig:assembly-fields}\label{fig:gear2-global}
\end{figure}

\begin{figure}[!htbp]
 \centering
 {\small\textbf{DoFs:} $8\,987$\qquad\textbf{Relative $L^2$ error:} $0.001551\%$\par}
 \smallskip
 \begin{subfigure}[t]{.30\linewidth}
  \centering
  \includegraphics{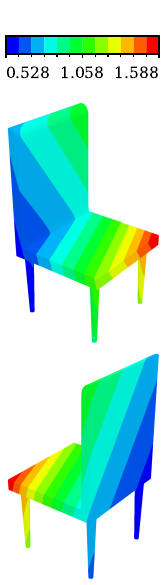}
  \caption{Current-mesh coupled solution}
 \end{subfigure}\hfill
 \begin{subfigure}[t]{.30\linewidth}
  \centering
  \includegraphics{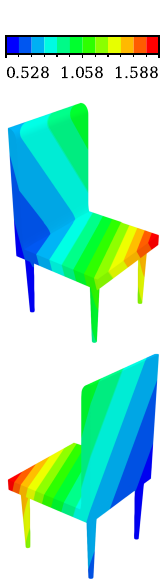}
  \caption{Manufactured exact solution}
 \end{subfigure}\hfill
 \begin{subfigure}[t]{.30\linewidth}
  \centering
  \includegraphics{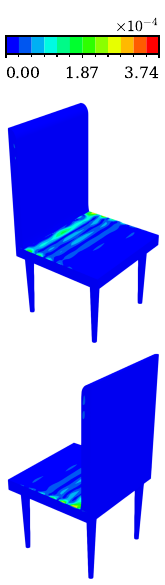}
  \caption{Absolute error $|u_h-u_{\mathrm{exact}}|$ (maximum $3.74\times10^{-4}$)}
 \end{subfigure}
 \caption{Chair Poisson solution with the boundary-modified multiplier
 space, shown in front and rear views. The first two columns share a color
 scale; the error uses its own scale.
 DoFs count scalar volume coefficients before boundary and interface
 constraints.}
 \label{fig:chair-star}
\end{figure}

\paragraph{Field accuracy}
We measure the relative error by
\begin{equation}
 e_{L^2}=\frac{\|u_h-u_{\mathrm{exact}}\|_{L^2(\Omega)}}{\|u_{\mathrm{exact}}\|_{L^2(\Omega)}}.
 \label{eq:assembly-reference-errors}
\end{equation}
Figures~\ref{fig:assembly-fields} and~\ref{fig:chair-star} compare the computed and exact fields alongside the absolute error, with relative $L^2$ errors of $0.000997\%$ for the wheel and $0.001551\%$ for the chair. We use one mesh per geometry to check multi-patch assembly across the closed loops of the wheel and the small partial faces of the chair. Section~\ref{sec:window-refinement} examines convergence under refinement on a separate three-block geometry.

\paragraph{Trace transfer on the original geometries}
We compare two maps on all eight spoke ends and all five chair connections. On each larger face we interpolate $u_{\rm exact}$ at the original Greville points and restrict the resulting spline $g$ to the physical overlap. On the smaller face we compute $g_h$ by physical $L^2$ projection or by interpolation at the target Greville points. Both maps reproduce this particular source field with a relative error below $10^{-13}$ on the original target spaces. To separate them, we retain the geometry and source field and use independent open cubic target spaces with $n$ uniform spans per direction and simple interior knots.

Table~\ref{tab:face-maps} reports $E_\Gamma=(\sum_F\|g_h-g\|_{L^2(F)}^2/\sum_F\|g\|_{L^2(F)}^2)^{1/2}$ over the indicated faces. We split cells at the target analysis and geometry knots, using eight Gauss points per direction for projection and ten for error evaluation. Using five and seven points instead gives the same displayed digits.

\begin{table}[!htbp]
\centering\small
\caption{Relative trace errors for two maps on fixed physical interfaces. Only the target trace discretization changes down each column.}
\label{tab:face-maps}
\begin{tabular}{@{}crrrr@{}}
\toprule
&\multicolumn{2}{c}{Wheel (eight faces)}&\multicolumn{2}{c}{Chair (five faces)}\\
\cmidrule(lr){2-3}\cmidrule(lr){4-5}
$n$ & $L^2$ projection & Greville & $L^2$ projection & Greville\\
\midrule
4 & $3.52\,10^{-5}$ & $5.41\,10^{-5}$ & $2.96\,10^{-4}$ & $4.93\,10^{-4}$\\
8 & $6.74\,10^{-6}$ & $8.97\,10^{-6}$ & $1.11\,10^{-5}$ & $1.64\,10^{-5}$\\
16 & $1.09\,10^{-6}$ & $1.35\,10^{-6}$ & $3.04\,10^{-6}$ & $3.89\,10^{-6}$\\
\bottomrule
\end{tabular}
\end{table}

The physical $L^2$ projection minimizes the trace error in the norm used for this comparison. At $n=16$, the error is $19.2\%$ lower on the wheel and $21.8\%$ lower on the chair than with Greville interpolation.

\FloatBarrier
\subsection{Refinement on two partial faces in three dimensions}
\label{sec:window-refinement}

The wheel and chair combine curved or partial interfaces with different patch sizes. To isolate the effect of interface quadrature, we keep the geometry fixed and change only how we integrate the mixed mass matrix $C$. A source block $(0,1/2)\times(0,1)^2$ meets two target blocks $\Omega_{t,j}=(1/2,1)\times W_j$, $j=1,2$, across the respective windows
\[
 W_1=(0.13,0.43)\times(0.23,0.77),\qquad
 W_2=(0.57,0.87)\times(0.23,0.77).
\]
We take $u=\exp[0.7(x-0.5)+0.4(y-0.5)-0.3(z-0.5)]$ and $f=-0.74u$. We interpolate $u$ at the Greville points on the faces $x=0$ and $x=1$ and prescribe the exact normal derivative on all remaining exterior faces, including the exposed part of $x=1/2$.

All patches use open uniform cubic splines with simple interior knots. For $n=4,8,16,32$ the source has $(n/2,n,n)$ spans and each target has $(n/2,n/2,3n/4)$ spans in $(x,y,z)$. Thus $h=1/n$ and the total number of coefficients before constraints increases from 545 to 42\,769. We condense each patch onto its interface face. For each window $W_j$, the target Schur complement $S_{t,j}$ contributes $P_{t,j}^{\mathsf T}S_{t,j}P_{t,j}$ to the source system, with $P_{t,j}=M_{t,j}^{-1}C_{ts,j}$. No singular values are discarded.

\begin{figure}[!htbp]
 \centering
 \begin{subfigure}[b]{.35\linewidth}
  \centering
  \begin{tikzpicture}[
    scale=2.55,
    x={(1cm,0cm)},
    y={(0cm,-1cm)},
    z={(0.5cm,0.32cm)},
    line join=round,line cap=round
  ]

   \def\vccbox#1#2#3#4#5#6#7#8{%
     \fill[#7!80] (#1,#3,#5) -- (#2,#3,#5) -- (#2,#4,#5) -- (#1,#4,#5) -- cycle;
     \fill[#7!45] (#1,#3,#5) -- (#2,#3,#5) -- (#2,#3,#6) -- (#1,#3,#6) -- cycle;
     \fill[#7!100] (#2,#3,#5) -- (#2,#4,#5) -- (#2,#4,#6) -- (#2,#3,#6) -- cycle;}
   \def\vccboxedges#1#2#3#4#5#6#7{%
     \draw[#7,line width=0.6pt]
       (#1,#3,#5) -- (#2,#3,#5) -- (#2,#4,#5) -- (#1,#4,#5) -- cycle
       (#1,#3,#5) -- (#1,#3,#6) -- (#2,#3,#6) -- (#2,#3,#5)
       (#2,#3,#6) -- (#2,#4,#6) -- (#2,#4,#5);}

   \vccbox{0}{0.5}{0}{1}{0}{1}{vccBlueLight}{}

   \foreach \ya/\yb in {0.13/0.43,0.57/0.87}
     \fill[vccOrangeLight] (0.5,\ya,0.23) -- (0.5,\yb,0.23) -- (0.5,\yb,0.77) -- (0.5,\ya,0.77) -- cycle;
   \draw[fig9Blue!35,line width=0.3pt]

     (0.25,1,0) -- (0.25,0,0) -- (0.25,0,1)

     \foreach \t in {0.25,0.5,0.75} {(0,\t,0) -- (0.5,\t,0) -- (0.5,\t,1)}

     \foreach \t in {0.25,0.5,0.75} {(0,0,\t) -- (0.5,0,\t) -- (0.5,1,\t)};

   \foreach \ya/\yb/\ym in {0.13/0.43/0.28,0.57/0.87/0.72} {
     \draw[fig9Orange!60,line width=0.3pt]
       (0.5,\ym,0.23) -- (0.5,\ym,0.77)
       (0.5,\ya,0.41) -- (0.5,\yb,0.41)
       (0.5,\ya,0.59) -- (0.5,\yb,0.59);
     \draw[fig9Orange,line width=0.6pt]
       (0.5,\ya,0.23) -- (0.5,\yb,0.23) -- (0.5,\yb,0.77) -- (0.5,\ya,0.77) -- cycle;
   }
   \vccboxedges{0}{0.5}{0}{1}{0}{1}{fig9Blue}
   \node[font=\scriptsize,text=fig9Orange!85!black,fill=vccOrangeLight,inner sep=0.6pt] at (0.5,0.28,0.5) {$W_1$};
   \node[font=\scriptsize,text=fig9Orange!85!black,fill=vccOrangeLight,inner sep=0.6pt] at (0.5,0.72,0.5) {$W_2$};
   \node[font=\small,text=fig9Blue!90!black] at (0.25,0.5,0) {$\Omega_s$};

   \def\g{0.32}
   \foreach \ya/\yb/\ym/\lab in {0.57/0.87/0.72/2,0.13/0.43/0.28/1} {

     \draw[black!55,densely dashed,line width=0.4pt]
       (0.5,\ya,0.23) -- (0.5+\g,\ya,0.23)
       (0.5,\ya,0.77) -- (0.5+\g,\ya,0.77)
       (0.5,\yb,0.77) -- (0.5+\g,\yb,0.77);
     \vccbox{0.5+\g}{1+\g}{\ya}{\yb}{0.23}{0.77}{vccOrangeLight}{}
     \draw[fig9Orange!50,line width=0.3pt]

       (0.75+\g,\yb,0.23) -- (0.75+\g,\ya,0.23) -- (0.75+\g,\ya,0.77)

       (0.5+\g,\ym,0.23) -- (1+\g,\ym,0.23) -- (1+\g,\ym,0.77)

       (0.5+\g,\ya,0.41) -- (1+\g,\ya,0.41) -- (1+\g,\yb,0.41)
       (0.5+\g,\ya,0.59) -- (1+\g,\ya,0.59) -- (1+\g,\yb,0.59);
     \vccboxedges{0.5+\g}{1+\g}{\ya}{\yb}{0.23}{0.77}{fig9Orange}
     \node[font=\small,text=fig9Orange!90!black,anchor=west]
       at (1+\g,\ym,0.77) {$\Omega_{t,\lab}$};
   }

   \begin{scope}[shift={(-0.24,1.16,0)}]
    \draw[-stealth,black!75,line width=0.5pt] (0,0,0) -- (0.24,0,0)
      node[right,font=\scriptsize,inner sep=1pt] {$x$};
    \draw[-stealth,black!75,line width=0.5pt] (0,0,0) -- (0,0.24,0)
      node[below,font=\scriptsize,inner sep=1pt] {$y$};
    \draw[-stealth,black!75,line width=0.5pt] (0,0,0) -- (0,0,0.34)
      node[above right,font=\scriptsize,inner sep=0.5pt] {$z$};
   \end{scope}
  \end{tikzpicture}
  \caption{Three-block setup ($n=4$)}
 \end{subfigure}\hfill
 \begin{minipage}[b]{.63\linewidth}
  \centering
  {\hypersetup{linkcolor=black}\ref{leg:windows3d}}\par\smallskip
  \begin{subfigure}[b]{.49\linewidth}
   \centering
   \begin{tikzpicture}
    \begin{axis}[
      fig9 axis,
      width=0.92\linewidth,
      height=4.0cm,
      xmode=log,ymode=log,x dir=reverse,
      xtick={0.25,0.125,0.0625,0.03125},
      xticklabels={$1/4$,$1/8$,$1/16$,$1/32$},
      ytick={1e-6,1e-7,1e-8,1e-9,1e-10},
      ymin=1e-10,ymax=2e-6,
      xminorticks=false,
      xlabel={mesh size $h$},
      ylabel={$e_{L^2}$},
      ylabel style={font=\small,yshift=-3pt},
      legend to name=leg:windows3d,
      legend columns=2,
      legend style={draw=none,fill=none,font=\scriptsize,column sep=10pt,row sep=1pt},
    ]
     \addplot[fig9 blue] table[x expr=1/\thisrowno{0},y index=2]{figures/verification/blocks_common.dat};
     \addlegendentry{Common ($4\times4$ Gauss)}
     \addplot[fig9 red,dashed] table[x expr=1/\thisrowno{0},y index=2]{figures/verification/blocks_target.dat};
     \addlegendentry{Target ($4\times4$ Gauss)}
     \addplot[fig9 green,dashdotted] table[x expr=1/\thisrowno{0},y index=2]{figures/verification/blocks_eight.dat};
     \addlegendentry{Target ($8\times8$ Gauss)}
     \vccSlope{0.125}{0.0625}{7.0e-10}{1.12e-8}{4}
    \end{axis}
   \end{tikzpicture}
   \caption{Relative $L^2$ error}
  \end{subfigure}\hfill
  \begin{subfigure}[b]{.49\linewidth}
   \centering
   \begin{tikzpicture}
    \begin{axis}[
      fig9 axis,
      width=0.92\linewidth,
      height=4.0cm,
      xmode=log,ymode=log,x dir=reverse,
      xtick={0.25,0.125,0.0625,0.03125},
      xticklabels={$1/4$,$1/8$,$1/16$,$1/32$},
      ytick={1e-5,1e-6,1e-7},
      ymin=2e-8,ymax=5e-5,
      xminorticks=false,
      xlabel={mesh size $h$},
      ylabel={$e_{H^1}$},
      ylabel style={font=\small,yshift=-3pt},
    ]
     \addplot[fig9 blue] table[x expr=1/\thisrowno{0},y index=3]{figures/verification/blocks_common.dat};
     \addplot[fig9 red,dashed] table[x expr=1/\thisrowno{0},y index=3]{figures/verification/blocks_target.dat};
     \addplot[fig9 green,dashdotted] table[x expr=1/\thisrowno{0},y index=3]{figures/verification/blocks_eight.dat};
     \vccSlope{0.125}{0.0625}{1.1e-7}{8.8e-7}{3}
    \end{axis}
   \end{tikzpicture}
   \caption{Broken $H^1$ seminorm}
  \end{subfigure}
 \end{minipage}
 \caption{Three-block refinement study. (a) Source block $\Omega_s$ (blue) coupled to two smaller target blocks $\Omega_{t,1},\Omega_{t,2}$ (orange) across partial windows $W_1,W_2$ on $x=1/2$, pulled apart along $x$ for display ($n=4$). Thin orange lines inside $W_1,W_2$ are the target trace knots, which do not match the source knots (blue). (b) Relative $L^2$ error and (c) relative broken $H^1$ seminorm error for common-partition and target-only Gauss quadrature. Triangles mark reference slopes $4$ and $3$.}
 \label{fig:windows-3d}
\end{figure}
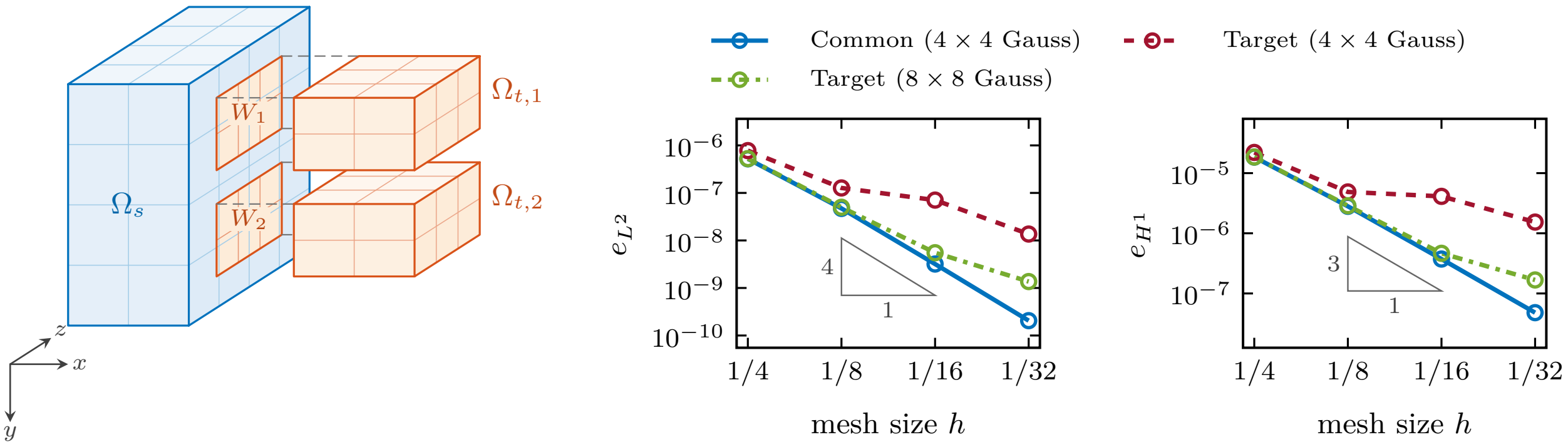

Figure~\ref{fig:windows-3d} shows the sensitivity to interface quadrature. On the common partition, four Gauss points per direction integrate every product of cubic basis functions exactly, yielding finest-level rates of $3.96$ in $L^2$ (error $2.05\times10^{-10}$ at $n=32$) and $2.96$ in the broken $H^1$ seminorm. On the target partition alone, unresolved source knots degrade the $n=32$ $L^2$ error to $1.36\times10^{-8}$ with four points per direction and $1.36\times10^{-9}$ with eight, even though the condensed equilibrium residual stays below $2\times10^{-16}$ in all twelve solves. Volume errors are evaluated with six Gauss points per direction per cell (repeating the finest level with eight changes the reported norms by less than $10^{-5}$ relatively).

\FloatBarrier
\section{Extension to linear and finite-strain elasticity}
\label{sec:extensions}

We now move from scalar Poisson problems to vector-valued elasticity, where the constitutive law couples displacement components across the interface. Section~\ref{sec:elasticity} covers linear elasticity: two- and three-participant cube patch tests verify residual-based reactions, while a twelve-participant cube assembly tests partitioned vector transfer with face-integrated tractions. Section~\ref{sec:nonlinear-elasticity} then tests residual-based reactions on nonlinear finite-strain neo-Hookean elasticity. Displacement and rotation constraints for Kirchhoff--Love shells follow in Section~\ref{sec:shell-extension}.

\FloatBarrier
\subsection{Linear elasticity}
\label{sec:elasticity}

Linear elasticity keeps the natural displacement--traction pairing, but
the constitutive law now couples the vector components. We test the
extension on three decompositions of a cube. For
isotropic elasticity,
$\bm\sigma(\bm u)=2\mu_{\rm L}\bm\varepsilon(\bm u)
+\lambda_{\rm L}\operatorname{tr}(\bm\varepsilon(\bm u))\bm I$ with Lam\'e parameters
$\lambda_{\rm L},\mu_{\rm L}$, where the subscript distinguishes them from the trace variation $\lambda$ and the eigenvalues $\mu$ of Section~\ref{sec:relation},  and
$\bm\varepsilon(\bm u)=\tfrac12(\nabla\bm u+\nabla\bm u^{\mathsf T})$.
The displacement trace is conjugate to the traction $\bm\sigma\bm n$.
The residual-based scalar construction extends componentwise through
$P_u=P\otimes I_d$:
\begin{equation}
 (\bm r_D)_{a\ell}
 =\int_{\Omega_D}\bm\varepsilon(\mathcal L_D(\phi_a\bm e_\ell)):
       \bm\sigma(\bm u_D)\dd\Omega
 -b_D(\mathcal L_D(\phi_a\bm e_\ell)),\qquad
 \bm r_N=-P_u^{\mathsf T}\bm r_D ,
 \label{eq:weak-traction}
\end{equation}
with normal signs as in Eq.~\eqref{eq:adjoint}. Cartesian components remain in the same physical frame across different
parameterizations.
The alternative is to integrate the traction
$\bm\sigma(\bm u_h)\bm n$ directly over each interface face.

The elastic subdomain operator couples normal,
tangential, volumetric, and shear modes, which can limit the effectiveness
of scalar relaxation. Trace-mass regularization affects the
projection step and leaves the elastic subdomain operators unchanged.

\Needspace{5\baselineskip}
\FloatBarrier
\subsubsection{Cube decompositions}
\label{sec:cube-elasticity-family}
\begin{figure}[!htbp]
 \centering
 \includegraphics[width=.55\linewidth]{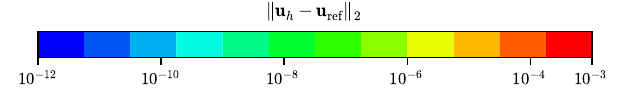}
 \par\smallskip
 \begin{subfigure}[t]{.3\linewidth}
  \centering
  \includegraphics[width=\linewidth]{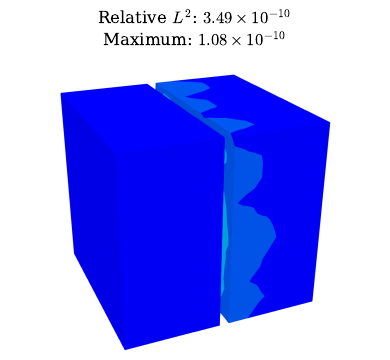}
  \caption{2 participants}
 \end{subfigure}\hfill
 \begin{subfigure}[t]{.3\linewidth}
  \centering
  \includegraphics[width=\linewidth]{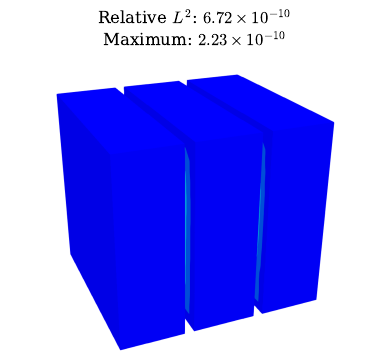}
  \caption{3 participants}
 \end{subfigure}\hfill
 \begin{subfigure}[t]{.3\linewidth}
  \centering
  \includegraphics[width=\linewidth]{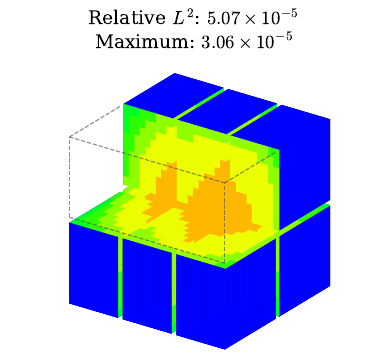}
  \caption{12 participants }
 \end{subfigure}
 \caption{Displacement discrepancies for the cube decompositions with
 2, 3, and 12 participants (1, 2, and 20 interfaces),
 evaluated against the same stored
 single-patch reference solution $\bm u_{\mathrm{ref}}$.
 Relative $L^2$ differences are evaluated at stored sample points.
 The cases use different meshes and solvers and are not a refinement
 sequence. The two- and three-participant cases exchange residual-based reactions,
 whereas the twelve-participant case exchanges face-integrated tractions. In (c), the three front-top blocks are omitted (dashed outline) to expose the interior coupling interfaces. Gaps are for display only.}
 \label{fig:cube-elasticity-error}
\end{figure}

We discretize each subdomain of the cube independently with quadratic splines. The two- and three-participant tests use residual-based reactions to verify affine reproduction across one and two planar interfaces, respectively.
The twelve-participant cube tests vector transfer across 20 interfaces that meet at edges and corners of a $3\times2\times2$ grid.
Only this test uses face-integrated tractions for the primary partitioned solve.
In the partitioned Poisson and Cook's membrane tests, direct integration serves only as a comparison.
We prescribe the affine
displacement field $\bar{\bm u}=(0.1x,-0.03y,-0.03z)^{\mathsf T}$ on the exterior Dirichlet faces with $E=1$ and $\nu=0.3$ (exact zero traction on free faces), and in all three cases the coupled displacement is compared
with the same single-patch spline solution (which reproduces the affine field to machine precision). Figure~\ref{fig:cube-elasticity-error} collects the resulting
discrepancies.

For three participants, the coupled system has 972 displacement DoFs
against 300 for the single-patch reference. IQN--ILS reaches a tolerance
of $10^{-8}$ in 26 iterations, and the largest displacement jump across
the two interfaces is $2.23\times10^{-10}$. The twelve-participant grid
exchanges face-integrated tractions and is iterated with a fixed
relaxation factor of 0.02. Convergence is declared when, for every
exchanged vector, the norm of the update falls below a relative
tolerance of $10^{-5}$ or an absolute tolerance of $10^{-8}$ for
displacement traces and $10^{-5}$ for traction loads. At that point the
largest pointwise deviation from the reference is $3.06\times10^{-5}$
and the largest sampled interface jump is $2.32\times10^{-5}$.

\FloatBarrier
\begingroup \begingroup
\FloatBarrier
\subsection{Finite-strain elasticity}
\label{sec:nonlinear-elasticity}

The same variationally consistent transfer applies directly to nonlinear problems without modifying the interface operators. To demonstrate this, we replace the linear constitutive law by a compressible neo-Hookean material in plane strain, so that the subdomain residual $\bm R_i(\bm U_i)$ is nonlinear. With $\bm F=\bm I+\nabla\bm u$ and $J=\det\bm F$,
\begin{equation}
  \bm P(\bm F)=\mu_{\rm L}\bigl(\bm F-\bm F^{-\mathsf T}\bigr)+\lambda_{\rm L}\ln J\,\bm F^{-\mathsf T},
  \label{eq:neo-hooke}
\end{equation}
and the residual is the finite-strain entry of Table~\ref{tab:model-problems}. We apply the load in $n_\ell$ equal increments and solve the subdomain problems to machine precision by Newton's method at each increment. We use IQN--ILS for the Dirichlet--Neumann iteration with a relative interface update tolerance of $10^{-11}$. For the global reference solution, we apply Newton's method to Eq.~\eqref{eq:global-reduced} with the same load increments and trace map. The direct-traction variant replaces $\bm r_D$ by $\int_\Gamma\phi_a\,\bm P(\bm F_h)\bm N\dd\Gamma$. We assemble residuals and tangents with the elasticity module of G+Smo~\cite{Mantzaflaris2020GSmo}.

\paragraph{Cook's membrane}
We use the geometry of Cook's membrane~\cite{Cook1974} for a finite-strain test (Figure~\ref{fig:nl-cook}(a)). The tapered panel with corners $(0,0)$, $(48,44)$, $(48,60)$, and $(0,44)$\,mm is clamped at $x=0$ and loaded on $x=48$ by a uniform shear traction $\bar{\bm t}=(0,6.25)^{\mathsf T}$\,MPa, with resultant $100$\,N per unit thickness. The remaining edges are traction free, and $E=240.565$\,MPa and $\nu=0.4$ in plane strain.

The panel is split along $x=24$ into the clamped Neumann participant $\Omega_N$ and the loaded Dirichlet participant $\Omega_D$. Both patches use degree $p$ and $n$ spans per direction, with shifted interface knots $(k+0.37)/n$ on $\Omega_D$, and $n_\ell=8$ load increments. We monitor the vertical displacement $u_y$ of the corner $A=(48,60)$. Extrapolating the single-patch solutions on $64\times64$ and $128\times128$ elements, or the coupled $p=3$ sequence, gives $u_y^{\rm ref}=7.442$\,mm.

\begin{figure}[!htbp]
 \centering
 \begin{subfigure}[b]{.46\linewidth}
  \centering
  \includegraphics[width=.90\linewidth]{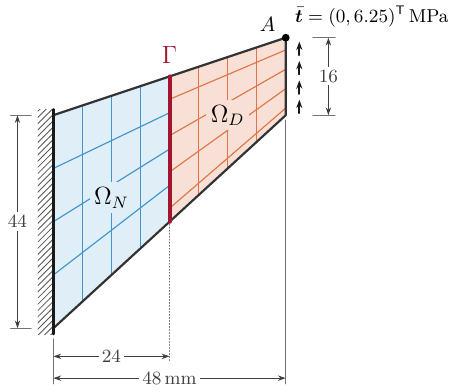}
  \caption{Geometry, supports, and load}
 \end{subfigure}\hfill
 \begin{subfigure}[b]{.48\linewidth}
  \centering
  \includegraphics[width=.86\linewidth]{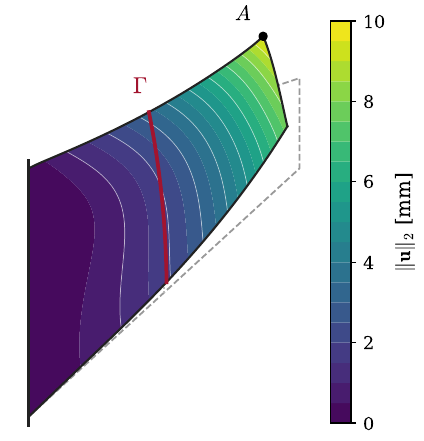}
  \caption{Deformed configuration (true scale)}
 \end{subfigure}
 \par\medskip
 \begin{subfigure}[b]{.48\linewidth}
  \centering
  \includegraphics[width=\linewidth]{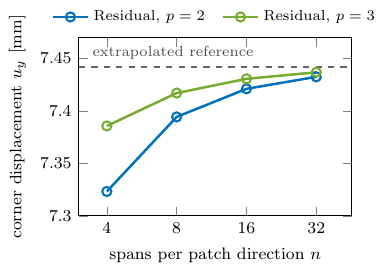}
  \caption{Corner displacement}
 \end{subfigure}\hfill
 \begin{subfigure}[b]{.48\linewidth}
  \centering
  \begin{tikzpicture}
    \node[inner sep=0pt,anchor=south west] (cookplot) at (0,0) {\includegraphics[width=\linewidth]{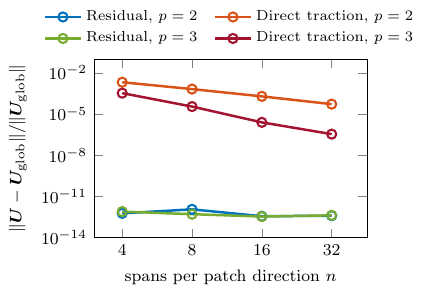}};
    \begin{scope}[x={(cookplot.south east)},y={(cookplot.north west)}]
      \fill[white] (0,.12) rectangle (.069,.80);
      \node[rotate=90,inner sep=0pt] at (.036,.49) {\resizebox{.415\linewidth}{!}{$\|\bm U-\bm U_{\mathrm{glob}}\|_2/\|\bm U_{\mathrm{glob}}\|_2$}};
    \end{scope}
  \end{tikzpicture}
  \caption{Relative error $\|\bm U-\bm U_{\mathrm{glob}}\|_2/\|\bm U_{\mathrm{glob}}\|_2$}
 \end{subfigure}
 \caption{Cook's membrane split into two non-matching patches. In (a), thin lines show the knot lines for $n=4$. Panel~(b) shows the deformed displacement magnitude $\|\bm u\|_2$ at true scale with the undeformed outline (dashed) and deformed interface $\Gamma$. In (c), the direct-traction values differ from the residual-based ones by at most $2.1\times10^{-3}$\,mm and are not shown. The global constrained solution coincides visually with the residual-based curves in (c) as well, since the two agree to $10^{-12}$. In (d), the residual-based curves for $p=2$ and $p=3$ are visually indistinguishable at the round-off level.}
 \label{fig:nl-cook}
\end{figure}

For both degrees, the observed convergence rate of the corner displacement is approximately $1.2$ (Figure~\ref{fig:nl-cook}(c)), consistent with the stress concentration at the clamped upper corner. Figure~\ref{fig:nl-cook}(d) compares the full displacement vectors after convergence. With residual-based reactions, the relative difference $\|\bm U-\bm U_{\mathrm{glob}}\|_2/\|\bm U_{\mathrm{glob}}\|_2$ is of order $10^{-12}$ on every mesh, consistent with Section~\ref{sec:relation}. With directly integrated tractions, the relative vector difference reaches approximately $2\times10^{-3}$, although the corner displacement changes by at most $2.1\times10^{-3}$\,mm, or $3\times10^{-4}$ in relative terms. The force imbalance across the interface then reaches $1.2\%$ of the applied resultant.

\paragraph{Interface iteration}
IQN--ILS required about 20--25 interface iterations per load increment. The unaccelerated iteration did not converge in this test.\endgroup

\endgroup \section{Application to Kirchhoff--Love shells and multi-channel transfer}
\label{sec:shell-extension}

To test how the penalty-free trace projection carries over to fourth-order problems with two kinematic channels, we now turn to Kirchhoff--Love shells using the global constrained realization of Section~\ref{sec:monolithic}. Section~\ref{sec:shell-manufactured} verifies convergence of displacement, rotation, bending moment, and Kirchhoff shear on a manufactured two-patch plate, before Sections~\ref{sec:car-smooth-comparison}--\ref{sec:car-mismatch} assess the multi-channel construction on a 307-patch curved car side panel.

On a multi-patch midsurface $\Omega=\bigcup_{i=1}^{N_{\mathrm{sub}}}\Omega_i$, the coupled Kirchhoff--Love variational statement reads
\begin{equation}
  \sum_{i=1}^{N_{\mathrm{sub}}}\int_{\Omega_i}
    \Bigl(\bm n^{\mathrm{m}}(\bm u_i):\delta\bm\varepsilon(\bm u_i)
         +\bm m^{\mathrm{b}}(\bm u_i):\delta\bm\kappa(\bm u_i)\Bigr)\dd\Omega
  -\sum_{i=1}^{N_{\mathrm{sub}}}\delta W_i^{\mathrm{ext}}(\delta\bm u_i)
  +\sum_{\Gamma}\delta W_\Gamma
  = 0,
  \label{eq:shell-weak-form}
\end{equation}
where $\bm n^{\mathrm{m}}$ and $\bm m^{\mathrm{b}}$ denote the membrane-force and bending-moment resultants work-conjugate to the membrane strain $\bm\varepsilon$ and curvature change $\bm\kappa$. In free vibration, the term $-\delta W_i^{\mathrm{ext}}$ reduces to $-\omega^2\int_{\Omega_i}\rho t\,\bm u_i\cdot\delta\bm u_i\dd\Omega$. Each patch-to-patch interface $\Gamma$ contributes the dual work

\begin{equation}
  \delta W_\Gamma
  =\int_\Gamma
    \left(\delta(\bm u_t-\bm u_s)\cdot\bm f_\Gamma
          +\delta(\theta_t-\sigma_{ts}\theta_s)\,m_\Gamma\right)\dd s,
  \label{eq:shell-work}
\end{equation}
with $\bm f_\Gamma$ and $m_\Gamma$ denoting the interface line force and bending moment, and $\theta_i=\bm a_{3,i}\cdot\partial_{\bm\nu_i}\bm u_i$ the conormal rotation.
In the global formulation of Eq.~\eqref{eq:global-kkt}, the Lagrange multipliers $\bm\zeta$ of the displacement and rotation constraint rows (Eq.~\eqref{eq:car-direct-constraints} below) directly discretize these line-force and moment reactions $\bm f_\Gamma$ and $m_\Gamma$ in Eq.~\eqref{eq:shell-work}. Their adjoint relation follows from stationarity, as in Section~\ref{sec:monolithic}. We do not apply the scalar residual-lifting construction of Section~\ref{sec:extraction} to rotation. The conormal rotation $\theta_i$ depends on displacement derivatives and has no independent trace coefficients. The patchwise spline space therefore does not provide a lift with prescribed rotation and zero displacement trace. The shell study computes neither partitioned force--moment exchange nor residual-based shell reactions.
 The
assembly also has to handle conormal orientations and corner or
cross-point contributions. We treat these algebraically below. The
stability of the resulting patch network is a separate question that
the analysis of~\cite{Benvenuti2025C1} addresses for a related
construction, and we do not take it up here.

\subsection{Manufactured two-patch Kirchhoff plate}
\label{sec:shell-manufactured}

We first verify the two-channel constraints on a flat midsurface. In this flat limit, the Kirchhoff--Love model reduces to the Kirchhoff plate: membrane and bending actions decouple, and the transverse displacement $w$ satisfies $D\Delta^2w=q$. The manufactured load below therefore involves only the biharmonic operator. A curved midsurface, for which the full shell model applies, follows in Sections~\ref{sec:car-smooth-comparison}--\ref{sec:car-mismatch}.

Consider a flat, clamped unit plate with the manufactured transverse
displacement
\begin{equation}
 \bm u_{\mathrm{ex}}=(0,0,w)^{\mathsf T},\qquad
 w=100x^2(1-x)^2y^2(1-y)^2(1+x+0.3y).
 \label{eq:shell-manufactured-solution}
\end{equation}
The final factor makes the displacement asymmetric about the interface
$x=1/2$. In particular, the exact interface rotation and Kirchhoff shear
are both nonzero, so their errors can be assessed independently of the
displacement error. All exterior edges satisfy $w=\partial_n w=0$.
We set $E=1$, $\nu=0.3$, $t=0.01$, and
\begin{equation}
 q=D\Delta^2w,\qquad D=\frac{Et^3}{12(1-\nu^2)}.
 \label{eq:shell-manufactured-load}
\end{equation}

We compare a single patch with two patches joined at $x=1/2$.
Cubic splines use $n=4,8,16,32,64,128$ tangential spans and $h=1/n$.
The source trace is uniform. The target is either matching or has internal
knots $(k+1/2)/n$. For the flat plate, we write $\beta=\partial_x w$ for the rotation $\theta_i$ expressed in the common positive $x$ direction. We apply the same physical $L^2$ projection to
$w$ and $\beta$ and
enforce both relations in a global KKT system. Diagonal primal scaling
and rank-revealing row orthogonalization remove dependent constraints after
the clamped boundary coefficients have been eliminated.
For comparison, penalty coupling adds the jump term
\begin{equation}
 a_{\mathrm{pen}}(w,v)=\,\alpha D\left(h^{-3}\int_\Gamma[w]\,[v]\dd\Gamma+
                   h^{-1}\int_\Gamma[\partial_xw]\,[\partial_xv]\dd\Gamma\right)
 \label{eq:plate-penalty-scale}
\end{equation}
to the plate bilinear form, so that $a_{\mathrm{pen}}(w,w)$ penalizes the displacement and rotation jumps across $\Gamma$, with $\alpha=10^4$ on meshes through $h=1/64$.

At $h=1/64$ we also test $\alpha=10^2$ and $10^6$ to assess the sensitivity to the penalty parameter.

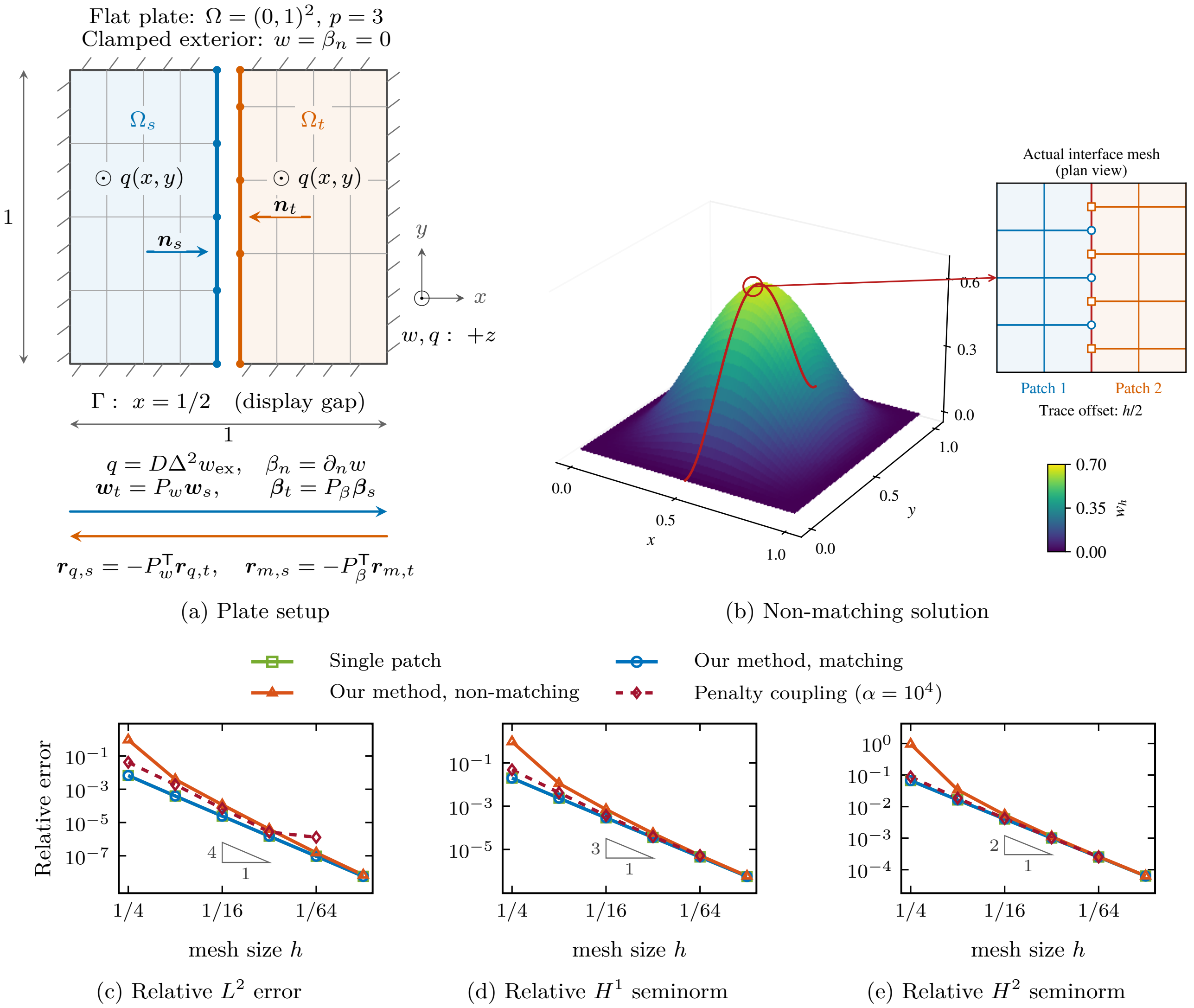
\begin{figure}[H]
 \centering
 \begin{subfigure}[b]{.42\linewidth}
  \centering
  \resizebox{\linewidth}{!}{
\begin{tikzpicture}[>=stealth,font=\footnotesize,line cap=round,line join=round]
\path[use as bounding box] (.35,-2.05) rectangle (6.65,5.5);
\node[align=center] at (3.3,5.15) {Flat plate: $\Omega=(0,1)^2$, $p=3$\\[-1pt]Clamped exterior: $w=\beta_n=0$};
\filldraw[fill=vccBlue!7,draw=black!70,line width=.7pt] (1.15,.8) rectangle (3.05,4.6);
\filldraw[fill=vccOrange!7,draw=black!70,line width=.7pt] (3.35,.8) rectangle (5.25,4.6);
\foreach \x in {1.625,2.1,2.575} \draw[black!35,line width=.35pt] (\x,.8)--(\x,4.6);
\foreach \y in {1.75,2.7,3.65} \draw[black!35,line width=.35pt] (1.15,\y)--(3.05,\y);
\foreach \x in {3.825,4.3,4.775} \draw[black!35,line width=.35pt] (\x,.8)--(\x,4.6);
\foreach \y in {2.225,3.175,4.125} \draw[black!35,line width=.35pt] (3.35,\y)--(5.25,\y);
\foreach \y in {.95,1.3,1.65,2,2.35,2.7,3.05,3.4,3.75,4.1,4.45} {
 \draw[black!55,line width=.45pt] (1.15,\y)--(.99,\y-.12);
 \draw[black!55,line width=.45pt] (5.25,\y)--(5.41,\y+.12);
}
\foreach \x in {1.3,1.65,2,2.35,2.7,3.5,3.85,4.2,4.55,4.9} {
 \draw[black!55,line width=.45pt] (\x,.8)--(\x-.12,.64);
 \draw[black!55,line width=.45pt] (\x,4.6)--(\x+.12,4.76);
}
\draw[vccBlue,line width=1.45pt] (3.05,.8)--(3.05,4.6);
\draw[vccOrange,line width=1.45pt] (3.35,.8)--(3.35,4.6);
\foreach \y in {.8,1.75,2.7,3.65,4.6} \fill[vccBlue] (3.05,\y) circle (1.5pt);
\foreach \y in {.8,2.225,3.175,4.125,4.6} \fill[vccOrange] (3.35,\y) circle (1.5pt);
\node[fill=vccBlue!7,inner sep=2pt,text=vccBlue] at (2.1,3.95) {$\Omega_s$};
\node[fill=vccOrange!7,inner sep=2pt,text=vccOrange] at (4.3,3.95) {$\Omega_t$};
\node[fill=vccBlue!7,inner sep=2pt] at (2.05,3.2) {$\odot\ q(x,y)$};
\node[fill=vccOrange!7,inner sep=2pt] at (4.35,3.2) {$\odot\ q(x,y)$};
\draw[->,vccBlue,line width=.9pt] (2.15,2.25)--(2.94,2.25);
\node[above,fill=vccBlue!7,inner sep=1pt] at (2.45,2.25) {$\bm n_s$};
\draw[->,vccOrange,line width=.9pt] (4.25,2.7)--(3.46,2.7);
\node[above,fill=vccOrange!7,inner sep=1pt] at (3.94,2.7) {$\bm n_t$};
\node[align=center,fill=white,inner sep=2pt] at (3.2,.30) {$\Gamma:\ x=1/2$\quad (display gap)};
\draw[<->,black!60,line width=.45pt] (.55,.8)--(.55,4.6);
\node[left] at (.55,2.7) {$1$};
\draw[<->,black!60,line width=.45pt] (1.15,.02)--(5.25,.02);
\node[below,fill=white,inner sep=1pt] at (3.2,.02) {$1$};
\draw[->,black!65] (5.7,1.65)--(6.25,1.65) node[right] {$x$};
\draw[->,black!65] (5.7,1.65)--(5.7,2.3) node[above] {$y$};
\node at (5.7,1.65) {$\odot$};
\node[align=center] at (6.05,1.15) {$w,q:\ +z$};
\node[align=center] at (3.3,-.66) {$q=D\Delta^2w_{\rm ex}$,\quad $\beta_n=\partial_n w$\\[-1pt]
$\bm w_t=P_w\bm w_s,\qquad \bm\beta_t=P_\beta\bm\beta_s$};
\draw[->,vccBlue,line width=.85pt] (1.15,-1.11)--(5.25,-1.11);
\draw[<-,vccOrange,line width=.85pt] (1.15,-1.43)--(5.25,-1.43);
\node[align=center] at (3.3,-1.85) {$\bm r_{q,s}=-P_w^{\mathsf T}\bm r_{q,t},\quad
\bm r_{m,s}=-P_\beta^{\mathsf T}\bm r_{m,t}$};
\end{tikzpicture}}
  \caption{Plate setup}
 \end{subfigure}\hfill
 \begin{subfigure}[b]{.56\linewidth}
  \centering
  \includegraphics[width=\linewidth]{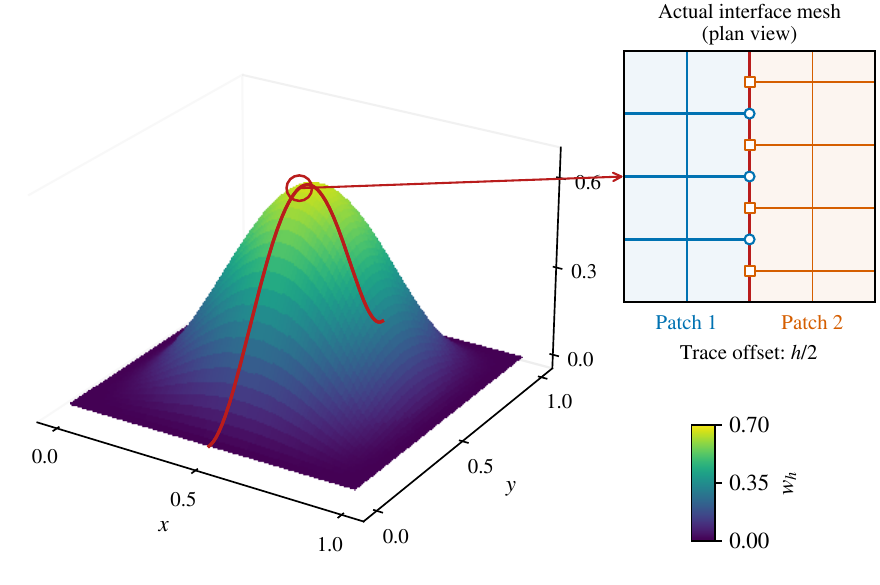}
  \caption{Non-matching solution}
 \end{subfigure}
 \par\medskip
 {\hypersetup{linkcolor=black}\ref{leg:plateconv}}\par\smallskip
 \begin{subfigure}[b]{.325\linewidth}
  \centering
  \begin{tikzpicture}
   \begin{axis}[
     fig9 axis,
     width=0.95\linewidth,
     height=4.0cm,
     xmode=log,ymode=log,x dir=reverse,
     xtick={0.25,0.0625,0.015625},
     xticklabels={$1/4$,$1/16$,$1/64$},
     ytick={1e-1,1e-3,1e-5,1e-7},
     ymin=2e-9,ymax=2.5e0,
     xminorticks=false,
     xlabel={mesh size $h$},
     ylabel={Relative error},
     ylabel style={font=\small,yshift=-3pt},
     legend to name=leg:plateconv,
     legend columns=2,
     legend style={draw=none,fill=none,font=\footnotesize,column sep=12pt,row sep=1pt},
   ]
    \addplot[fig9 green,mark=square,mark size=1.8pt]
      table[x=h,y=l2_sp]{figures/verification/plate_asymmetric_convergence.dat};
    \addlegendentry{Single patch}
    \addplot[fig9 blue,mark=o,mark size=1.8pt]
      table[x=h,y=l2_m]{figures/verification/plate_asymmetric_convergence.dat};
    \addlegendentry{Our method, matching}
    \addplot[fig9 orange,mark=triangle,mark size=2.0pt]
      table[x=h,y=l2_nm]{figures/verification/plate_asymmetric_convergence.dat};
    \addlegendentry{Our method, non-matching}
    \addplot[fig9 red,dashed,mark=diamond,mark size=2.1pt]
      table[x=h,y=l2_pen]{figures/verification/plate_asymmetric_convergence.dat};
    \addlegendentry{Penalty coupling ($\alpha=10^4$)}
    \vccSlope{0.0625}{0.03125}{4.0e-8}{6.4e-7}{4}
   \end{axis}
  \end{tikzpicture}
  \caption{Relative $L^2$ error}
 \end{subfigure}\hfill
 \begin{subfigure}[b]{.325\linewidth}
  \centering
  \begin{tikzpicture}
   \begin{axis}[
     fig9 axis,
     width=0.95\linewidth,
     height=4.0cm,
     xmode=log,ymode=log,x dir=reverse,
     xtick={0.25,0.0625,0.015625},
     xticklabels={$1/4$,$1/16$,$1/64$},
     ytick={1e-1,1e-3,1e-5},
     ymin=2.5e-7,ymax=2.5e0,
     xminorticks=false,
     xlabel={mesh size $h$},
   ]
    \addplot[fig9 green,mark=square,mark size=1.8pt]
      table[x=h,y=h1_sp]{figures/verification/plate_asymmetric_convergence.dat};
    \addplot[fig9 blue,mark=o,mark size=1.8pt]
      table[x=h,y=h1_m]{figures/verification/plate_asymmetric_convergence.dat};
    \addplot[fig9 orange,mark=triangle,mark size=2.0pt]
      table[x=h,y=h1_nm]{figures/verification/plate_asymmetric_convergence.dat};
    \addplot[fig9 red,dashed,mark=diamond,mark size=2.1pt]
      table[x=h,y=h1_pen]{figures/verification/plate_asymmetric_convergence.dat};
    \vccSlope{0.0625}{0.03125}{4.0e-6}{3.2e-5}{3}
   \end{axis}
  \end{tikzpicture}
  \caption{Relative $H^1$ seminorm}
 \end{subfigure}\hfill
 \begin{subfigure}[b]{.325\linewidth}
  \centering
  \begin{tikzpicture}
   \begin{axis}[
     fig9 axis,
     width=0.95\linewidth,
     height=4.0cm,
     xmode=log,ymode=log,x dir=reverse,
     xtick={0.25,0.0625,0.015625},
     xticklabels={$1/4$,$1/16$,$1/64$},
     ytick={1e0,1e-1,1e-2,1e-3,1e-4},
     ymin=3.5e-5,ymax=2.2e0,
     xminorticks=false,
     xlabel={mesh size $h$},
   ]
    \addplot[fig9 green,mark=square,mark size=1.8pt]
      table[x=h,y=h2_sp]{figures/verification/plate_asymmetric_convergence.dat};
    \addplot[fig9 blue,mark=o,mark size=1.8pt]
      table[x=h,y=h2_m]{figures/verification/plate_asymmetric_convergence.dat};
    \addplot[fig9 orange,mark=triangle,mark size=2.0pt]
      table[x=h,y=h2_nm]{figures/verification/plate_asymmetric_convergence.dat};
    \addplot[fig9 red,dashed,mark=diamond,mark size=2.1pt]
      table[x=h,y=h2_pen]{figures/verification/plate_asymmetric_convergence.dat};
    \vccSlope{0.0625}{0.03125}{3.0e-4}{1.2e-3}{2}
   \end{axis}
  \end{tikzpicture}
  \caption{Relative $H^2$ seminorm}
 \end{subfigure}
 \caption{Asymmetric manufactured Kirchhoff plate.
 (a) Clamped setup with representative non-matching knot lines (display gap only).
 (b) Non-matching solution at $h=1/128$ ($z=w_h$) with a plan-view inset of the offset trace knots near $(1/2,1/2)$.
 (c)--(e) Relative field errors for single-patch, matching, non-matching, and penalty ($\alpha=10^4$, up to $h=1/64$) discretizations; single-patch and matching curves are visually indistinguishable. Triangles mark expected cubic-spline orders $4$, $3$, and $2$.}
 \label{fig:shell-manufactured-convergence}
\end{figure}

\paragraph{Field errors}
We measure
\begin{equation}
 e_{L^2}=\frac{\|w_h-w\|_{L^2(\Omega)}}{\|w\|_{L^2(\Omega)}},
 \qquad
 e_{H^k}=\frac{|w_h-w|_{H^k(\Omega)}}{|w|_{H^k(\Omega)}},
 \quad k=1,2,
 \label{eq:shell-manufactured-errors}
\end{equation}
using patchwise quadrature; the seminorms are broken across the interface.
For a smooth solution and splines of degree $p$, the error in the $H^k$ seminorm decreases as $h^{p+1-k}$: each additional derivative reduces the rate by one order. For the cubic splines used here, the expected orders are therefore $4$, $3$, and $2$ for $e_{L^2}$, $e_{H^1}$, and $e_{H^2}$, as marked by the slope triangles in Figure~\ref{fig:shell-manufactured-convergence}.
The single-patch and matching-constraint curves coincide visually and converge at these orders on all meshes.
For the non-matching constraints, the finest errors are
$7.01\times10^{-9}$, $5.89\times10^{-7}$, and $6.35\times10^{-5}$.
The last slopes are $4.44$, $3.15$, and $2.03$, approaching the expected
orders. The coarse non-matching meshes are
not yet in this regime. The penalty curve converges at the same orders in $H^1$ and $H^2$, but its $L^2$ error stagnates between $h=1/32$ and $h=1/64$.
Among the penalty parameters tested, $\alpha=10^4$ yielded the smallest relative $L^2$ error at $h=1/64$.

\paragraph{Nonzero interface quantities}
In the common $x$ orientation, the four quantities are
\begin{equation}
 w,\qquad \beta=\partial_xw,\qquad
 q_x=-D\bigl(w_{,xxx}+(2-\nu)w_{,xyy}\bigr),\qquad
 m_{xx}=-D\bigl(w_{,xx}+\nu w_{,yy}\bigr).
 \label{eq:plate-interface-quantities}
\end{equation}
For each quantity $v$, we report the two-sided relative error
\begin{equation}
 e_\Gamma(v)=
 \left(\frac{\|v_s-v_{\mathrm{ex}}\|_\Gamma^2+
                  \|v_t-v_{\mathrm{ex}}\|_\Gamma^2}{2\|v_{\mathrm{ex}}\|_\Gamma^2}\right)^{1/2},
 \qquad
 j_\Gamma(v)=\frac{\|v_s-v_t\|_\Gamma}{\|v_{\mathrm{ex}}\|_\Gamma}.
 \label{eq:shell-balance-defects}
\end{equation}
Here $\|\cdot\|_\Gamma$ is the physical interface $L^2$ norm.
The exact norms of $\beta$ and $q_x$ are $0.2490$ and
$1.7244\times10^{-6}$, respectively. Shear and moment are evaluated from
physical derivatives of the numerical displacement. The corresponding entries in
Table~\ref{tab:shell-balance} measure the accuracy of these derivatives
in the global constrained solution, which requires no exchange of forces or moments between solvers.

\begin{figure}[H]
 \centering
 \begin{minipage}[c]{.39\linewidth}
  \centering\small
  \captionof{table}{Interface errors for the asymmetric plate with
  non-matching constraints at $h=1/128$.}
  \label{tab:shell-balance}
  \begin{tabular}{@{}lrr@{}}
  \toprule
  Quantity & $e_\Gamma(v)$ & $j_\Gamma(v)$\\
  \midrule
  Displacement & $2.15\times10^{-8}$ & $6.32\times10^{-9}$\\
  Rotation & $7.86\times10^{-7}$ & $7.91\times10^{-7}$\\
  Kirchhoff shear & $3.30\times10^{-2}$ & $6.58\times10^{-2}$\\
  Bending moment & $1.12\times10^{-4}$ & $4.69\times10^{-5}$\\
  \bottomrule
  \end{tabular}
 \end{minipage}\hfill
 \begin{minipage}[c]{.58\linewidth}
  \centering
  \begin{tikzpicture}
   \begin{axis}[
     fig9 axis,
     width=0.92\linewidth,
     height=4.7cm,
     xmode=log,ymode=log,x dir=reverse,
     xtick={0.25,0.0625,0.015625},
     xticklabels={$1/4$,$1/16$,$1/64$},
     ytick={1e0,1e-2,1e-4,1e-6,1e-8},
     ymin=5e-9,ymax=5e0,
     xminorticks=false,
     xlabel={mesh size $h$},
     ylabel={Relative interface error $e_\Gamma$},
     legend columns=2,
     legend style={at={(0.5,1.03)},anchor=south,draw=none,fill=none,font=\footnotesize,column sep=8pt,row sep=1pt},
   ]
    \addplot[fig9 blue,mark=o,mark size=1.9pt]
      table[x=h,y=disp]{figures/verification/plate_channels.dat};
    \addlegendentry{Displacement $w$}
    \addplot[fig9 orange,mark=square,mark size=1.8pt]
      table[x=h,y=rot]{figures/verification/plate_channels.dat};
    \addlegendentry{Rotation $\beta$}
    \addplot[fig9 green,mark=triangle,mark size=2.1pt]
      table[x=h,y=moment]{figures/verification/plate_channels.dat};
    \addlegendentry{Bending moment $m_{xx}$}
    \addplot[fig9 red,mark=diamond,mark size=2.1pt]
      table[x=h,y=shear]{figures/verification/plate_channels.dat};
    \addlegendentry{Kirchhoff shear $q_x$}

    \draw[black!60,line width=0.5pt]
      (axis cs:0.03125,0.65) -- (axis cs:0.015625,0.65) -- (axis cs:0.015625,0.325) -- cycle;
    \node[anchor=south,font=\scriptsize,inner sep=1.5pt,text=black!75] at (axis cs:0.0221,0.65) {$1$};
    \node[anchor=west,font=\scriptsize,inner sep=2pt,text=black!75] at (axis cs:0.015625,0.46) {$1$};

    \draw[black!60,line width=0.5pt]
      (axis cs:0.015625,4.0e-3) -- (axis cs:0.0078125,4.0e-3) -- (axis cs:0.0078125,1.0e-3) -- cycle;
    \node[anchor=south,font=\scriptsize,inner sep=1.5pt,text=black!75] at (axis cs:0.01105,4.0e-3) {$1$};
    \node[anchor=west,font=\scriptsize,inner sep=2pt,text=black!75] at (axis cs:0.0078125,2.0e-3) {$2$};

    \draw[black!60,line width=0.5pt]
      (axis cs:0.015625,3.6e-5) -- (axis cs:0.0078125,3.6e-5) -- (axis cs:0.0078125,4.5e-6) -- cycle;
    \node[anchor=south,font=\scriptsize,inner sep=1.5pt,text=black!75] at (axis cs:0.01105,3.6e-5) {$1$};
    \node[anchor=west,font=\scriptsize,inner sep=2pt,text=black!75] at (axis cs:0.0078125,1.27e-5) {$3$};

    \vccSlope{0.03125}{0.015625}{4.0e-8}{6.4e-7}{4}
   \end{axis}
  \end{tikzpicture}
  \captionof{figure}{Convergence of relative interface errors for four
  nonzero quantities on the asymmetric plate with non-matching constraints. Triangles mark expected orders $p+1-k=4,3,2,1$ for $k=0,1,2,3$ derivatives of $w$.}
  \label{fig:plate-channels}
 \end{minipage}
\end{figure}

On the finest meshes, displacement and rotation converge slightly faster than expected, while the bending moment and Kirchhoff shear converge at the predicted rates (Figure~\ref{fig:plate-channels}).
The shear converges only linearly because it involves third derivatives of the cubic displacement field.
On the finest mesh, the relative jumps in displacement and rotation are both below $10^{-6}$ (Table~\ref{tab:shell-balance}).

We next consider the free vibration of the car side panel studied by Verhelst et al.~\cite[Section~4.4]{Verhelst2024}. Its 307 patches meet along 561 interfaces (Figure~\ref{fig:car-modal-setup}). With free exterior edges and no applied load, the interface constraints determine which patchwise displacement fields are admissible in the eigenproblem.
To enforce continuity of both kinematic channels in Eq.~\eqref{eq:shell-work}, we impose on every interface of the 307-patch panel, and for every target trace basis function $\phi_a$ of $T_t^h$ (Section~\ref{sec:spaces}), the weak constraints
\begingroup
\begingroup \begin{equation}
 \int_\Gamma\phi_a\,(\bm u_t-\bm u_s)\dd\Gamma=\bm 0,\qquad
 \int_\Gamma\phi_a\,(\theta_t-\sigma_{ts}\theta_s)\dd\Gamma=0,\qquad
 \theta_i=\bm a_{3,i}\cdot\partial_{\bm\nu_i}\bm u_i,
 \label{eq:car-direct-constraints}
\end{equation}\endgroup
\endgroup

where $\bm a_{3,i}$ denotes the unit surface normal, $\bm\nu_i$ the outward unit conormal, and $\sigma_{ts}=\pm1$ the sign used to align the local axes $\bm\nu_i\times\bm a_{3,i}$. For displacement, this gives $\bm u_t=P^u_{ts}\bm u_s$, as in Eq.~\eqref{eq:global-primal}, up to rank filtering. Rotation $\theta_i$ depends on displacement derivatives and has no separate trace coefficients. Its constraint is therefore not exact: the rotation jump is only required to be $L^2$-orthogonal to the target trace space, and there is no coefficient identity $\theta_t=P^\theta\theta_s$. The rotation traces agree only weakly, which accounts for the nonzero rotation jumps reported below even for matching traces. Two modal
studies follow. The first compares with smooth coupling spaces on common
inputs, and the second examines the sensitivity to trace-knot offsets on a
fixed geometry.

\FloatBarrier
\subsection{Free vibration: comparison with D-Patch and \texorpdfstring{Almost-$C^1$}{Almost-C1}}
\label{sec:car-smooth-comparison}\label{sec:shell-modal-studies}

For comparison, we use the geometry and material parameters of
Verhelst et al.~\cite[Section~4.4 and Table~3]{Verhelst2024}. The
exterior edges are free of applied forces and moments, and there
are no prescribed displacements or rotations. We take $E=210\,000$ MPa, $\nu=0.3$, $t=10$ mm,
and a steel density of $\rho=7.85\times10^{-9}$ tonne/mm$^3$
($7\,850$ kg/m$^3$). Under these free--free conditions the
stiffness matrix has a six-dimensional null space corresponding to the
rigid-body modes. These zero-frequency modes are discarded, and the
mode numbering below starts from the first elastic mode.

Although the reference models start from the same initial mesh~\cite[Section~4.4, Fig.~15]{Verhelst2024}, each smooth construction builds its own basis and surface after bilinear conversion, refinement, and degree elevation, so the resulting physical geometries differ slightly.

For each published input, we retain the geometry, local spline bases,
material, and consistent mass matrix, replacing only the mapped smooth
space by the constraints in Eq.~\eqref{eq:car-direct-constraints}.
All comparisons are therefore paired within each input (degree $p=2$, interior regularity $s=1$, and refinement level $r$).
Rebuilding the baseline systems reproduces all twelve published
frequencies in Table~\ref{tab:car-smooth-modes} to $0.001$ Hz.

\paragraph{Eigenproblem and numerical verification}
The constrained eigenproblem is
\begingroup
\begin{equation}
 \begin{bmatrix}K&B^{\mathsf T}\\B&0\end{bmatrix}
 \begin{bmatrix}\bm\phi\\\bm\zeta\end{bmatrix}
 =\omega^2
 \begin{bmatrix}M&0\\0&0\end{bmatrix}
 \begin{bmatrix}\bm\phi\\\bm\zeta\end{bmatrix},
 \qquad f=\frac{\omega}{2\pi}.
 \label{eq:car-modal-kkt}
\end{equation}
\endgroup
We assemble the uncoupled stiffness and consistent mass matrices $K$ and $M$ from the patch contributions, with $\bm\phi$ denoting the modal displacement vector, and impose the
interface constraints without a penalty term, integrating them against
the target-side trace functions. After normalizing the rows, we remove
linear dependencies by sparse rank-revealing QR and solve the
algebraically scaled eigenproblem by shift-and-invert.

Applying the published basis map
of Verhelst
et al.~\cite{Verhelst2024} to our uncoupled $K$ and $M$ reproduces the
baseline stiffness and mass matrices to a relative Frobenius difference
below $4\times10^{-15}$. For a given geometry, the two coupling constructions
thus share the same bulk discretization to machine precision.

Constraint satisfaction is checked against the full row-normalized
matrix $\widehat B$, including the rows discarded by the rank filter.
The residual $\|\widehat B\bm\phi\|_\infty/\|\bm\phi\|_2$ is at machine precision
for the six rigid-body modes and below $10^{-9}$ for the reported
elastic modes. With constraint reactions included, the relative
equilibrium residual of each mode is below $10^{-5}$. Doubling the
number of interface integration panels from 32 to 64, with six Gauss
points per panel, changes the first four frequencies of the coarser
Almost-$C^1$ model by at most $0.00123\%$.

\paragraph{Comparison with smooth multi-patch spaces}
The smooth constructions used for comparison build a globally $C^1$ (or
approximately $C^1$) basis across patch boundaries. Our approach retains the independent patchwise bases and imposes displacement and rotation
compatibility through interface constraints, which avoids the
cross-patch basis construction but, in the present KKT implementation,
produces a larger constrained system.

\begin{table}[H]
\centering
\caption{Free-vibration comparison for the car side panel. Each spline-method pair uses the same geometry and local basis. Here $N$ is the number of independent displacement unknowns for the spline models (or total DoFs for Abaqus), and $N_{\mathrm{KKT}}$ includes multipliers for our method. Frequencies are in Hz, with the first six rigid-body modes omitted.}
\label{tab:car-smooth-modes}
\small
\begin{tabular}{lrrrrrr}
\toprule
Method and input & $N$ & $N_{\mathrm{KKT}}$ & $f_1$ & $f_2$ & $f_3$ & $f_4$ \\
\midrule
Almost-$C^1$, $r=0$ & 13\,731 & --- & 15.740 & 25.567 & 43.829 & 56.654 \\
Our method, same geometry & 20\,854 & 51\,332 & 15.725 & 25.545 & 43.737 & 56.557 \\
\midrule
Almost-$C^1$, $r=1$ & 49\,758 & --- & 15.762 & 25.564 & 43.429 & 56.778 \\
Our method, same geometry & 60\,079 & 108\,797 & 15.760 & 25.561 & 43.406 & 56.753 \\
\midrule
D-Patch, $r=1$ & 49\,437 & --- & 15.785 & 25.607 & 43.641 & 56.902 \\
Our method, same geometry & 64\,734 & 115\,842 & 15.761 & 25.564 & 43.502 & 56.732 \\
\midrule
\multicolumn{7}{l}{Abaqus S4R: published reference~\cite[Table~3]{Verhelst2024}} \\
10 mm mesh & 126\,966 & --- & 15.303 & 24.881 & 42.629 & 54.887 \\
5 mm mesh & 440\,076 & --- & 15.224 & 24.780 & 42.516 & 54.627 \\
2.5 mm mesh & 1\,653\,030 & --- & 15.119 & 24.640 & 42.338 & 54.277 \\
\bottomrule
\end{tabular}
\end{table}

The maximum frequency differences are $0.210\%$ and $0.0542\%$ for the two Almost-$C^1$ inputs and $0.320\%$ for D-Patch. The constrained and smooth formulations give similar low frequencies, with closer agreement on the finer Almost-$C^1$ input. Both give higher frequencies than the published Abaqus S4R reference. The comparison with that reference also involves differences in geometry approximation and interface treatment.

\FloatBarrier
\subsection{Fixed geometry with increasing trace-knot mismatch}
\label{sec:car-mismatch}

To examine how sensitive the coupled modes are to non-matching traces beyond the first four modes, we keep the Almost-$C^1$, $r=0$
geometry and compare four enriched tensor-product analysis grids with
the same material and free-edge conditions. The union of neighboring
trace knots is propagated to obtain a matching parent grid. All original
geometry knots are retained, so the surface entering the stiffness,
mass, and interface integrals is identical in every case.

In each parameter direction, one knot is then inserted in the central
parent span (or in each of the two central spans when their number is
even), at position $a+(1/2+\delta\eta)(b-a)$ within the selected span
$[a,b]$. An orientation-aware assignment
$\eta\in\{-1,-1/2,1/2,1\}$ makes neighboring inserted knots distinct
whenever $\delta>0$, and we take $\delta=0,0.10,0.20,0.35$.

\begin{figure}[!htbp]
 \centering
 \begin{subfigure}[t]{.56\linewidth}
  \centering
  \includegraphics[width=\linewidth]{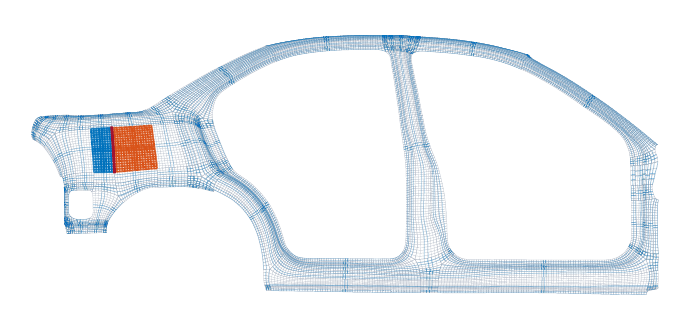}
  \caption{$\delta=0.35$: all 561 interfaces non-matching}
 \end{subfigure}
 \par\medskip
 \begin{subfigure}[t]{.34\linewidth}
  \centering
  \includegraphics[width=\linewidth]{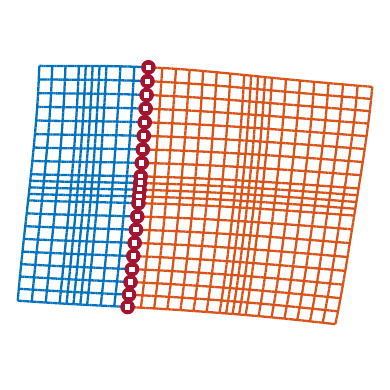}
  \caption{Matching: $\delta=0$}
 \end{subfigure}\hfill
 \begin{subfigure}[t]{.34\linewidth}
  \centering
  \includegraphics[width=\linewidth]{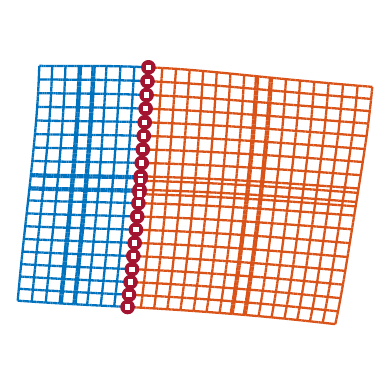}
  \caption{Non-conforming: $\delta=0.35$}
 \end{subfigure}
 \par\medskip
 {\hypersetup{linkcolor=black}\ref{leg:carmismatch}}\par\smallskip
 \begin{subfigure}[b]{.485\linewidth}
  \centering
  \begin{tikzpicture}
   \begin{axis}[
     fig9 axis,
     width=0.92\linewidth,
     height=4.2cm,
     xmin=0.6,xmax=20.4,
     ymin=-0.002,ymax=0.060,
     xtick={1,5,10,15,20},
     ytick={0,0.01,0.02,0.03,0.04,0.05},
     yticklabel style={/pgf/number format/fixed,/pgf/number format/precision=2,/pgf/number format/fixed zerofill},
     xminorticks=false,yminorticks=false,
     xlabel={Matched mode},
     ylabel={$|f_\delta/f_0-1|$ (\%)},
     legend to name=leg:carmismatch,
     legend columns=4,
     legend style={draw=none,fill=none,font=\footnotesize,column sep=10pt},
   ]
    \addplot[color=black!70,line width=1.1pt,mark=o,mark size=1.7pt,mark repeat=2,mark options={solid,line width=0.9pt,fill=none}]
      table[x=mode,y=df_0]{figures/car_mismatch/car_mismatch_diagnostics.dat};
    \addlegendentry{$\delta=0$ (matching)}
    \addplot[fig9 blue,line width=1.2pt,mark=o,mark size=1.7pt,mark repeat=2]
      table[x=mode,y=df_01]{figures/car_mismatch/car_mismatch_diagnostics.dat};
    \addlegendentry{$\delta=0.1$}
    \addplot[fig9 orange,line width=1.2pt,mark=square,mark size=1.6pt,mark repeat=2]
      table[x=mode,y=df_02]{figures/car_mismatch/car_mismatch_diagnostics.dat};
    \addlegendentry{$\delta=0.2$}
    \addplot[fig9 green,line width=1.2pt,mark=triangle,mark size=1.9pt,mark repeat=2]
      table[x=mode,y=df_035]{figures/car_mismatch/car_mismatch_diagnostics.dat};
    \addlegendentry{$\delta=0.35$}
   \end{axis}
  \end{tikzpicture}
  \caption{Frequency change}
 \end{subfigure}\hfill
 \begin{subfigure}[b]{.485\linewidth}
  \centering
  \begin{tikzpicture}
   \begin{axis}[
     fig9 axis,
     width=0.92\linewidth,
     height=4.2cm,
     xmin=0.6,xmax=20.4,
     ymin=0.004,ymax=0.025,
     xtick={1,5,10,15,20},
     ytick={0.005,0.010,0.015,0.020},
     yticklabel style={/pgf/number format/fixed,/pgf/number format/precision=3,/pgf/number format/fixed zerofill},
     xminorticks=false,yminorticks=false,
     xlabel={Matched mode},
     ylabel={$J_\theta$ (\%)},
   ]
    \addplot[color=black!70,line width=1.1pt,mark=o,mark size=1.7pt,mark repeat=2,mark options={solid,line width=0.9pt,fill=none}]
      table[x=mode,y=j_0]{figures/car_mismatch/car_mismatch_diagnostics.dat};
    \addplot[fig9 blue,line width=1.2pt,mark=o,mark size=1.7pt,mark repeat=2]
      table[x=mode,y=j_01]{figures/car_mismatch/car_mismatch_diagnostics.dat};
    \addplot[fig9 orange,line width=1.2pt,mark=square,mark size=1.6pt,mark repeat=2]
      table[x=mode,y=j_02]{figures/car_mismatch/car_mismatch_diagnostics.dat};
    \addplot[fig9 green,line width=1.2pt,mark=triangle,mark size=1.9pt,mark repeat=2]
      table[x=mode,y=j_035]{figures/car_mismatch/car_mismatch_diagnostics.dat};
   \end{axis}
  \end{tikzpicture}
  \caption{Relative rotation jump}
 \end{subfigure}
 \caption{Panels (a--c) show the analysis meshes on the fixed Almost-$C^1$ car geometry.
 In the full view, blue lines mark non-aligned knot lines. Blue and orange distinguish the patches 179 and 241,
 circles and squares mark trace-knot intersections in the interface details, and red marks the coupled interface.
 Panels (d,e) show the absolute relative frequency change from the matching case and the relative rotation jump, both in percent, for the first 20 paired deformation modes.}
 \label{fig:car-modal-setup}
 \label{fig:car-mismatch-setup}
\end{figure}

Figure~\ref{fig:car-mismatch-setup} shows the resulting analysis knot
lines, evaluated from the spline representations themselves without any
geometric gap, and enlarges one physical interface for $\delta=0$ and
$0.35$. Each non-matching trace carries two non-aligned inserted knots
while the parent knots stay aligned, with a largest offset of $2\delta h_\Gamma$ within a parent span of length $h_\Gamma$. All 561 interfaces are
matching at $\delta=0$ and non-matching otherwise. The parent knots,
polynomial degree, and number of uncoupled displacement unknowns
($128\,652$) remain fixed
in this study.

The interface equations are integrated with six Gauss points on each
interval of the union of the two trace partitions. After rank filtering,
the matching grid has $28\,416$ independent constraints and each
non-matching grid has $29\,128$. The admissible displacement spaces therefore have
$100\,236$ and $99\,524$ independent unknowns, respectively.
We compute 30 deformation modes
and compare the first 20 of the matching case with their counterparts
on the non-matching grids. Modes are paired by maximizing the total squared
normalized mass-weighted correlation of the displacement fields,
evaluated on common area quadrature points because the analysis bases
differ.

Continuity is checked separately from the projected equations. For
$q=\bm u$ or the signed scalar rotation $\theta$ we use
\begin{equation}
 J_q=\left[
 \frac{\displaystyle\sum_\Gamma\int_\Gamma
             |q_t-q_s|^2\,\mathrm d\Gamma}{\displaystyle\frac12\sum_\Gamma\int_\Gamma
             (|q_t|^2+|q_s|^2)\,\mathrm d\Gamma}
 \right]^{1/2}.
 \label{eq:car-mismatch-jump}
\end{equation}
The source rotation is aligned with the target physical rotation axis
before its jump is taken, and the displacement uses the vector norm.
Both traces are evaluated directly in these integrals. Figure~\ref{fig:car-mismatch-setup}(d,e) compares the four offsets mode by mode. The jump measures physical trace continuity. It can remain nonzero even when the projected equations are satisfied exactly.

The trace-knot offsets have minimal effect on the first 20 natural frequencies: the
maximum changes relative to the matching case are $0.0253\%$,
$0.0338\%$, and $0.0566\%$ for the three nonzero offsets, and at
$\delta=0.35$ the change is at most $0.0304\%$ among modes 1--4 and
$0.0566\%$ among modes 5--20. Across the reported modes the displacement
jump stays below $8.1\times10^{-6}$. The relative rotation jump is
$2.37\times10^{-4}$ at most on the matching grid and $2.20\times10^{-4}$
at the largest offset, with no systematic growth in between.

\begin{figure}[!htbp]
 \centering
 \captionsetup[subfigure]{font=footnotesize,skip=2pt}
 \includegraphics[width=.5\linewidth]{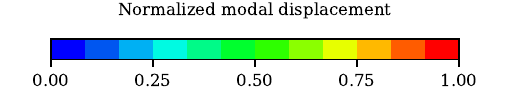}
 \par\smallskip
 \begin{subfigure}[t]{.245\linewidth}
  \centering
  \includegraphics[width=\linewidth]{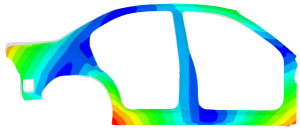}
  \caption{D-Patch, $r=1$: 15.79 Hz}
 \end{subfigure}\hfill
 \begin{subfigure}[t]{.245\linewidth}
  \centering
  \includegraphics[width=\linewidth]{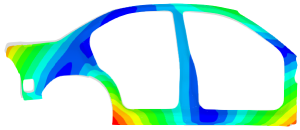}
  \caption{Almost-$C^1$, $r=0$: 15.74 Hz}
 \end{subfigure}\hfill
 \begin{subfigure}[t]{.245\linewidth}
  \centering
  \includegraphics[width=\linewidth]{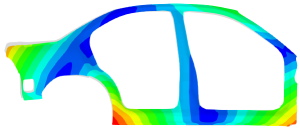}
  \caption{Ours, $\delta=0$: 15.65 Hz}
 \end{subfigure}\hfill
 \begin{subfigure}[t]{.245\linewidth}
  \centering
  \includegraphics[width=\linewidth]{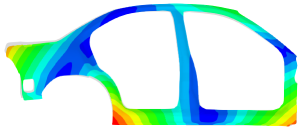}
  \caption{Ours, $\delta=0.35$: 15.66 Hz}
 \end{subfigure}
 \par\smallskip
 \begin{subfigure}[t]{.245\linewidth}
  \centering
  \includegraphics[width=\linewidth]{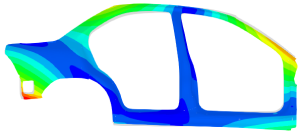}
  \caption{D-Patch, $r=1$: 25.61 Hz}
 \end{subfigure}\hfill
 \begin{subfigure}[t]{.245\linewidth}
  \centering
  \includegraphics[width=\linewidth]{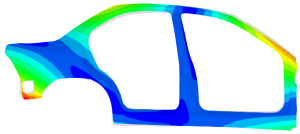}
  \caption{Almost-$C^1$, $r=0$: 25.57 Hz}
 \end{subfigure}\hfill
 \begin{subfigure}[t]{.245\linewidth}
  \centering
  \includegraphics[width=\linewidth]{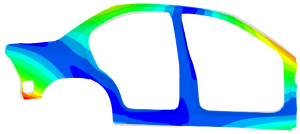}
  \caption{Ours, $\delta=0$: 25.47 Hz}
 \end{subfigure}\hfill
 \begin{subfigure}[t]{.245\linewidth}
  \centering
  \includegraphics[width=\linewidth]{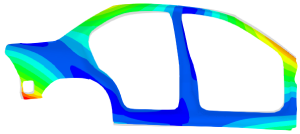}
  \caption{Ours, $\delta=0.35$: 25.47 Hz}
 \end{subfigure}
 \par\smallskip
 \begin{subfigure}[t]{.245\linewidth}
  \centering
  \includegraphics[width=\linewidth]{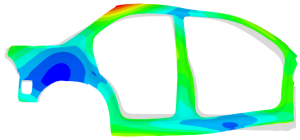}
  \caption{D-Patch, $r=1$: 73.47 Hz}
 \end{subfigure}\hfill
 \begin{subfigure}[t]{.245\linewidth}
  \centering
  \includegraphics[width=\linewidth]{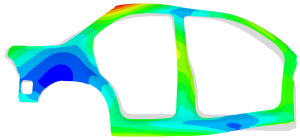}
  \caption{Almost-$C^1$, $r=0$: 72.85 Hz}
 \end{subfigure}\hfill
 \begin{subfigure}[t]{.245\linewidth}
  \centering
  \includegraphics[width=\linewidth]{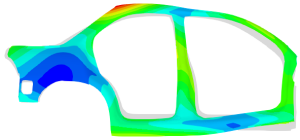}
  \caption{Ours, $\delta=0$: 72.41 Hz}
 \end{subfigure}\hfill
 \begin{subfigure}[t]{.245\linewidth}
  \centering
  \includegraphics[width=\linewidth]{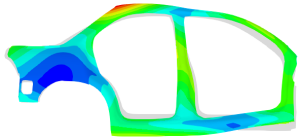}
  \caption{Ours, $\delta=0.35$: 72.43 Hz}
 \end{subfigure}
 \par\smallskip
 \begin{subfigure}[t]{.245\linewidth}
  \centering
  \includegraphics[width=\linewidth]{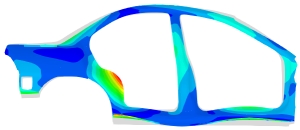}
  \caption{D-Patch, $r=1$: 142.65 Hz}
 \end{subfigure}\hfill
 \begin{subfigure}[t]{.245\linewidth}
  \centering
  \includegraphics[width=\linewidth]{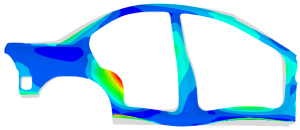}
  \caption{Almost-$C^1$, $r=0$: 142.42 Hz}
 \end{subfigure}\hfill
 \begin{subfigure}[t]{.245\linewidth}
  \centering
  \includegraphics[width=\linewidth]{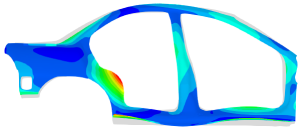}
  \caption{Ours, $\delta=0$: 141.21 Hz}
 \end{subfigure}\hfill
 \begin{subfigure}[t]{.245\linewidth}
  \centering
  \includegraphics[width=\linewidth]{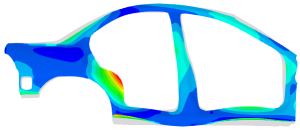}
  \caption{Ours, $\delta=0.35$: 141.25 Hz}
 \end{subfigure}
 \par\smallskip
 \caption{Modes 1, 2, 5, and 10 (rows), excluding rigid motions, of the smooth D-Patch ($r=1$) and Almost-$C^1$ ($r=0$) multi-patch inputs and of our method on the enriched grids of Section~\ref{sec:car-mismatch} for the Almost-$C^1$ geometry at $\delta=0$ and $\delta=0.35$ (columns). Within each row, unit-mass modes share one display scale with maximum displacement 120 mm, and signs are chosen for visual alignment. The grey surface is undeformed, and colors show normalized modal displacement. Each subcaption gives the natural frequency.}
 \label{fig:car-mismatch-modes}
\end{figure}

\begin{samepage}
The $L^2$ constraint permits local rotation jumps. Their convergence under refinement on the curved panel remains open, since Section~\ref{sec:shell-manufactured} treats a flat plate.
The matching and non-matching grids differ in both knot positions and constraint rank, so either may contribute to the frequency shifts.
Figure~\ref{fig:car-mismatch-modes} compares the first, second, fifth, and tenth elastic modes of the two smooth constructions with those of the constrained formulation at $\delta=0$ and $\delta=0.35$.
\par
\end{samepage}

\FloatBarrier
\section{Discussion and conclusions}
\label{sec:discussion}\label{sec:conclusions}

\paragraph{Summary of findings}
Conservation of discrete virtual work fixes the return map for a given trace projection. The reaction itself depends on how it is evaluated. Testing the subdomain weak residual on lifts of the projected trace variations yields the reaction in the global constrained equations. At a direct-flux fixed point, the signed transpose of the projection maps the difference between directly integrated and residual-based reactions to the interface equilibrium defect. For both linear and nonlinear problems, a fixed point of the residual-based iteration satisfies the global equations under the consistency conditions of Section~\ref{sec:relation}.

In the smooth Poisson tests on full and partial interfaces ($p=2,3$), replacing residual-based reactions by directly integrated normal derivatives reduces the observed $L^2$ order from $p+1$ to $p$ with both transfers fixed. On the singular L-shaped domain with non-nested traces, the local and compatible lifts give different weighted fluxes on the same discrete solution obtained with the endpoint-preserving projection. The compatible lift recovers the observed single-domain rate of approximately $4/3$.

On the three-block problem, integrating over both trace partitions gives observed orders close to four in $L^2$ and three in the broken $H^1$ seminorm. At the finest level, target-only quadrature with eight points per direction leaves an $L^2$ error $6.6$ times as large, despite comparable algebraic equilibrium residuals.
\par
In linear elasticity, the two- and three-participant patch tests reproduce the affine displacement field with residual-based reactions. The twelve-participant cube tests vector transfer with face-integrated tractions. For Cook's membrane, the partitioned and global displacement vectors agree to about $10^{-12}$ in the relative Euclidean norm on every mesh with residual-based reactions. Direct traction integration leaves a force imbalance of up to $1.2\%$ of the applied resultant.

For Kirchhoff--Love shells, global constraints on displacement and rotation yield optimal field convergence on the manufactured two-patch plate, with rotation jumps decreasing to $7.9\times10^{-7}$. The frequencies of the 307-patch car side panel agree closely with those of the smooth multi-patch reference solutions. At fixed geometry, the first 20 paired frequencies on each non-matching grid differ by less than $0.057\%$ from those on the matching grid. Both knot placement and constraint rank vary across these grids.

\paragraph{Limitations and outlook}
Several open questions remain. Uniform stability for trimmed and rank-filtered trace spaces, as well as rotation coupling at curved-shell cross-points, requires dedicated analysis supported by fixed-geometry refinement studies. Comparing transfer costs across the present tests would also include differences in discretization and solver tolerances. A timing study should hold both fixed and report transfer and subdomain solution times separately. Finally, extending the partitioned realization to shells will require both a consistent force--moment exchange and dedicated interface preconditioning~\cite{Degroote2009,AissaBerraies2025DN}.

\section*{CRediT authorship contribution statement}
\noindent\textbf{Jingya Li:} Conceptualization, Methodology, Software, Validation, Formal analysis, Writing -- original draft, Writing -- review \& editing, Visualization.\par
\noindent\textbf{Ye Ji:} Writing -- original draft, Writing -- review \& editing, Visualization, Software.\par
\noindent\textbf{Hugo M. Verhelst:} Writing -- review \& editing, Software, Supervision, Funding acquisition.\par
\noindent\textbf{E. Harald van Brummelen:} Conceptualization (original idea), Methodology, Writing -- review \& editing.\par
\noindent\textbf{Matthias M\"oller:} Supervision, Writing -- review \& editing, Funding acquisition.\par

\section*{Acknowledgments}
This work is part of the project FlexFloat (project number 19002) of the Open Technology Programme, which is (partly) financed by the Dutch Research Council (NWO).

The authors gratefully acknowledge Maodong Pan (Nanjing University of Aeronautics and Astronautics) for providing the three-dimensional chair and spoked-wheel spline geometries used in Section~\ref{sec:cube-poisson}.

\section*{Declaration of generative AI and AI-assisted technologies in the manuscript preparation process}
During the preparation of this work the authors used OpenAI Codex to assist with coding and Google Gemini to improve writing clarity and readability. After using these tools, the authors reviewed and edited the content as needed and take full responsibility for the content of the published article.


\begin{thebibliography}{10}
\expandafter\ifx\csname url\endcsname\relax
  \def\url#1{\texttt{#1}}\fi
\expandafter\ifx\csname urlprefix\endcsname\relax\def\urlprefix{URL }\fi
\expandafter\ifx\csname href\endcsname\relax
  \def\href#1#2{#2} \def\path#1{#1}\fi

\bibitem{Hughes2005}
T.~J.~R. Hughes, J.~A. Cottrell, Y.~Bazilevs, Isogeometric analysis: {CAD},
  finite elements, {NURBS}, exact geometry and mesh refinement, Computer
  Methods in Applied Mechanics and Engineering 194~(39--41) (2005) 4135--4195.
\newblock \href {https://doi.org/10.1016/j.cma.2004.10.008}
  {\path{doi:10.1016/j.cma.2004.10.008}}.

\bibitem{Cottrell2009}
J.~A. Cottrell, T.~J.~R. Hughes, Y.~Bazilevs, Isogeometric Analysis: Toward
  Integration of {CAD} and {FEA}, John Wiley \& Sons, Chichester, 2009.
\newblock \href {https://doi.org/10.1002/9780470749081}
  {\path{doi:10.1002/9780470749081}}.

\bibitem{Sangalli2016}
G.~Sangalli, T.~Takacs, R.~V{\'a}zquez, Unstructured spline spaces for
  isogeometric analysis based on spline manifolds, Computer Aided Geometric
  Design 47 (2016) 61--82.
\newblock \href {https://doi.org/10.1016/j.cagd.2016.05.004}
  {\path{doi:10.1016/j.cagd.2016.05.004}}.

\bibitem{Wang2024MSGIFT}
M.-Y. Wang, Y.~Ji, L.~Lan, C.-G. Zhu, {MS-GIFT}: Multi-sided
  {Geometry-Independent Field ApproximaTion} approach for isogeometric
  analysis, Computer-Aided Design 173 (2024) 103731.
\newblock \href {https://doi.org/10.1016/j.cad.2024.103731}
  {\path{doi:10.1016/j.cad.2024.103731}}.

\bibitem{Cohen2010}
E.~Cohen, T.~Martin, R.~M. Kirby, T.~Lyche, R.~F. Riesenfeld, Analysis-aware
  modeling: Understanding quality considerations in modeling for isogeometric
  analysis, Computer Methods in Applied Mechanics and Engineering 199~(5--8)
  (2010) 334--356.
\newblock \href {https://doi.org/10.1016/j.cma.2009.09.010}
  {\path{doi:10.1016/j.cma.2009.09.010}}.

\bibitem{Xu2011}
G.~Xu, B.~Mourrain, R.~Duvigneau, A.~Galligo, Parameterization of computational
  domain in isogeometric analysis: Methods and comparison, Computer Methods in
  Applied Mechanics and Engineering 200~(23--24) (2011) 2021--2031.
\newblock \href {https://doi.org/10.1016/j.cma.2011.03.005}
  {\path{doi:10.1016/j.cma.2011.03.005}}.

\bibitem{JiWang2022Penalty}
Y.~Ji, M.-Y. Wang, M.-D. Pan, Y.~Zhang, C.-G. Zhu, Penalty function-based
  volumetric parameterization method for isogeometric analysis, Computer Aided
  Geometric Design 94 (2022) 102081.
\newblock \href {https://doi.org/10.1016/j.cagd.2022.102081}
  {\path{doi:10.1016/j.cagd.2022.102081}}.

\bibitem{ZhangJi2024}
Y.~Zhang, Y.~Ji, C.-G. Zhu, Multi-patch parameterization method for
  isogeometric analysis using singular structure of cross-field, Computers \&
  Mathematics with Applications 162 (2024) 61--78.
\newblock \href {https://doi.org/10.1016/j.camwa.2024.03.001}
  {\path{doi:10.1016/j.camwa.2024.03.001}}.

\bibitem{Ji2024Boundary}
Y.~Ji, M.~M{\"o}ller, Y.~Yu, C.~Zhu, Boundary parameter matching for
  isogeometric analysis using {Schwarz--Christoffel} mapping, Engineering with
  Computers 40~(6) (2024) 3929--3947.
\newblock \href {https://doi.org/10.1007/s00366-024-02020-z}
  {\path{doi:10.1007/s00366-024-02020-z}}.

\bibitem{Collin2016}
A.~Collin, G.~Sangalli, T.~Takacs, Analysis-suitable {$G^1$} multi-patch
  parametrizations for {$C^1$} isogeometric spaces, Computer Aided Geometric
  Design 47 (2016) 93--113.
\newblock \href {https://doi.org/10.1016/j.cagd.2016.05.009}
  {\path{doi:10.1016/j.cagd.2016.05.009}}.

\bibitem{Verhelst2024}
H.~M. Verhelst, P.~Weinm{\"u}ller, A.~Mantzaflaris, T.~Takacs, D.~Toshniwal, A
  comparison of smooth basis constructions for isogeometric analysis, Computer
  Methods in Applied Mechanics and Engineering 419 (2024) 116659.
\newblock \href {https://doi.org/10.1016/j.cma.2023.116659}
  {\path{doi:10.1016/j.cma.2023.116659}}.

\bibitem{Coox2017}
L.~Coox, F.~Greco, O.~Atak, D.~Vandepitte, W.~Desmet, A robust patch coupling
  method for {NURBS}-based isogeometric analysis of non-conforming multipatch
  surfaces, Computer Methods in Applied Mechanics and Engineering 316 (2017)
  235--260.
\newblock \href {https://doi.org/10.1016/j.cma.2016.06.022}
  {\path{doi:10.1016/j.cma.2016.06.022}}.

\bibitem{Apostolatos2014}
A.~Apostolatos, R.~Schmidt, R.~W{\"u}chner, K.-U. Bletzinger, A {Nitsche}-type
  formulation and comparison of the most common domain decomposition methods in
  isogeometric analysis, International Journal for Numerical Methods in
  Engineering 97~(7) (2014) 473--504.
\newblock \href {https://doi.org/10.1002/nme.4568}
  {\path{doi:10.1002/nme.4568}}.

\bibitem{Brummelen2012}
E.~H. van Brummelen, K.~G. van~der Zee, V.~V. Garg, S.~Prudhomme, Flux
  evaluation in primal and dual boundary-coupled problems, Journal of Applied
  Mechanics 79~(1) (2012) 010904.
\newblock \href {https://doi.org/10.1115/1.4005187}
  {\path{doi:10.1115/1.4005187}}.

\bibitem{Farhat1998}
C.~Farhat, M.~Lesoinne, P.~Le~Tallec, Load and motion transfer algorithms for
  fluid/structure interaction problems with non-matching discrete interfaces:
  Momentum and energy conservation, optimal discretization and application to
  aeroelasticity, Computer Methods in Applied Mechanics and Engineering
  157~(1--2) (1998) 95--114.
\newblock \href {https://doi.org/10.1016/s0045-7825(97)00216-8}
  {\path{doi:10.1016/s0045-7825(97)00216-8}}.

\bibitem{deBoer2008}
A.~de~Boer, A.~H. van Zuijlen, H.~Bijl, Comparison of conservative and
  consistent approaches for the coupling of non-matching meshes, Computer
  Methods in Applied Mechanics and Engineering 197~(49--50) (2008) 4284--4297.
\newblock \href {https://doi.org/10.1016/j.cma.2008.05.001}
  {\path{doi:10.1016/j.cma.2008.05.001}}.

\bibitem{Bungartz2016}
H.-J. Bungartz, F.~Lindner, B.~Gatzhammer, M.~Mehl, K.~Scheufele, A.~Shukaev,
  B.~Uekermann, {preCICE}---a fully parallel library for multi-physics surface
  coupling, Computers \& Fluids 141 (2016) 250--258.
\newblock \href {https://doi.org/10.1016/j.compfluid.2016.04.003}
  {\path{doi:10.1016/j.compfluid.2016.04.003}}.

\bibitem{Chourdakis2022}
G.~Chourdakis, K.~Davis, B.~Rodenberg, M.~Schulte, F.~Simonis, B.~Uekermann,
  G.~Abrams, H.-J. Bungartz, L.~Cheung~Yau, I.~Desai, K.~Eder, R.~Hertrich,
  F.~Lindner, A.~Rusch, D.~Sashko, D.~Schneider, A.~Totounferoush, D.~Volland,
  P.~Vollmer, O.~Z. Koseomur, {preCICE} v2: A sustainable and user-friendly
  coupling library, Open Research Europe 2 (2022) 51.
\newblock \href {https://doi.org/10.12688/openreseurope.14445.2}
  {\path{doi:10.12688/openreseurope.14445.2}}.

\bibitem{Degroote2009}
J.~Degroote, K.-J. Bathe, J.~Vierendeels, Performance of a new partitioned
  procedure versus a monolithic procedure in fluid--structure interaction,
  Computers \& Structures 87~(11--12) (2009) 793--801.
\newblock \href {https://doi.org/10.1016/j.compstruc.2008.11.013}
  {\path{doi:10.1016/j.compstruc.2008.11.013}}.

\bibitem{Herrema2019}
A.~J. Herrema, E.~L. Johnson, D.~Proserpio, M.~C.~H. Wu, J.~Kiendl, M.-C. Hsu,
  Penalty coupling of non-matching isogeometric {Kirchhoff--Love} shell patches
  with application to composite wind turbine blades, Computer Methods in
  Applied Mechanics and Engineering 346 (2019) 810--840.
\newblock \href {https://doi.org/10.1016/j.cma.2018.08.038}
  {\path{doi:10.1016/j.cma.2018.08.038}}.

\bibitem{Coradello2021}
L.~Coradello, G.~Loli, A.~Buffa, A projected super-penalty method for the
  {$C^1$}-coupling of multi-patch isogeometric {Kirchhoff} plates,
  Computational Mechanics 67~(4) (2021) 1133--1153.
\newblock \href {https://doi.org/10.1007/s00466-021-01983-w}
  {\path{doi:10.1007/s00466-021-01983-w}}.

\bibitem{Ruess2014}
M.~Ruess, D.~Schillinger, A.~I. {\"O}zcan, E.~Rank, Weak coupling for
  isogeometric analysis of non-matching and trimmed multi-patch geometries,
  Computer Methods in Applied Mechanics and Engineering 269 (2014) 46--71.
\newblock \href {https://doi.org/10.1016/j.cma.2013.10.009}
  {\path{doi:10.1016/j.cma.2013.10.009}}.

\bibitem{Nguyen2014}
V.~P. Nguyen, P.~Kerfriden, M.~Brino, S.~P.~A. Bordas, E.~Bonisoli, {Nitsche}'s
  method for two and three dimensional {NURBS} patch coupling, Computational
  Mechanics 53~(6) (2014) 1163--1182.
\newblock \href {https://doi.org/10.1007/s00466-013-0955-3}
  {\path{doi:10.1007/s00466-013-0955-3}}.

\bibitem{Bernardi1994}
C.~Bernardi, Y.~Maday, A.~T. Patera, A new nonconforming approach to domain
  decomposition: The mortar element method, in: H.~Brezis, J.-L. Lions (Eds.),
  Nonlinear Partial Differential Equations and Their Applications: Coll{\`e}ge
  de France Seminar, Vol. XI, Vol. 299 of Pitman Research Notes in Mathematics
  Series, Longman, Harlow, 1994, pp. 13--51.

\bibitem{Wohlmuth2000}
B.~I. Wohlmuth, A mortar finite element method using dual spaces for the
  {Lagrange} multiplier, SIAM Journal on Numerical Analysis 38~(3) (2000)
  989--1012.
\newblock \href {https://doi.org/10.1137/S0036142999350929}
  {\path{doi:10.1137/S0036142999350929}}.

\bibitem{Hesch2012}
C.~Hesch, P.~Betsch, Isogeometric analysis and domain decomposition methods,
  Computer Methods in Applied Mechanics and Engineering 213--216 (2012)
  104--112.
\newblock \href {https://doi.org/10.1016/j.cma.2011.12.003}
  {\path{doi:10.1016/j.cma.2011.12.003}}.

\bibitem{Brivadis2015}
E.~Brivadis, A.~Buffa, B.~Wohlmuth, L.~Wunderlich, Isogeometric mortar methods,
  Computer Methods in Applied Mechanics and Engineering 284 (2015) 292--319.
\newblock \href {https://doi.org/10.1016/j.cma.2014.09.012}
  {\path{doi:10.1016/j.cma.2014.09.012}}.

\bibitem{BrivadisQuadrature2015}
E.~Brivadis, A.~Buffa, B.~Wohlmuth, L.~Wunderlich, The influence of quadrature
  errors on isogeometric mortar methods, in: B.~J{\"u}ttler, B.~Simeon (Eds.),
  Isogeometric Analysis and Applications 2014, Vol. 107 of Lecture Notes in
  Computational Science and Engineering, Springer, 2015, pp. 33--50.
\newblock \href {https://doi.org/10.1007/978-3-319-23315-4_2}
  {\path{doi:10.1007/978-3-319-23315-4_2}}.

\bibitem{Miao2021KL}
D.~Miao, Z.~Zou, M.~A. Scott, M.~J. Borden, D.~C. Thomas, Isogeometric
  {B\'ezier} dual mortaring: The {Kirchhoff--Love} shell problem, Computer
  Methods in Applied Mechanics and Engineering 382 (2021) 113873.
\newblock \href {https://doi.org/10.1016/j.cma.2021.113873}
  {\path{doi:10.1016/j.cma.2021.113873}}.

\bibitem{Benvenuti2025C1}
A.~Benvenuti, G.~Loli, G.~Sangalli, T.~Takacs, Isogeometric {$C^1$} mortar
  method (2025).
\newblock \href {http://arxiv.org/abs/2303.07255v3}
  {\path{arXiv:2303.07255v3}}, \href
  {https://doi.org/10.48550/arXiv.2303.07255}
  {\path{doi:10.48550/arXiv.2303.07255}}.

\bibitem{Apostolatos2019}
A.~Apostolatos, G.~De~Nayer, K.-U. Bletzinger, M.~Breuer, R.~W{\"u}chner,
  Systematic evaluation of the interface description for fluid--structure
  interaction simulations using the isogeometric mortar-based mapping, Journal
  of Fluids and Structures 86 (2019) 368--399.
\newblock \href {https://doi.org/10.1016/j.jfluidstructs.2019.02.012}
  {\path{doi:10.1016/j.jfluidstructs.2019.02.012}}.

\bibitem{Camarotti2026Vibroacoustic}
J.~I. Camarotti, P.~Le, Y.~Cai, R.~Aristio, D.~Panagiotopoulos, R.~W{\"u}chner,
  E.~Deckers, Partitioned co-simulation for {CAD}-integrated vibroacoustic
  problems in unbounded domains (2026).
\newblock \href {http://arxiv.org/abs/2609.15384} {\path{arXiv:2609.15384}},
  \href {https://doi.org/10.48550/arXiv.2609.15384}
  {\path{doi:10.48550/arXiv.2609.15384}}.

\bibitem{LiSplineComm}
J.-Y. Li, H.~M. Verhelst, H.~den Besten, M.~M{\"o}ller, Isogeometric suitable
  coupling methods for partitioned multiphysics simulation with application to
  fluid--structure interaction, Engineering with Computers 42~(2) (2026) 69.
\newblock \href {https://doi.org/10.1007/s00366-026-02299-0}
  {\path{doi:10.1007/s00366-026-02299-0}}.

\bibitem{Melbo2003}
H.~Melb{\o}, T.~Kvamsdal, Goal oriented error estimators for {Stokes} equations
  based on variationally consistent postprocessing, Computer Methods in Applied
  Mechanics and Engineering 192~(5--6) (2003) 613--633.
\newblock \href {https://doi.org/10.1016/s0045-7825(02)00575-3}
  {\path{doi:10.1016/s0045-7825(02)00575-3}}.

\bibitem{DeparisGervasio2022}
S.~Deparis, P.~Gervasio, Conservation of forces and total work at the interface
  using the {Internodes} method, Vietnam Journal of Mathematics 50~(4) (2022)
  901--928.
\newblock \href {https://doi.org/10.1007/s10013-022-00560-9}
  {\path{doi:10.1007/s10013-022-00560-9}}.

\bibitem{Anderson1965}
D.~G. Anderson, Iterative procedures for nonlinear integral equations, Journal
  of the ACM 12~(4) (1965) 547--560.
\newblock \href {https://doi.org/10.1145/321296.321305}
  {\path{doi:10.1145/321296.321305}}.

\bibitem{QuarteroniValli1999}
A.~Quarteroni, A.~Valli, Domain Decomposition Methods for Partial Differential
  Equations, Oxford University Press, Oxford, 1999.
\newblock \href {https://doi.org/10.1093/oso/9780198501787.001.0001}
  {\path{doi:10.1093/oso/9780198501787.001.0001}}.

\bibitem{Mantzaflaris2020GSmo}
A.~Mantzaflaris, An overview of geometry plus simulation modules, in:
  D.~Slamanig, E.~Tsigaridas, Z.~Zafeirakopoulos (Eds.), Mathematical Aspects
  of Computer and Information Sciences (MACIS 2019), Vol. 11989 of Lecture
  Notes in Computer Science, Springer, 2020, pp. 453--456.
\newblock \href {https://doi.org/10.1007/978-3-030-43120-4_35}
  {\path{doi:10.1007/978-3-030-43120-4_35}}.

\bibitem{Cook1974}
R.~D. Cook, Improved two-dimensional finite element, Journal of the Structural
  Division (ASCE) 100~(9) (1974) 1851--1863.
\newblock \href {https://doi.org/10.1061/JSDEAG.0003877}
  {\path{doi:10.1061/JSDEAG.0003877}}.

\bibitem{AissaBerraies2025DN}
A.~Aissa-Berraies, F.~A. Auricchio, G.~J. van Zwieten, E.~H. van Brummelen, On
  the robustness of {Dirichlet--Neumann} coupling schemes for
  fluid--structure-interaction problems with nearly-closed fluid domains,
  International Journal for Numerical Methods in Engineering 126~(18) (2025)
  e70139.
\newblock \href {https://doi.org/10.1002/nme.70139}
  {\path{doi:10.1002/nme.70139}}.

\end{thebibliography}
\end{document}